\documentclass[a4paper,reqno]{amsart}
\usepackage{color}
\usepackage[color,cmtip,all]{xy} 
\usepackage{amsfonts}
\usepackage{amsmath,amssymb,amsthm,amsxtra,units}
\usepackage{float}
\usepackage{needspace}
\usepackage{mathabx}
\ifdefined\XeTeXversion
  \AtBeginDvi{}
\fi
\usepackage[colorlinks, linkcolor=blue!72, anchorcolor=orange,
citecolor=red, urlcolor=Emerald, bookmarksopen, bookmarksdepth=2,
pagebackref=true]{hyperref}%引用文献跳转及颜色
\usepackage[dvipsnames]{xcolor}
\usepackage{appendix}
\usepackage{graphicx}
\usepackage{subfigure}
\usepackage{bookmark}
\usepackage{mathtools}
\usepackage{extarrows}
\usepackage{enumerate}
\usepackage{xparse}
\usepackage{tikz}\usetikzlibrary{matrix}
\usepackage{url}
\usepackage{dsfont}
\usepackage[capitalise]{cleveref}
\usepackage[colorinlistoftodos]{todonotes}
\usepackage{amscd}
\usepackage{rotating}
\usepackage{tikz-cd}
\usepackage{leftidx}
\usepackage{bm}
\usepackage{dynkin-diagrams}
\usepackage{mathrsfs}
\usepackage{hyperref}
\usepackage{rotating}
\usetikzlibrary{patterns}
\usepackage{csquotes}
\usepackage{textcomp}
\usepackage{wasysym}
\usepackage{geometry}
\usepackage{array}
\usepackage[numbers,sort&compress]{natbib}
\usetikzlibrary{decorations.markings}
\tikzset{->-/.style={decoration={  markings,  mark=at position #1 with
			{\arrow{>}}},postaction={decorate}}}
\tikzset{-<-/.style={decoration={  markings,  mark=at position #1 with
			{\arrow{<}}},postaction={decorate}}}

\theoremstyle{plain}
\newtheorem{theorem}{Theorem}[section]

\newtheorem{lemma}[theorem]{Lemma}
\newtheorem{corollary}[theorem]{Corollary}
\newtheorem{proposition}[theorem]{Proposition}

\theoremstyle{definition}
\newtheorem{definition}[theorem]{Definition}

\newtheorem{example}[theorem]{Example}

\newtheorem{remark}[theorem]{Remark}
\newtheorem{notations}[theorem]{Notations}
\numberwithin{equation}{section}
\newtheorem{definition-proposition}[theorem]{Definition-Proposition}

\providecommand{\add}{\mathop{\rm add}\nolimits}%
\providecommand{\per}{\mathop{\rm per}\nolimits}%
\providecommand{\thick}{\mathop{\rm thick}\nolimits}%

\numberwithin{equation}{section}%new added
\renewcommand{\mod}{\operatorname{mod}}
\newcommand{\Mod}{\operatorname{Mod}}
\newcommand{\Hom}{\operatorname{Hom}}

\newcommand{\Ext}{\operatorname{Ext}}

\newcommand{\End}{\operatorname{End}}   %%%%new add
\newcommand{\im}{\operatorname{Im}}     %%%%new add
\newcommand{\proj}{\operatorname{proj}}

\newcommand{\Cone}{\operatorname{Cone}}

\providecommand{\add}{\mathop{\rm add}\nolimits}%
\providecommand{\per}{\mathop{\rm per}\nolimits}%
\providecommand{\thick}{\mathop{\rm thick}\nolimits}%

\renewcommand{\k}{\mathbf{k}}
\renewcommand{\ker}{\operatorname{Ker}}
\renewcommand{\mod}{\operatorname{mod}}

\renewcommand{\d}{\mathcal{D}}

\newcommand{\h}{\mathcal{H}}

\newcommand{\x}{\mathcal{X}}
\newcommand{\y}{\mathcal{Y}}
\renewcommand{\t}{\mathcal{T}}

\newcommand{\Rmone}{\uppercase\expandafter{\romannumeral1}}
\newcommand{\Rmtwo}{\uppercase\expandafter{\romannumeral2}}

\usepackage{tikz}

\def\numbers{\begin{enumerate}[label=\arabic*{$^\circ$}.]}
	\def\ends{\end{enumerate}}

\newcommand{\Add}{\operatorname{Add}}
\newcommand{\hocolim}{\operatorname*{hocolim}}
\newcommand{\holim}{\operatorname*{holim}}
\newcommand{\gldim}{\operatorname{gl.dim}}
\newcommand{\ExtProj}{\operatorname{Ext-proj}}
\newcommand{\Ker}{\operatorname{Ker}}
\theoremstyle{plain}
\newtheorem*{introA}{Theorem A}
\newtheorem*{introB}{Theorem B}
\newtheorem*{introC}{Theorem C}
\newtheorem*{introD}{Theorem D}
\theoremstyle{definition}
\newtheorem*{introdefinition}{Definition}
\theoremstyle{plain}

\begin{document}

\title {Local equivalences between triangulated categories}

\author{Bo Le}
\address{Department of Mathematical Sciences, 
Tsinghua University, 
100084 Beijing, 
China}
\email{bole\_math@163.com}
	
\author{Bin Zhu}
\address{Department of Mathematical Sciences, 
Tsinghua University, 
100084 Beijing, 
China}
\email{zhu-b@mail.tsinghua.edu.cn}

\begin{abstract}
We give criteria for a triangulated functor to induce equivalences
on finite presilting intervals or extended hearts.
We call such equivalences \emph{local equivalences}.
For a positive integer $d$, we show that a $t$-exact triangulated
functor inducing an equivalence on $d$-hearts also induces an
equivalence on bounded objects, provided that the global dimensions
relative to the hearts are at most $d$.
We prove an analogous result for finite presilting intervals.
To relate these two kinds of local equivalences, we introduce
compatible triples and local adjoint pairs. For a local adjoint
pair $(F,G)$, we give conditions under which $F$ induces an
equivalence on a finite presilting interval if and only if $G$
induces an equivalence on an extended heart.

As an application, we show that a morphism $f\colon A\to B$ between
non-positive dg algebras of global dimension at most $d$ is a
quasi-isomorphism if and only if $H^i(f)$ is an isomorphism for
$1-d\le i\le0$. For a non-positive dg quiver algebra $A$ with
finitely many vertices and all arrows of degree greater than $-d$,
the canonical projection $A\to H^0(A)$ is a quasi-isomorphism
if and only if $H^i(A)=0$ for $1-d\le i<0$.
Further applications include quotient descriptions associated
with $d$-rigid objects, bijections between finite-term silting
subcategories, and an alternative proof of the ST correspondence
for locally finite non-positive dg algebras.
\end{abstract}

\maketitle

\setcounter{tocdepth}{2}
%\tableofcontents

\section*{Introduction}

Every bounded object of a triangulated category with a $t$-structure
is an iterated extension of shifts of objects in its heart \cite{BBD}.
Similarly, every object in the thick closure of a presilting subcategory
is an iterated extension of shifts of objects in that subcategory
\cite{AI12}. In both cases, only finitely many shifts are needed
for any given object, but the range of shifts may vary from one
object to another.

Fix a positive integer $d$. For a full subcategory $\mathcal P$
of a triangulated category $\t$ and integers $a\leq b$, write
\[
\mathcal P^{[a,b]}
=\mathcal P[a]*\mathcal P[a+1]*\cdots*\mathcal P[b].
\]
For a presilting subcategory $\mathcal P$, we call
$\mathcal P^{[a,b]}$ a finite presilting interval.
For a $t$-structure $(\t^{\le0},\t^{\ge0})$ with heart
$\mathcal H$, its \emph{$d$-extended heart}, or \emph{$d$-heart}, is
\[
d\text{-}\mathcal H
=\mathcal H[d-1]*\cdots*\mathcal H
=\t^{\ge1-d}\cap\t^{\le0}.
\]
We refer to equivalences on finite presilting intervals and extended
hearts as local equivalences. For a triangulated functor, we give criteria for fullness,
faithfulness and density of the restricted functor
(see Theorem~\ref{thm:comparison}). For presilting intervals and extended hearts,
we obtain equivalence criteria (see
Corollary~\ref{cor:presilting-quotient-equivalence} and
Proposition~\ref{prop:d-heart-comparison}). We also describe the kernels of
the restricted
functors and obtain equivalences of additive quotients
(see Theorem~\ref{local1} and Corollary~\ref{local2}).

We next consider the passage from local equivalences to triangulated
equivalences. If a $t$-exact triangulated functor induces an equivalence
on the $r$-hearts for every positive integer $r$, then it induces a
triangulated equivalence on bounded objects. Indeed, any two bounded
objects belong, up to a common shift, to the same $r$-heart for some $r$.
An equivalence on a heart does not in general imply a triangulated
equivalence. For bounded silting objects in derived module categories,
Psaroudakis and Vit\'oria show that the associated realization
functor induces an equivalence of bounded derived categories if
and only if the silting object is
tilting \cite[Corollary~5.2]{PV18}. Chen, Han and Zhou give
necessary and sufficient conditions for the realization functor
associated with a Happel--Reiten--Smal\o\ tilt to be an
equivalence \cite[Theorem~A]{CHZ19}.

For a heart $\h$, we use the relative global dimension
$\gldim_{\h}\t$ of Definition~\ref{def:gldim}.
If the $t$-structure is bounded and $\gldim_{\h}\t=1$, then
$\t$ is a hereditary triangulated category \cite[Theorem~2.3]{CR}.
A realization functor $\d^b(\h)\to\t$ exists by
\cite[Corollary~3.3]{Hub16}, and every such functor is a triangulated
equivalence by \cite[Lemma~3.1]{CR}. In particular, $\h$ is hereditary and
$\gldim_{\h}\d^b(\h)=\gldim_{\h}\t=1$.
When $\gldim_{\h}\t\geq2$, the global dimension of $\h$ can be larger
(see Remark~\ref{rem:heart-global-dimensions}). Even equality does
not ensure that a realization functor is an equivalence
(see Example~\ref{ex:sharp-d-heart}).

How far must we extend the hearts to detect a triangulated equivalence
on bounded objects? The following theorem shows that the $d$-hearts suffice
if both relative global dimensions are at most $d$.
Write $\t^b$ for the subcategory of objects bounded with respect to
the given $t$-structure. Left and right completeness are understood
as in Definition~\ref{def:complete}.

\begin{introA}[Theorem~\ref{thm:extension}]
	Let $F:\t_1\to\t_2$ be a $t$-exact triangulated
	functor between triangulated categories with $t$-structures and
	hearts $\h_1$ and $\h_2$. Assume that
	$\gldim_{\h_i}\t_i\le d$ for $i=1,2$.
	If $F$ restricts to an equivalence
	$d\text{-}\h_1\xrightarrow{\sim}d\text{-}\h_2$,
	then it restricts to a triangulated equivalence
	\[
	F:\t_1^b\xrightarrow{\sim}\t_2^b.
	\]
	If, moreover, both $t$-structures are left and right complete and
	$F$ preserves countable products and coproducts, then $F$ is a
	triangulated equivalence.
\end{introA}

For realization functors, it suffices to bound the relative global dimension
of the target category and to require density on the $d$-heart. More
precisely, let $\t$ be a triangulated category
with a bounded $t$-structure and heart $\h$, and let
$F:\d^b(\h)\to\t$ be a realization functor.
If $\gldim_{\h}\t\leq d$, then $F$ is a triangulated equivalence
if and only if its restriction
$F_d:\d^{[-d+1,0]}(\h)\to d\text{-}\h$ is dense
(see Corollary~\ref{cor:realization-d-heart}).
This gives a local version of the density criterion of Chen,
Han and Zhou \cite[Theorem~2.9]{CHZ19}. For $d\geq2$, the $d$-hearts in
Theorem~A cannot in general
be replaced by the $(d-1)$-hearts, even for realization functors
(see Example~\ref{ex:sharp-d-heart}).

For a presilting subcategory $\mathcal P$, we introduce the
global dimension of $\thick(\mathcal P)$ relative to $\mathcal P$
(see Definition~\ref{def:presilting-global-dimension}).
For a finite-dimensional algebra $\Lambda$, this recovers
the usual global dimension of $\Lambda$ when
$\mathcal P=\proj\Lambda$ in $K^b(\proj\Lambda)$.
The following result is the presilting analogue of Theorem~A.

\begin{introB}[Theorem~\ref{prop:adjacent-silting-equivalence}]
	For $i=1,2$, let $\mathcal P_i$ be a presilting subcategory of a
	triangulated category, and put
	$\mathcal S_i=\thick(\mathcal P_i)$. Assume that
	$\gldim_{\mathcal P_i}\mathcal S_i\le d$ for $i=1,2$.
	Let $F:\mathcal S_1\to\mathcal S_2$ be a triangulated functor with
	$F(\mathcal P_1)\subseteq\mathcal P_2$.
	Then $F$ is a triangulated equivalence if and only if it restricts
	to an equivalence
	\[
	F:\mathcal P_1^{[0,d-1]}\xrightarrow{\sim}
	\mathcal P_2^{[0,d-1]}.
	\]
\end{introB}
The relation between silting objects and $t$-structures goes back to
Keller and Vossieck \cite{KV88}, who introduced silting objects in
their study of $t$-structures. For a finite-dimensional algebra
$\Lambda$, K\"onig and Yang established a correspondence between
silting objects in $K^b(\proj\Lambda)$ and bounded $t$-structures
with length hearts on $\d^b(\mod\Lambda)$ \cite{koy}.
A relation between finite presilting intervals and extended hearts
also appears in the study of torsion pairs. Two-term silting complexes
over $\Lambda$ correspond to functorially finite torsion pairs in
$\mod\Lambda$ \cite{AIR14,IJY14}. More generally, $(d+1)$-term
silting complexes correspond to functorially finite $s$-torsion pairs
in the standard $d$-heart $\d^{[-d+1,0]}(\mod\Lambda)$ \cite{G,Z}.

In view of Theorems~A and~B, we ask how equivalences between finite
presilting intervals are related to equivalences between extended
hearts. Let $\t$ be a triangulated category and $\mathcal P$ a
presilting subcategory of $\t$. We call $(\t,\mathcal P)$ a \emph{compatible
pair} if $\mathcal P$ is contravariantly finite in $\t$ and
$(\t_{\mathcal P}^{\le0},\t_{\mathcal P}^{\ge0})$ is a $t$-structure on $\t$
(see Definition~\ref{def:compatible-pair}). These conditions occur naturally
in silting theory. If $\t$ has arbitrary coproducts and $M$ is a silting
object in the sense of \cite[Definition~4.1]{PV18}, then $(\t,\Add(M))$ is a
compatible pair (see also \cite{NSZ19}). Similarly, every ST-triple
$(\mathcal S,\mathcal D,M)$ inside $\t$ gives rise to a compatible pair
$(\t,\add(M))$ (see \cite[Definition~4.3 and Remark~4.4(c)]{AMY19}).
Compatible pairs also occur in the study of AIR tilting subcategories of
extended hearts by Wei and Zhou \cite[Section~2]{WZ25}.

For compatible pairs, finite presilting intervals and extended hearts are
related by quotient constructions. For a finite-dimensional algebra
$\Lambda$ and $\mathcal P=\proj\Lambda$, the functor $H^0$ induces an
equivalence $\mathcal P^{[0,1]}/\mathcal P[1]\simeq\mod\Lambda$ (see
\cite[Proposition~6.2(3)]{IYo} and \cite[Remark~3.1(iii)]{IJY14}). Higher
analogues were obtained by Gupta \cite[Proposition~3.1]{G} for
finite-dimensional algebras and by Mochizuki and Plogmann
\cite[Theorem~2.5]{MP26} for proper connective differential graded (dg)
algebras.

The quotient descriptions above involve two triangulated categories. The
presilting intervals are formed in $\thick(\mathcal P)$, whereas the
extended hearts are taken in a triangulated category $\mathcal C$ equipped
with a $t$-structure. The quotient construction does not require either category to be contained in the other. We may regard both as
triangulated subcategories of a common ambient triangulated category $\t$
whose $t$-structure restricts to the given one on $\mathcal C$. For a fixed
$d$, we are interested only in the restriction of the truncation functor
$\tau^{\geq1-d}$ to the interval $\mathcal P^{[0,d]}$. In particular, we
require neither that $\mathcal P$ induce the given $t$-structure on $\t$ nor
that $\mathcal P$ be contained in $\mathcal C$. For instance, if $A$ is a
proper non-positive dg algebra, every perfect dg $A$-module has
finite-dimensional total cohomology. For the quotient description of the
$d$-heart, it suffices that $\tau^{\geq1-d}A$ have this property, i.e.\ that
$H^i(A)$ be finite-dimensional for $1-d\leq i\leq0$ (see
Example~\ref{exam2}). This motivates the following definition.

\begin{introdefinition}[Definition~\ref{def:compatible-triple}]
	A \emph{compatible triple} is a triple
	$(\t,\mathcal P,\mathcal C)$ consisting of a triangulated
	category $\t$ equipped with a $t$-structure
	$(\t^{\le0},\t^{\ge0})$, a presilting subcategory
	$\mathcal P$, and a triangulated subcategory
	$\mathcal C\subseteq\t$, satisfying the following conditions.
	\begin{enumerate}
		\item[(C1)] The pair
		\[
		(\mathcal C^{\le0},\mathcal C^{\ge0})
		=(\mathcal C\cap\t^{\le0},\mathcal C\cap\t^{\ge0})
		\]
		is a non-degenerate $t$-structure on $\mathcal C$.
		We denote its heart by $\mathcal H$.
		\item[(C2)] We have
		\[
		\mathcal P\subseteq\ExtProj(\t^{\le0})
		=\t^{\le0}\cap{}^\perp\t^{\le-1}.
		\]
		\item[(C3)] The subcategory $H^0(\mathcal P)$ is contained
		in $\mathcal H$, and every $M\in\mathcal H$ admits an
		epimorphism $H^0(P)\twoheadrightarrow M$ with
		$P\in\mathcal P$.
	\end{enumerate}
	A compatible triple is called \emph{$d$-compatible} if
	$\tau^{\ge1-d}(\mathcal P)\subseteq\mathcal C$.
\end{introdefinition}

Here $H^0$ and $\tau^{\ge n}$ denote the zeroth cohomology and
truncation functors for the given $t$-structure on $\t$, respectively. By
Lemma~\ref{lem:compatible-pair-characterization}, $(\t,\mathcal P)$ is a
compatible pair if and only if $(\t,\mathcal P,\t)$ is a compatible triple
with respect to the $t$-structure induced by $\mathcal P$. In this case, the
triple is $d$-compatible for every positive integer $d$.

For a $d$-compatible triple, Proposition~\ref{tau-eqi} shows that truncation
induces an equivalence
\[
\frac{\mathcal P^{[0,d]}}{\mathcal P[d]}
\xrightarrow{\sim}d\text{-}\mathcal H.
\]

We now use this quotient description to compare the two kinds of local
equivalences. Let $(\t_i,\mathcal P_i,\mathcal C_i)$, $i=1,2$, be
$d$-compatible triples with hearts $\mathcal H_i$. Suppose that a
triangulated functor $F\colon\thick(\mathcal P_1)\to\thick(\mathcal P_2)$
takes $\mathcal P_1$ onto $\mathcal P_2$ up to isomorphism. Via the
preceding quotient descriptions, $F$ induces a functor
$\widetilde F\colon d\text{-}\mathcal H_1\to d\text{-}\mathcal H_2$. By
Corollary~\ref{cor:presilting-quotient-equivalence}, $\widetilde F$ is an
equivalence if and only if $F$ restricts to an equivalence between
$\mathcal P_1^{[0,d-1]}$ and $\mathcal P_2^{[0,d-1]}$. When $\widetilde F$
is an equivalence, its right adjoint is a quasi-inverse. This suggests
asking when a triangulated functor $G\colon\mathcal C_2\to\mathcal C_1$
restricts to a right adjoint of $\widetilde F$. Although $F$ and $G$ act on
different pairs of triangulated categories, the ambient categories $\t_1$
and $\t_2$ allow us to make the following definition.

\begin{introdefinition}[Definition~\ref{def:d-compatible-adjunction}]
A \emph{local adjoint pair} between compatible triples
$(\t_i,\mathcal P_i,\mathcal C_i)$, $i=1,2$, consists of triangulated
functors
\[
F\colon\thick(\mathcal P_1)\longrightarrow\thick(\mathcal P_2),
\qquad
G\colon\mathcal C_2\longrightarrow\mathcal C_1
\]
equipped with natural isomorphisms
\[
\Hom_{\t_2}(F(X),Y)
\cong\Hom_{\t_1}(X,G(Y))
\]
for $X\in\thick(\mathcal P_1)$ and $Y\in\mathcal C_2$.
\end{introdefinition}

Write $\mathcal H_i$ for the heart on $\mathcal C_i$ and $\tau_i^{\ge n}$
for the truncation functors on $\t_i$. For a functor $E$, we say that
$E|_{\mathcal X,\mathcal Y}$ is
bijective if $E$ induces bijections on morphisms from
every object of $\mathcal X$ to every object of $\mathcal Y$. We now state
our main theorem.

\begin{introC}[Theorem~\ref{real-func}]
	Let $(F,G)$ be a local adjoint pair between $d$-compatible triples
	$(\t_i,\mathcal P_i,\mathcal C_i)$, $i=1,2$.
	Assume that $\mathcal P_1$ is idempotent complete and that
	$F(\mathcal P_1)\subseteq\mathcal P_2$.
	Then the following conditions are equivalent.
	\begin{enumerate}[(i)]
		\item The subcategory $\mathcal P_2$ is the essential image of
		$F|_{\mathcal P_1}$, and
		$F|_{\mathcal P_1,\mathcal P_1[k]}$ is bijective for
		\mbox{$1-d\le k\le0$}.
		\item The subcategory $\mathcal H_1$ is the essential image of
		$G|_{\mathcal H_2}$, and
		$G|_{\mathcal H_2,\mathcal H_2}$ and
		$G|_{d\text{-}\mathcal H_2,\mathcal H_2[d]}$ are bijective.
		\item The functor $F$ restricts to an equivalence
		$F:\mathcal P_1^{[0,d-1]}\xrightarrow{\sim}
		\mathcal P_2^{[0,d-1]}$.
		\item The functor $G$ restricts to an equivalence
		$G:d\text{-}\mathcal H_2\xrightarrow{\sim}d\text{-}\mathcal H_1$.
	\end{enumerate}
	A local adjoint pair satisfying these equivalent conditions is called a
	\emph{$d$-compatible adjunction}.
	In this case, the following diagram commutes up to a natural isomorphism.
	\[
	\xymatrix@C=3.2pc@R=1.65pc{
		\mathcal P_1^{[0,d]}\ar[r]^{F}\ar[d]_{\tau_1^{\ge1-d}}
		&\mathcal P_2^{[0,d]}\ar[d]^{\tau_2^{\ge1-d}}\\
		d\text{-}\mathcal H_1
		&d\text{-}\mathcal H_2\ar[l]_{G}.
	}
	\]
	Consequently, these functors induce equivalences
	\[
	\frac{\mathcal P_1^{[0,d]}}{\mathcal P_1[d]}
	\simeq\frac{\mathcal P_2^{[0,d]}}{\mathcal P_2[d]}
	\simeq d\text{-}\mathcal H_2\simeq d\text{-}\mathcal H_1.
	\]
	Moreover, the restriction of $G$ in \textup{(iv)} is an
	extriangulated equivalence.
\end{introC}

For a compatible pair $(\t,\mathcal P)$ with heart $\mathcal H$,
Proposition~\ref{tau-eqi} identifies $\mathcal H$ with a quotient of
$\mathcal P^{[0,1]}$. The two global dimensions occurring in Theorems~A
and~B admit a common description in terms of the presilting intervals
containing $\mathcal H$ itself. Indeed,
Proposition~\ref{prop:compatible-dimension-comparison} gives
\[
\gldim_{\mathcal H}\t
=\gldim_{\mathcal P}\thick(\mathcal P)
=\inf\{m\in\mathbb Z_{\geq0}\mid\mathcal H\subseteq\mathcal P^{[0,m]}\}.
\]

When $\mathcal P$ is silting in $\t$, the pair $(\t,\mathcal P)$ is
compatible if and only if $\mathcal P$ admits a right adjacent $t$-structure
in the sense of Iyama and Yang (see \cite[Section~4, Proposition~4.2]{IY}
and Remark~\ref{pair-triple}). We show that such a $t$-structure exists
whenever $\gldim_{\mathcal P}\t$ is finite (see
Proposition~\ref{prop:presilting-dimension-adjacency}). Thus the hypotheses
of Theorem~B already ensure the existence of $t$-structures on
$\mathcal S_1$ and $\mathcal S_2$ satisfying the global dimension bounds in
Theorem~A.

We now apply these results to non-positive dg algebras. For such an algebra
$B$ over a field $\k$, write $\d(B)$ for the derived category of right dg
$B$-modules and $\d_{fd}(B)$ for the full subcategory of objects with
finite-dimensional total cohomology. The standard $t$-structure on $\d(B)$
gives rise to a compatible pair $(\d(B),\Add(B))$ (see
Example~\ref{exam1}\textup{(1)}). A morphism $p\colon B\to C$ of
non-positive dg algebras induces the canonical adjoint pair
\[
p_*=-\otimes_B^{\mathbb L}C\colon
\d(B)\rightleftarrows\d(C)\colon
p^*=\mathbb R\mathrm{Hom}_C({}_BC_C,-).
\]
If $H^i(p)$ is an isomorphism for $1-d\leq i\leq0$, we deduce from Theorem~C
that $p^*$ induces an extriangulated equivalence (see
Theorem~\ref{real-func-Add})
\[
p^*\colon\d^{[1-d,0]}(C)\xrightarrow{\sim}\d^{[1-d,0]}(B).
\]

In addition, if $B$ and $C$ have global dimension at most $d$ in the sense
of Definition~\ref{global-dim-def}, Theorem~B and
Proposition~\ref{prop:compatible-dimension-comparison} show that the same
condition on $H^i(p)$ forces $p$ to be a quasi-isomorphism.

\begin{introD}[Theorem~\ref{fin-dim-thm} and Proposition~\ref{quiver-quasiiso}]\leavevmode
	\begin{enumerate}[(1)]
		\item Let $A$ and $B$ be non-positive dg algebras with
		$\gldim A\le d$ and $\gldim B\le d$. A dg algebra morphism $f:A\to B$
		is a quasi-isomorphism if and only if $H^i(f)$ is an isomorphism
		for every $-d+1\le i\le0$.
        \item Let $A=\k Q$ be a non-positive dg quiver algebra with
        finitely many vertices. Assume that every arrow has degree
        greater than $-d$. Then $A$ is quasi-isomorphic to $H^0(A)$
        if and only if $H^i(A)=0$ for every $-d+1\le i\le-1$.
	\end{enumerate}
\end{introD}

For the canonical projection $A\to H^0(A)$, the global dimension bound on
the target in part~(1) can be omitted (see Corollary~\ref{gl-dim-cor}).
In part~(2), the bound on the arrow degrees implies $\gldim A\le d$
by Proposition~\ref{dgquiver-global-dim}. Part~(2) gives a stopping
criterion for Oppermann's construction of a dg quiver replacement
of a finite-dimensional algebra \cite[Construction~2.6]{Opp17}.
At stage $k$, it suffices to check whether $H^{-k}$ vanishes
(see Remark~\ref{dgquiver-replacement}).

We next apply our results to $d$-rigid and $(d+1)$-cluster-tilting objects. A classical result in cluster-tilting theory identifies the quotient of a
triangulated category by a shifted cluster-tilting subcategory with a module
category \cite{BMR07,KR07,KZ08}. For a rigid object $M$, the corresponding
quotient description holds with the ambient category replaced by
$\add(M)^{[0,1]}$ \cite[Proposition~6.2(3)]{IYo}. In Theorem~\ref{n-rigid}
we obtain a higher analogue of this result for $d$-rigid objects by
constructing a local equivalence before passing to the quotient.
Let $\t$ be an idempotent complete algebraic triangulated category and let
$M\in\t$ be $d$-rigid, i.e.\ $\Hom_{\t}(M,M[j])=0$ for $1\leq j\leq d$. Let
$B_M$ be the non-positive truncation of a dg endomorphism algebra of $M$. We
construct a triangulated functor $F\colon\per(B_M)\to\thick(M)$ which
restricts to an equivalence
\[
\add(B_M)^{[0,d]}\xrightarrow{\sim}\add(M)^{[0,d]}.
\]
In addition, if $\Hom_{\t}(M,M[j])$ is finite-dimensional for
$1-d\leq j\leq0$, we obtain an equivalence
\[
\frac{\add(M)^{[0,d]}}{\add(M)[d]}
\simeq\d_{fd}^{[1-d,0]}(B_M).
\]

If $\t$ is Hom-finite and Krull--Schmidt and $M$ is $(d+1)$-cluster-tilting,
then $\add(M)^{[0,d]}=\t$ (see Corollary~\ref{clus}\textup{(1)}). In this
case, the quotient equivalence also follows from
\cite[Corollary~2.21]{Moc26}. For the generalized cluster categories
$\mathcal C(\Pi)$ associated with $(d+2)$-Calabi--Yau dg algebras $\Pi$, the
corresponding quotient is equivalent to the standard $d$-heart of
$\d_{fd}(\Pi)$ (see Theorem~\ref{cyt}). If $\t$ has arbitrary coproducts and
$M$ is compact, we obtain analogous results for $\Add(M)$ without any
Hom-finiteness assumptions (see Theorem~\ref{n-rigid-Add} and
Corollary~\ref{clus}\textup{(2)}).

Our final application concerns the ST correspondence for locally finite
non-positive dg algebras. Let $A$ be a non-positive dg algebra and let
$p\colon A\to\bar A:=\tau^{\geq1-d}(A)$ be the canonical morphism. By
Theorem~\ref{real-func-Add}, $p^*$ induces an equivalence on the standard
$d$-hearts. In the opposite direction, our comparison theorem for
finite-term silting subcategories (Theorem~\ref{silt-subcategory-bij}) shows
that
\[
p_*=-\otimes_A^{\mathbb L}\bar A\colon
\per(A)\longrightarrow\per(\bar A)
\]
induces a bijection between the isomorphism classes of $(d+1)$-term silting
objects (see Proposition~\ref{silt-bij}). This extends the two-term result
of Br\"ustle and Yang \cite[Proposition~A.3]{BY}. If $A$ is locally finite,
each of the truncations $\tau^{\geq1-d}A$ is proper. Combining these two
results, we reduce the ST correspondence for locally finite non-positive dg
algebras to the proper case. This gives an alternative proof of Fushimi's
theorem \cite[Theorem~B]{Fus24} (see Theorem~\ref{4-bij}).

The paper is organized as follows. In Section~1, we recall the
preliminaries. In Section~2, we give local equivalence criteria
and describe the kernels of the restricted functors. Section~3
is devoted to the passage from local to global equivalences.
In Section~4, we introduce compatible triples and local adjoint
pairs and prove Theorem~C. Section~5 contains the applications
to dg algebras and rigid objects. In Section~6, we study
finite-term silting subcategories and give an alternative proof
of the ST correspondence.
\subsection*{Conventions}
Throughout this paper, $\k$ denotes a field and $d$ a positive integer. All categories are assumed to be additive. All algebraic triangulated categories are assumed to be $\k$-linear and to admit a dg enhancement over $\k$. All subcategories are assumed to be full and closed under isomorphisms and finite direct sums. We write $X\in\x$ to mean that $X$ is an object of $\x$, and $\x\subseteq \y$ to mean that $\x$ is a subcategory of $\y$. For any $X\in \x$, we denote by $\add (X)$ the additive hull of $X$, that is, the smallest additive subcategory of $\x$ containing $X$ and closed under finite direct sums and direct summands. Similarly, we denote by $\Add(X)$ the smallest full subcategory of $\x$ containing $X$ and closed under direct summands and arbitrary  direct sums. For morphisms $f:Y\to Z$ and $g:X\to Y$, we write $f\circ g:X\to Z$ for their composition. For a $\k$-algebra $\Lambda$, by a $\Lambda$-module we always mean a right $\Lambda$-module. We denote by $\Mod \Lambda$ the category of $\Lambda$-modules, and by $\mod \Lambda$ its full subcategory of finitely generated $\Lambda$-modules.
The shift functor in a triangulated category is denoted by $[1]$. For any two subcategories $\x$ and $\y$ of a triangulated category $\t$, we denote by $\x*\y$ the subcategory of $\t$ consisting of objects $Z$ such that there is a triangle
\begin{equation*}
\begin{tikzcd}[column sep=2.5em]
X \arrow[r] &
Z \arrow[r] &
Y \arrow[r] &
X[1]
\end{tikzcd},
\end{equation*}
with $X\in\x$ and $Y\in\y$. For a subcategory or a set of objects $S$ of $\t$, we denote by $\thick(S)$ the \emph{thick subcategory} of $\t$ generated by $S$, that is, the smallest triangulated subcategory of $\t$ containing $S$ and closed under isomorphisms and direct summands.

\section{Preliminaries}
In this section, we recall some notions and results about silting objects, simple-minded collections, $t$-structures and
dg algebras.

\subsection{Silting objects, simple-minded collections and \texorpdfstring{$t$}{t}-structures.}
For silting objects, we follow \cite{AI12,KV88}.

\begin{definition} Let $\t$ be a triangulated category and let $M$ be an object in $\t$.
	
	$(1)$ $M$ is said to be \emph{presilting} if $\Hom_{\t}(M, M[n])=0$ for all $n>0$.
	
	$(2)$ $M$ is said to be \emph{silting} if it is presilting and $\t=\thick (M)$.
	
	$(3)$ $M$ is said to be \emph{tilting} if it is silting and $\Hom_{\t}(M,M[n])=0$ for all $n<0$.
\end{definition}

\noindent Two silting objects $M$ and $M^{\prime}$ of $\t$ are said to be \emph{equivalent} if $\mathrm{add}(M)=\mathrm{add}(M^{\prime})$.
A full additive subcategory $\mathcal P$ of a triangulated category $\t$
is called \emph{presilting} if $\mathcal P=\add\mathcal P$ and
$\Hom_{\t}(\mathcal P,\mathcal P[i])=0$ for all $i>0$.
It is called \emph{silting} if, in addition,
$\thick(\mathcal P)=\t$.

\begin{definition}[{\cite[Definition~3.2]{koy}, cf.\ \cite{AN09}}]
A collection of objects $X_1,\ldots,X_n$ in $\t$ is said to be
\emph{simple-minded} if the following conditions hold for
$1\leq i,j\leq n$.
	
	$(1)$ $\Hom_{\t}(X_{i},X_{j}[m])=0$ for all $m<0$,
	
	$(2)$ $\End (X_{i})$ is a division algebra and $\Hom_{\t}(X_{i},X_{j})$ vanishes for $i\neq j$,
	
	$(3)$ $X_{1},\ldots,X_{n}$ generate $\t$, i.e., $\t=\thick (X_{1},\ldots,X_{n})$.
\end{definition}
For example, if $\Lambda$ is a finite-dimensional algebra, then a complete 
collection of pairwise non-isomorphic simple $\Lambda$-modules forms a 
simple-minded collection in the bounded derived category 
$\d^b(\mod \Lambda)$.
\begin{definition}[{\cite{BBD}}]
	A \emph{$t$-structure} on a triangulated category $\t$ is a pair
	$(\t^{\leq 0},\t^{\geq 0})$ of full subcategories of $\t$ satisfying the following conditions.
	\begin{enumerate}[(1)]
		\item $\t^{\leq 0}[1]\subseteq\t^{\leq 0}$ and
		$\t^{\geq 0}\subseteq\t^{\geq 0}[1]$;
		\item $\Hom_\t(\t^{\leq 0},\t^{\geq 0}[-1])=0$;
		\item for every $Z\in\t$, there exists a triangle
		\begin{equation*}
\begin{tikzcd}[column sep=2.5em]
X \arrow[r] &
Z \arrow[r] &
Y \arrow[r] &
X[1]
\end{tikzcd}
\end{equation*}
		with $X\in\t^{\leq 0}$ and $Y\in\t^{\geq 0}[-1]$.
	\end{enumerate}
\end{definition}

The \emph{heart} of a $t$-structure
$(\t^{\leq 0},\t^{\geq 0})$ is the full subcategory
$\mathcal A=\t^{\leq 0}\cap\t^{\geq 0}$,
which is an abelian category. Denote by
$H^0:\t\to\mathcal A$ the corresponding cohomological functor.
For any integer $k$, we write
\[
	\t^{\leq k}=\t^{\leq 0}[-k],
	\qquad
	\t^{\geq k}=\t^{\geq 0}[-k].
\]
For $X\in\t$ and $k\in\mathbb Z$, write $H^k(X)=H^0(X[k])$.
Let $\tau^{\leq k}$ and $\tau^{\geq k}$ denote the corresponding
truncation functors.
For a heart $\mathcal H$ and an integer $r\ge1$, write
\[
r\text{-}\mathcal H
=\mathcal H[r-1]*\cdots*\mathcal H
=\t^{\ge1-r}\cap\t^{\le0}
\]
for the \emph{$r$-extended heart}, or \emph{$r$-heart}, of the
given $t$-structure; cf.\ \cite[Definition~1.3]{Z}.
We also set $0\text{-}\mathcal H=\{0\}$.
Since $r\text{-}\mathcal H$ is extension-closed, it inherits the
extriangulated structure of $\t$; see
\cite[Proposition~3.22 and Remark~2.18]{NP19}.

\begin{definition}\label{def:truncated-subcategory}
	Let $(\t^{\leq0},\t^{\geq0})$ be a $t$-structure on $\t$,
	$\mathscr X$ a full subcategory of $\t$, and
	$k\in\mathbb Z$. The full subcategories
	$\tau^{\geq k}\mathscr X$ and $\tau^{\leq k}\mathscr X$
	are defined by
	\[
	\tau^{\geq k}\mathscr X
	:=\{M\in\t\mid M\cong\tau^{\geq k}(X)
	\text{ for some }X\in\mathscr X\}
	\]
	and
	\[
	\tau^{\leq k}\mathscr X
	:=\{M\in\t\mid M\cong\tau^{\leq k}(X)
	\text{ for some }X\in\mathscr X\}.
	\]
\end{definition}

\begin{definition}[{\cite[Section~1.3]{BBD}}]\label{def:nondegenerate}
	A $t$-structure $(\t^{\leq 0},\t^{\geq 0})$ is
	\emph{left non-degenerate} if
	$\bigcap_{n\in\mathbb Z}\t^{\leq n}=0$,
	and \emph{right non-degenerate} if
	$\bigcap_{n\in\mathbb Z}\t^{\geq n}=0$.
	It is \emph{non-degenerate} if it is both left and right
	non-degenerate.
\end{definition}

\begin{remark}
	For a non-degenerate $t$-structure, an object $M\in\t$ satisfies:
	\begin{enumerate}[(1)]
		\item $M=0$ if and only if $H^n(M)=0$ for every $n\in\mathbb Z$;
		\item $M\in\t^{\leq 0}$ if and only if $H^n(M)=0$ for every $n>0$;
		\item $M\in\t^{\geq 0}$ if and only if $H^n(M)=0$ for every $n<0$.
	\end{enumerate}
\end{remark}

\begin{definition}
	A $t$-structure $(\t^{\leq 0},\t^{\geq 0})$ is \emph{bounded} if
	$\t=\bigcup_{i,j\in\mathbb Z}
	\bigl(\t^{\leq i}\cap\t^{\geq j}\bigr)$.
\end{definition}

\begin{remark}
	A bounded $t$-structure is determined by its heart $\mathcal A$. Indeed,
	\[
		\t^{\leq 0}
		=
		\bigcup_{n\geq 0}
		\mathcal A[n]\ast\cdots\ast\mathcal A[1]\ast\mathcal A,
		\qquad
		\t^{\geq 0}
		=
		\bigcup_{n\geq 0}
		\mathcal A\ast\mathcal A[-1]\ast\cdots\ast\mathcal A[-n].
	\]
	In particular, every bounded $t$-structure is non-degenerate.
\end{remark}

For a full subcategory \(\mathcal X\) of a triangulated category \(\t\), put
\[
\t_{\mathcal X}^{\leq 0}
=
\{Y\in\t\mid
\Hom_{\t}(\mathcal X,Y[i])=0\text{ for all }i>0\}
\]
and
\[
\t_{\mathcal X}^{\geq 0}
=
\{Y\in\t\mid
\Hom_{\t}(\mathcal X,Y[i])=0\text{ for all }i<0\}.
\]
Whenever
$
(\t_{\mathcal X}^{\leq 0},\t_{\mathcal X}^{\geq 0})
$
is a \(t\)-structure on \(\t\), we refer to it as the \(t\)-structure
induced by \(\mathcal X\).

For a \(t\)-structure
\((\t^{\leq 0},\t^{\geq 0})\), write
\[
\ExtProj(\t^{\leq 0})
:=
\t^{\leq 0}\cap{}^\perp\bigl(\t^{\leq 0}[1]\bigr).
\]

Let $\t_1$ and $\t_2$ be triangulated categories with
$t$-structures $(\t_1^{\le0},\t_1^{\ge0})$ and
$(\t_2^{\le0},\t_2^{\ge0})$, respectively.
A triangulated functor $F:\t_1\to\t_2$ is called
\emph{$t$-exact} if
\[
F(\t_1^{\le0})\subseteq\t_2^{\le0}
\quad\text{and}\quad
F(\t_1^{\ge0})\subseteq\t_2^{\ge0}
\]
(see \cite[1.3.16]{BBD}).
Such a functor commutes with the truncation functors and
restricts to an exact functor between the hearts.
\subsection{Non-positive dg algebras.}
Let $A$ be a differential graded (dg) $\k$-algebra, and denote by $\d(A)$
the derived category of right dg $A$-modules; see \cite{dg94}.
Its shift functor is induced by the usual shift of dg modules.

Write $\per(A)=\thick_{\d(A)}(A)$.
Let $\d^b(A)$ and $\d_{fd}(A)$ denote the full subcategories
of $\d(A)$ consisting of dg $A$-modules with bounded cohomology
and finite-dimensional total cohomology, respectively. A $\k$-algebra $A$ can be viewed as a dg
algebra concentrated in degree 0. In this case, we have $\d (A)= \d (\Mod A)$ and $\per (A)= K^{b}(\proj A)$. If $A$ is a
finite-dimensional algebra, then $\d_{fd}(A)= \d^{b} (\mod A)$.

\begin{definition}
A dg $\k$-algebra $A$ is said to be 
\begin{enumerate}
	\item \emph{non-positive}  if  $A^i=0$ for all $i>0$;
	\item \emph{proper} if $A$ has finite-dimensional total cohomology;
	\item \emph{locally finite} if $H^{i}(A)$ is finite-dimensional for every $i\in \mathbb{Z}$.
\end{enumerate}
\end{definition}

We next recall the definition of a dg quiver algebra; see, for example,
\cite[Section~2]{Opp17} and \cite[Section~3.2]{Tom25}.
Let \(Q\) be a graded quiver with vertex set \(Q_0\) and arrow set
\(Q_1\). Throughout, we assume that \(Q_0\) is finite and allow
infinitely many arrows of any given degree.
For \(i\in\mathbb Z\), denote by \(Q_1^i\) the set of arrows of degree \(i\),
and put
\[
Q_1^{\le i}=\bigcup_{j\le i}Q_1^j,
\qquad
Q_1^{>i}=\bigcup_{j>i}Q_1^j.
\]
The path algebra \(\k Q\) is graded by declaring the degree of a path to be
the sum of the degrees of its arrows. We denote by \(\k Q_{\ge r}\) the
\(\k\)-subspace spanned by paths of length at least \(r\).

A \emph{dg quiver algebra} (or \emph{dg path algebra}) is a dg algebra
whose underlying graded algebra is the path algebra \(\k Q\) of a graded
quiver \(Q\), and whose differential satisfies \(d(e_v)=0\) for every
vertex idempotent \(e_v\). The differential is then determined by its
values on the arrows and the graded Leibniz rule.

We call \(\k Q\) a \emph{finite dg quiver algebra} if \(Q_1\) is finite.
It is non-positive if
\(Q_1^{>0}=\emptyset\). Its differential is
\emph{minimal} if
\[
d(\alpha)\in\k Q_{\ge2}
\qquad\text{for every }\alpha\in Q_1.
\]
Our grading convention is cohomological and is therefore opposite to the
homological grading convention used in \cite{Opp17}.

For a non-positive dg algebra $A$, the canonical projection
$A\to H^0(A)$ is a homomorphism of dg $\k$-algebras. We can view a module over $H^0(A)$ as a dg module over $A$ via this homomorphism.
This defines a natural functor $\Mod (H^0 (A)) \to \d (A)$.  
\begin{proposition}[{\cite[Proposition~2.1]{KY}}]\label{derived-cat}
	Let $A$ be a non-positive dg $\k$-algebra.
	\begin{enumerate}
		\item Let $\d^{\leq 0}$, respectively $\d^{\geq 0}$,
		denote the full subcategory of $\d (A)$ which consists of objects $M$ such that $H^{i}(M)=0$ for $i>0$, respectively for $i<0$. Then $(\d^{\leq 0},\d^{\geq 0})$ is a $t$-structure on $\d (A)$. Moreover,
		taking $H^0$ is an equivalence from the heart to $\Mod (H^0 (A))$, and the natural functor $\Mod (H^0 (A)) \to \d (A)$ induces a quasi-inverse to this equivalence. 
		\item The $t$-structure in (1) restricts to a $t$-structure  $(\d^{\leq 0}_{fd},\d^{\geq 0}_{fd})$ on $\d_{fd}(A) $ whose heart is ${\rm fdmod}\text{-}H^0(A)$ (i.e., the full subcategory of $\Mod(H^0(A))$ consisting of finite-dimensional modules).
	\end{enumerate}
\end{proposition}

\begin{remark}\label{truncation}
	In the case of the above proposition, $A$ is a silting object of $\per (A)$, $(\d^{\leq 0},\d^{\geq 0})$ is non-degenerate and $(\d^{\leq 0}_{fd},\d^{\geq 0}_{fd})$ is bounded. When $H^0(A)$ is finite-dimensional, ${\rm fdmod}\text{-}H^0(A)$ is precisely $\mod H^0(A)$.

	We use the same symbols $\tau^{\leq k}$ and $\tau^{\geq k}$
    for the standard truncations of complexes as for the truncation
    functors of a $t$-structure.
    For a non-positive dg algebra $A$, the standard truncations
    of dg $A$-modules induce the truncation functors of the standard
    $t$-structure on $\d(A)$ (see \cite[proof of Proposition~2.1]{KY}).
\end{remark}

\section{Local equivalences}

In this section, we will give some criteria for the fullness, faithfulness, and density of the restriction of a triangulated functor to certain subcategories. These results have several useful applications to extended hearts and presilting intervals.

\subsection{Iterated extensions}

Let $\t$  be a triangulated category. For any subcategory $\mathcal{M}$ and  any integers $i\le j$, we define the full subcategory
$$
\mathcal{M}^{[i,j]}:=\mathcal{M}[i]*\mathcal{M}[i+1]*\cdots *\mathcal{M}[j].
$$

\begin{notations}
    Let $F\colon\t_1 \to \t_2$ be a triangulated functor between triangulated categories $\t_1$ and $\t_2$. Let $\mathcal{A}$ and $\mathcal{B}$ be full subcategories of $\t_1$. 
    \begin{itemize}
        \item We say that $F\vert{}_{\mathcal{A}, \mathcal{B}}$ is injective (surjective, bijective) if for any objects $A \in \mathcal{A}$ and $B \in \mathcal{B}$, the map induced by $F$,
        \[\Hom_{\t_1}(A, B) \longrightarrow \Hom_{\t_2}(F(A), F(B)),\]
        is injective (surjective, bijective, respectively).
        \item We denote by $\Hom_{\t_1}(\mathcal{A}, \mathcal{B})$ the class of all morphisms $f\colon A \to B$ in $\t_1$ such that $A \in \mathcal{A}$ and $B \in \mathcal{B}$.
        \item We denote by $\ker(F\vert{}_{\mathcal{A}, \mathcal{B}})$ the class of all morphisms $f \in \operatorname{Hom}_{\t_1}(\mathcal{A}, \mathcal{B})$ such that $F(f) = 0$.
    \end{itemize}
\end{notations}
We first record the following lemma.

\begin{lemma}\label{lem:four}
	Let $\mathcal A$, $\mathcal B$, $\mathcal X$, and $\mathcal Y$ be full
	subcategories of $\t_1$, and $n$ an integer.
	Set $\mathcal C=\mathcal A*\mathcal B$.
	\begin{enumerate}[(1)]
		\item If $F|_{\mathcal A,\mathcal Y[n]}$ and $F|_{\mathcal B,\mathcal Y[n]}$ are surjective and $F|_{\mathcal B,\mathcal Y[n+1]}$ is injective, then $F|_{\mathcal C,\mathcal Y[n]}$ is surjective.
		\item If $F|_{\mathcal A,\mathcal Y[n]}$ and $F|_{\mathcal B,\mathcal Y[n]}$ are injective and $F|_{\mathcal A,\mathcal Y[n-1]}$ is surjective, then $F|_{\mathcal C,\mathcal Y[n]}$ is injective.
		\item If $F|_{\mathcal X,\mathcal A[n]}$ and $F|_{\mathcal X,\mathcal B[n]}$ are surjective and $F|_{\mathcal X,\mathcal A[n+1]}$ is injective, then $F|_{\mathcal X,\mathcal C[n]}$ is surjective.
		\item If $F|_{\mathcal X,\mathcal A[n]}$ and $F|_{\mathcal X,\mathcal B[n]}$ are injective and $F|_{\mathcal X,\mathcal B[n-1]}$ is surjective, then $F|_{\mathcal X,\mathcal C[n]}$ is injective.
	\end{enumerate}
\end{lemma}

\begin{proof}
	For $C\in\mathcal C$, we can choose a triangle
	\begin{equation*}
\begin{tikzcd}[column sep=2.5em]
A \arrow[r] &
C \arrow[r] &
B \arrow[r] &
A[1]
\end{tikzcd}
\end{equation*}
	with $A\in\mathcal A$ and $B\in\mathcal B$.
	For $Y\in\mathcal Y$, apply $\Hom_{\t_1}(-,Y[n])$ and compare the
	resulting long exact sequence with the corresponding one in $\t_2$.
	The surjective and injective forms of the Four Lemma give (1) and (2),
	respectively. Parts (3) and (4) follow dually by applying
	$\Hom_{\t_1}(X,-)$ for $X\in\mathcal X$.
\end{proof}

\begin{lemma}\label{lem:iterated}
	Let $\mathcal A_0,\ldots,\mathcal A_r$ and $\mathcal B_0,\ldots,\mathcal B_s$ be full subcategories of $\t_1$, and put
	\[
	\mathcal A=\mathcal A_0*\cdots*\mathcal A_r,
	\qquad
	\mathcal B=\mathcal B_0*\cdots*\mathcal B_s.
	\]
	Let $n\in\mathbb Z$.
	\begin{enumerate}[(1)]
		\item Suppose that $F|_{\mathcal A_i,\mathcal B_j[n]}$ is surjective for all $i,j$, and that $F|_{\mathcal A_i,\mathcal B_j[n+1]}$ is injective for all $(i,j)\ne(0,s)$. Then $F|_{\mathcal A,\mathcal B[n]}$ is surjective.
		\item Suppose that $F|_{\mathcal A_i,\mathcal B_j[n]}$ is injective for all $i,j$, and that $F|_{\mathcal A_i,\mathcal B_j[n-1]}$ is surjective for all $(i,j)\ne(r,0)$. Then $F|_{\mathcal A,\mathcal B[n]}$ is injective.
	\end{enumerate}
	Consequently, $F|_{\mathcal A,\mathcal B[n]}$ is bijective if the hypotheses of both parts are satisfied.
\end{lemma}

\begin{proof}
	We prove (1). For $0\le\ell\le s$, set
	$\mathcal B_{\le\ell}=\mathcal B_0*\cdots*\mathcal B_\ell$.
	Fix $0\le i\le r$. We prove by induction on $\ell$ that
	$F|_{\mathcal A_i,\mathcal B_{\le\ell}[n]}$ is surjective, and that
	$F|_{\mathcal A_i,\mathcal B_{\le\ell}[n+1]}$ is injective whenever
	$\ell<s$ or $i>0$. For $\ell=0$, these statements follow from the
	hypotheses.

	Suppose $1\le\ell\le s$. Since $\ell-1<s$, the induction hypothesis
	ensures that $F|_{\mathcal A_i,\mathcal B_{\le\ell-1}[n]}$ is surjective
	and $F|_{\mathcal A_i,\mathcal B_{\le\ell-1}[n+1]}$ is injective.
	Together with the assumed surjectivity of
	$F|_{\mathcal A_i,\mathcal B_\ell[n]}$, Lemma~\ref{lem:four}(3) shows that
	$F|_{\mathcal A_i,\mathcal B_{\le\ell}[n]}$ is surjective.
	If $\ell<s$ or $i>0$, then
	$F|_{\mathcal A_i,\mathcal B_\ell[n+1]}$ is also injective by hypothesis.
	Lemma~\ref{lem:four}(4) therefore shows that
	$F|_{\mathcal A_i,\mathcal B_{\le\ell}[n+1]}$ is injective.
	Applying Lemma~\ref{lem:four}(1) successively to
	$\mathcal A_0*\cdots*\mathcal A_r$ proves (1).
	The map $F|_{\mathcal A_0,\mathcal B_s[n+1]}$ is not used.
	
	Part (2) is dual. In the dual iteration, the only map not used is $F|_{\mathcal A_r,\mathcal B_0[n-1]}$.
\end{proof}

The following theorem gives criteria for fullness, faithfulness, and density of the restriction of $F$ to certain subcategories.

\begin{theorem}\label{thm:comparison}
	Let $\mathcal M_0,\ldots,\mathcal M_d$ be full subcategories of $\t_1$.
	Denote by $\mathcal N_i$ the essential image of $F|_{\mathcal M_i}$,
	and write
	\[
	\mathcal E=\mathcal M_0*\cdots*\mathcal M_d,
	\qquad
	\mathcal E'=\mathcal N_0*\cdots*\mathcal N_d.
	\]
	Then the following hold.
	\begin{enumerate}[(1)]
		\item If $F|_{\mathcal M_i,\mathcal M_j}$ is surjective for all $i,j$, and $F|_{\mathcal M_i,\mathcal M_j[1]}$ is injective for all $(i,j)\ne(0,d)$, then $F|_{\mathcal E}$ is full.
		\item If $F|_{\mathcal M_i,\mathcal M_j}$ is injective for all $i,j$, and $F|_{\mathcal M_i,\mathcal M_j[-1]}$ is surjective for all $(i,j)\ne(d,0)$, then $F|_{\mathcal E}$ is faithful.
		\item If $F|_{\mathcal M_i,\mathcal M_j[1]}$ is surjective whenever $i>j$, and $F|_{\mathcal M_i,\mathcal M_j[2]}$ is injective whenever $i-j\ge2$, then
		$F|_{\mathcal E}\colon\mathcal E\longrightarrow\mathcal E'$
		is dense.
	\end{enumerate}
\end{theorem}

\begin{proof}
	Parts (1) and (2) follow from Lemma~\ref{lem:iterated} with $n=0$.
	
	We now prove (3). For convenience, put
	\[
	\mathcal E_r=\mathcal M_0*\cdots*\mathcal M_r,
	\qquad
	\mathcal E'_r=\mathcal N_0*\cdots*\mathcal N_r.
	\]
	We prove by induction on $r$ that
	$F|_{\mathcal E_r}\colon\mathcal E_r\to\mathcal E'_r$ is dense.
	The case $r=0$ is clear. Fix $1\le r\le d$ and let $Z'\in\mathcal E'_r$.
	By the induction hypothesis, there is a triangle
	\begin{equation*}
\begin{tikzcd}[column sep=2.5em]
F(Z_{r-1}) \arrow[r] &
Z' \arrow[r] &
F(M_r) \arrow[r,"{\delta'}"] &
F(Z_{r-1})[1]
\end{tikzcd}
\end{equation*}
	with $Z_{r-1}\in\mathcal E_{r-1}$ and $M_r\in\mathcal M_r$.
	We can lift $\delta'$ to a morphism
	$\delta\colon M_r\to Z_{r-1}[1]$ because
	$F|_{\mathcal M_r,\mathcal E_{r-1}[1]}$ is surjective by the hypotheses
	and Lemma~\ref{lem:iterated}(1). Complete $\delta$ to a triangle
	\begin{equation*}
\begin{tikzcd}[column sep=2.5em]
Z_{r-1} \arrow[r] &
Z \arrow[r] &
M_r \arrow[r,"{\delta}"] &
Z_{r-1}[1]
\end{tikzcd}.
\end{equation*}
	Then \(Z\in\mathcal E_r\). The image of this triangle under \(F\) is isomorphic to the triangle defining \(Z'\). Hence \(F(Z)\cong Z'\), completing the induction.
\end{proof}

We apply Theorem~\ref{thm:comparison} first to $\mathcal M^{[0,d]}$.

\begin{lemma}\label{lem:full-dense}
	Let $\mathcal M$ be a full subcategory
	of $\t_1$. Denote by $\mathcal N$ the essential image of
	$F|_{\mathcal M}$. If
	\[
	F_d=F|_{\mathcal M^{[0,d]}}\colon
	\mathcal M^{[0,d]}\longrightarrow\mathcal N^{[0,d]}
	\]
	is full, then it is dense.
\end{lemma}

\begin{proof}
	For $0\le r\le d$, put $\mathcal E_r=\mathcal M^{[0,r]}$
	and $\mathcal E'_r=\mathcal N^{[0,r]}$.
	We prove by induction on $r$ that
	$F|_{\mathcal E_r}\colon\mathcal E_r\to\mathcal E'_r$ is dense.
	The case $r=0$ is clear. Fix $1\le r\le d$ and let $Z'\in\mathcal E'_r$.
	By the induction hypothesis, there is a triangle
	\begin{equation*}
\begin{tikzcd}[column sep=2.5em]
F(Z_{r-1}) \arrow[r] &
Z' \arrow[r] &
F(M[r]) \arrow[r,"{\delta'}"] &
F(Z_{r-1})[1]
\end{tikzcd}
\end{equation*}
	with $Z_{r-1}\in\mathcal E_{r-1}$ and $M\in\mathcal M$.
	Since $M[r],Z_{r-1}[1]\in\mathcal M^{[0,d]}$ and $F_d$ is full,
	we can lift $\delta'$ to a morphism $\delta:M[r]\to Z_{r-1}[1]$.
	Completing $\delta$ to a triangle, we obtain $Z\in\mathcal E_r$
	with $F(Z)\cong Z'$.
\end{proof}

\begin{corollary}
\label{cor:increasing-equivalence}
\label{local-equivalence}
	Let $\mathcal M$ be a subcategory
	of $\t_1$. Denote by $\mathcal N$ the essential image of
	$F|_{\mathcal M}$, and write
	$F_d:=F|_{\mathcal M^{[0,d]}}\colon
	\mathcal M^{[0,d]}\longrightarrow\mathcal N^{[0,d]}$.
	Then the following are equivalent.
	\begin{enumerate}[(1)]
		\item $F|_{\mathcal M,\mathcal M[k]}$ is bijective for every $k\in[-d,d]$.
		\item The functor
		$F_d\colon\mathcal M^{[0,d]}\longrightarrow\mathcal N^{[0,d]}$
		is fully faithful.
		\item The functor $F_d$ is an equivalence.
	\end{enumerate}
\end{corollary}

\begin{proof}
	The implication (1)$\Rightarrow$(2) follows from
	Theorem~\ref{thm:comparison}(1) and (2) with
	$\mathcal M_i=\mathcal M[i]$, and (2)$\Rightarrow$(3) follows from
	Lemma~\ref{lem:full-dense}. Finally, (3)$\Rightarrow$(1) follows
	by restricting to the shifted generators.
\end{proof}

For shifts in decreasing order, we obtain the following corollary.

\begin{corollary}\label{cor:decreasing}
	Let $\mathcal M$ be a subcategory
	of $\t_1$. Denote by $\mathcal N$ the essential image of
	$F|_{\mathcal M}$, and set
	\[
	F_d^-:=F|_{\mathcal M[d]*\cdots*\mathcal M}\colon
	\mathcal M[d]*\cdots*\mathcal M
	\longrightarrow
	\mathcal N[d]*\cdots*\mathcal N,
	\qquad
	\Phi_k:=F|_{\mathcal M,\mathcal M[k]}.
	\]
	Then the following statements hold.
	\begin{enumerate}[(1)]
		\item $F_d^-$ is full if $\Phi_k$ is surjective for $k\in[-d,d]$ and injective for $k\in[-d+2,d+1]$;
		\item $F_d^-$ is faithful if $\Phi_k$ is injective for $k\in[-d,d]$ and surjective for $k\in[-d-1,d-2]$;
		\item $F_d^-$ is dense if $\Phi_k$ is surjective for $k\in[2,d+1]$ and injective for $k\in[4,d+2]$.
	\end{enumerate}
	Conditions indexed by an empty interval are vacuous.
\end{corollary}

\begin{proof}
	Apply Theorem~\ref{thm:comparison} to $\mathcal M_i=\mathcal M[d-i]$. Under the canonical shift identifications, $F|_{\mathcal M_i,\mathcal M_j[n]}$ corresponds to $\Phi_{i-j+n}$.
\end{proof}

\subsection{Kernels and quotient equivalences}
If $\mathcal S$ is a class of morphisms in an additive category, then
$\langle\mathcal S\rangle$ denotes the ideal generated by $\mathcal S$.
Throughout this subsection, let $F:\t_1\to\t_2$ be a triangulated
functor and $\mathcal M$ a full subcategory of $\t_1$.
Denote by $\mathcal N$ the essential image of $F|_{\mathcal M}$, and write
\[
F_d:=F|_{\mathcal M^{[0,d]}}:
\mathcal M^{[0,d]}\longrightarrow\mathcal N^{[0,d]}.
\]

\begin{theorem}\label{local1}
	Assume that $F|_{\mathcal M,\mathcal M[k]}$ is bijective for every
	$k\in[-d+1,d]$. Then $F_d$ is dense, and
	\begin{equation}\label{eq:increasing-sandwich}
		\left\langle\Ker\bigl(F|_{\mathcal M[d],\mathcal M}\bigr)\right\rangle
		\subseteq
		\Ker F_d
		\subseteq
		\left\langle\Hom_{\t_1}(\mathcal M[d],\mathcal M)\right\rangle.
	\end{equation}
	Moreover,
	\[
	\Ker F_d
	=
	\left\langle\Hom_{\t_1}(\mathcal M[d],\mathcal M)\right\rangle
	\quad\Longleftrightarrow\quad
	F|_{\mathcal M[d],\mathcal M}=0.
	\]
	Furthermore, $F_d$ is full if and only if $F|_{\mathcal M,\mathcal M[-d]}$ is surjective. If $F_d$ is full, then
	\begin{equation}\label{eq:increasing-kernel}
		\Ker F_d
		=
		\left\langle\Ker\bigl(F|_{\mathcal M[d],\mathcal M}\bigr)\right\rangle,
	\end{equation}
	and $F_d$ induces an equivalence
	\[
	\frac{\mathcal M^{[0,d]}}{\Ker F_d}
	\xrightarrow{\sim}
	\mathcal N^{[0,d]}.
	\]
\end{theorem}

\begin{proof}
	By Theorem~\ref{thm:comparison}(3) with $\mathcal M_i=\mathcal M[i]$,
	the functor $F_d$ is dense.
	The first inclusion in \eqref{eq:increasing-sandwich} is immediate.
	To prove the second, put
	\[
	\mathcal L=\mathcal M^{[0,d-1]},
	\qquad
	\mathcal R=\mathcal M^{[1,d]}.
	\]
	By assumption and Lemma~\ref{lem:iterated}, we have
	\[
	F|_{\mathcal L,\mathcal E}\text{ injective},
	\qquad
	F|_{\mathcal L[1],\mathcal R}\text{ surjective},
	\qquad
	F|_{\mathcal M[d],\mathcal R}\text{ injective},
	\]
	where $\mathcal E=\mathcal M^{[0,d]}$.

	Let $f\colon X\to Y$ be a morphism in $\mathcal E$ such that
	$F(f)=0$. Choose triangles
	\begin{equation}
\label{eq:X-triangle}
\begin{tikzcd}[column sep=2.5em]
X_L \arrow[r,"{\alpha}"] &
X \arrow[r,"{\beta}"] &
X_d \arrow[r,"{u}"] &
X_L[1]
\end{tikzcd}
\end{equation}
	and
	\begin{equation}
\label{eq:Y-triangle}
\begin{tikzcd}[column sep=2.5em]
Y_0 \arrow[r,"{r}"] &
Y \arrow[r,"{\delta}"] &
Y_R \arrow[r,"{v}"] &
Y_0[1]
\end{tikzcd}
\end{equation}
	with $X_L\in\mathcal L$, $X_d\in\mathcal M[d]$, $Y_0\in\mathcal M$, and $Y_R\in\mathcal R$. Since $F(f\circ\alpha)=0$, the injectivity of $F|_{\mathcal L,\mathcal E}$ gives $f\circ\alpha=0$. Hence $f=g\circ\beta$ for some $g\colon X_d\to Y$.
	
	Since $F(g)\circ F(\beta)=0$, there is a morphism
	$h'\colon F(X_L[1])\to F(Y)$ such that $F(g)=h'\circ F(u)$.
	By the surjectivity of $F|_{\mathcal L[1],\mathcal R}$, there is a
	morphism $\gamma\colon X_L[1]\to Y_R$ satisfying
	$F(\gamma)=F(\delta)\circ h'$.
	Since $F(\gamma\circ u)=F(\delta\circ g)$ and
	$F|_{\mathcal M[d],\mathcal R}$ is injective, we have
	$\gamma\circ u=\delta\circ g$.
	Moreover, $F(v\circ\gamma)=F(v)\circ F(\delta)\circ h'=0$, so
	$v\circ\gamma=0$ by the injectivity of $F|_{\mathcal L,\mathcal E}$
	applied to $(v\circ\gamma)[-1]$.
	Therefore $\gamma=\delta\circ h$ for some
	$h\colon X_L[1]\to Y$.
	Since $\delta\circ(g-h\circ u)=0$, there is a morphism
	$a\colon X_d\to Y_0$ such that $g=r\circ a+h\circ u$.
	Since $f=g\circ\beta$ and $u\circ\beta=0$, we have
	$f=(g-h\circ u)\circ\beta=r\circ a\circ\beta$.
	This proves the second inclusion in \eqref{eq:increasing-sandwich}.
	\begin{equation*}
\begin{tikzcd}[column sep=2.5em,row sep=2.5em]
X \arrow[r,"{\beta}"] \arrow[d] &
X_d \arrow[r,"{u}"] \arrow[d,"{g}"] \arrow[dl,dashed,"{a}"'] &
X_L[1] \arrow[r,"{-\alpha[1]}"] \arrow[d,"{\gamma}"] \arrow[dl,dashed,"{h}"'] &
X[1] \arrow[d] \\
Y_0 \arrow[r,"{r}"'] & Y \arrow[r,"{\delta}"'] &
Y_R \arrow[r,"{v}"'] & Y_0[1]
\end{tikzcd}.
\end{equation*}
	
	By \eqref{eq:increasing-sandwich}, the equality
	$\Ker F_d=\langle\Hom_{\t_1}(\mathcal M[d],\mathcal M)\rangle$
	holds if and only if $F|_{\mathcal M[d],\mathcal M}=0$.

	If $F|_{\mathcal M,\mathcal M[-d]}$ is surjective, then $F_d$ is full
	by Theorem~\ref{thm:comparison}(1) with $\mathcal M_i=\mathcal M[i]$.
	Conversely, if $F_d$ is full, then $F|_{\mathcal M[d],\mathcal M}$
	is surjective. So $F|_{\mathcal M,\mathcal M[-d]}$ is surjective.
	
	Assume now that $F_d$ is full.
	Then $F|_{\mathcal M,\mathcal M[-d]}$ is surjective.
	Since $F|_{\mathcal M,\mathcal M[k]}$ is bijective for every
	$-d+1\le k\le d$, Lemma~\ref{lem:iterated}(1) implies that
	\begin{equation*}
		F|_{\mathcal M[d],\mathcal R[-1]}\text{ is surjective},
		\qquad
		F|_{\mathcal L[1],\mathcal E}\text{ is surjective}.
	\end{equation*}
	Let $f\colon X\to Y$ be a morphism in $\mathcal E$ such that
	$F(f)=0$, and choose triangles as in \eqref{eq:X-triangle}
	and \eqref{eq:Y-triangle}.
	As above, there are morphisms $g\colon X_d\to Y$ and
	$h'\colon F(X_L[1])\to F(Y)$ such that
	$f=g\circ\beta$ and $F(g)=h'\circ F(u)$.
	Since $F|_{\mathcal L[1],\mathcal E}$ is surjective,
	we can lift $h'$ to a morphism $h_1\colon X_L[1]\to Y$.
	Set $g_0=g-h_1\circ u$. Then $F(g_0)=0$ and $f=g_0\circ\beta$.
	Since $F(\delta\circ g_0)=0$ and $F|_{\mathcal M[d],\mathcal R}$
	is injective, we have $\delta\circ g_0=0$.
	Hence $g_0=r\circ a_1$ for some $a_1\colon X_d\to Y_0$.
	Since $F(r)\circ F(a_1)=F(g_0)=0$, there is a morphism
	$c'\colon F(X_d)\to F(Y_R[-1])$ such that
	$F(a_1)=F(v[-1])\circ c'$.
	Since $F|_{\mathcal M[d],\mathcal R[-1]}$ is surjective,
	we can lift $c'$ to a morphism
	$c\colon X_d\to Y_R[-1]$.
	Then $a_0:=a_1-v[-1]\circ c$ belongs to
	$\Ker(F|_{\mathcal M[d],\mathcal M})$.
	Since $r\circ v[-1]=0$, we have
	$f=g_0\circ\beta=r\circ a_1\circ\beta=r\circ a_0\circ\beta$,
	and hence
	\[
	\Ker F_d
	\subseteq
	\left\langle\Ker\bigl(F|_{\mathcal M[d],\mathcal M}\bigr)\right\rangle.
	\]
	The reverse inclusion is immediate, so \eqref{eq:increasing-kernel} holds.
	
	Since $F_d$ is full and dense, it induces the asserted quotient equivalence.
\end{proof}

\begin{corollary}\label{local-kernel}
 Assume that $F|_{\mathcal M,\mathcal M[k]}$ is bijective for
$-d+1\le k\le d$. Then the ideal $I:=\Ker F_d$ satisfies $I^2=0$.
 In addition, if $F|_{\mathcal M,\mathcal M[-d]}$ is surjective,
 then $F_d$ is full and dense. It therefore induces an equivalence
 \[
 \overline F_d:\frac{\mathcal M^{[0,d]}}{I}
 \xrightarrow{\sim}\mathcal N^{[0,d]}.
 \]
 Consequently, $F_d$ detects isomorphisms and induces a bijection
 between the isomorphism classes of objects in $\mathcal M^{[0,d]}$
 and $\mathcal N^{[0,d]}$. It also preserves and reflects
 indecomposability, and hence induces a bijection between the
 isomorphism classes of indecomposable objects.
\end{corollary}

\begin{proof}
	Let $f:X\to Y$ and $g:Y\to Z$ belong to $I$.
    By \eqref{eq:increasing-sandwich}, $f$ factors through an object
    of $\mathcal M$, say $f=b\circ a$ with $b:M\to Y$ and
    $M\in\mathcal M$.
    By Lemma~\ref{lem:iterated}\textup{(2)},
    $F|_{\mathcal M,\mathcal M^{[0,d]}}$ is injective.
    Thus $F(g\circ b)=0$ implies $g\circ b=0$, and hence $g\circ f=0$.
    This proves $I^2=0$.
	
	Under the additional surjectivity assumption, $F_d$ is full
	and dense by Theorem~\ref{local1}.
	It therefore induces the quotient equivalence. If $F_d(f)$ is invertible,
	fullness lifts its inverse to a morphism $g$. Both
	$g\circ f-\mathrm{id}_X$ and $f\circ g-\mathrm{id}_Y$ belong to $I$.
	Since $I^2=0$, the composites $g\circ f$ and $f\circ g$
	are invertible, and hence so is $f$.
	Density gives surjectivity on isomorphism classes. Conversely,
	if $F_d(X)\cong F_d(Y)$, fullness lifts this isomorphism to a
	morphism $X\to Y$, which is invertible by the preceding argument.
	This gives injectivity on isomorphism classes.
	
	If $F_d(X)\cong U'\oplus V'$ with $U',V'\in\mathcal N^{[0,d]}$,
    density gives $U,V\in\mathcal M^{[0,d]}$ with
    $F_d(U)\cong U'$ and $F_d(V)\cong V'$. The preceding argument
	then gives $X\cong U\oplus V$. Since $F_d$ also reflects zero
	objects, it preserves and reflects indecomposability.
\end{proof}

 \begin{corollary}\label{local2}
	Assume that $F|_{\mathcal M,\mathcal M[k]}$ is bijective for every
	$-d+1\le k\le d$.
	If one of the following conditions holds:
	\begin{enumerate}[(1)]
		\item $F|_{\mathcal M,\mathcal M[-d]}$ is surjective;
		\item $\Hom_{\t_1}(\mathcal M,\mathcal M[k])=0$ for $1\le k\le d$,
	\end{enumerate}
	then $F$ induces an equivalence
	\[
	\frac{\mathcal M^{[0,d]}}{\mathcal M[d]}
	\xrightarrow{\sim}
	\frac{\mathcal N^{[0,d]}}{\mathcal N[d]}.
	\]
\end{corollary}
\begin{proof}
	For convenience, put $\mathcal E=\mathcal M^{[0,d]}$ and
	$\mathcal E'=\mathcal N^{[0,d]}$.
	Write $[\mathcal M[d]]$ for the ideal of morphisms factoring
	through objects of $\mathcal M[d]$, and similarly for
	$[\mathcal N[d]]$. Let
	$\overline F:\mathcal E/\mathcal M[d]\longrightarrow\mathcal E'/\mathcal N[d]$
	be the induced functor. It is dense by Theorem~\ref{local1}.
	
	First assume that $F|_{\mathcal M,\mathcal M[-d]}$ is surjective.
	By Theorem~\ref{local1}, $F|_{\mathcal E}$ is full.
	Let $f\colon X\to Y$ be a morphism in $\mathcal E$ such that
	$F(f)$ factors through an object of $\mathcal N[d]$.
	By fullness, there are $M\in\mathcal M$,
	$a\colon X\to M[d]$, and $b\colon M[d]\to Y$ such that
	$F(f)=F(b)\circ F(a)$.
	Then $f-b\circ a\in\Ker(F|_{\mathcal E})\subseteq[\mathcal M[d]]$
	by Theorem~\ref{local1}, so $f\in[\mathcal M[d]]$.
	Therefore
	\[
	F^{-1}([\mathcal N[d]])=[\mathcal M[d]].
	\]
	Thus $\overline F$ is fully faithful.
	
	Now assume that $\Hom_{\t_1}(\mathcal M,\mathcal M[k])=0$
	for $1\le k\le d$.
	Then $\Hom_{\t_2}(\mathcal N,\mathcal N[k])=0$ for these $k$
	by the hypotheses. Set $\mathcal L=\mathcal M^{[0,d-1]}$.
	By Lemma~\ref{lem:iterated}, we have
	\begin{equation}\label{eq:presilting-mixed-comparison}
		F|_{\mathcal L,\mathcal E}\quad\text{is bijective}.
	\end{equation}
	For $X,Y\in\mathcal E$, choose a triangle
	\begin{equation*}
\begin{tikzcd}[column sep=2.5em]
M_X[d-1] \arrow[r,"{u}"] &
X_L \arrow[r,"{a}"] &
X \arrow[r,"{c}"] &
M_X[d]
\end{tikzcd}
\end{equation*}
	with $X_L\in\mathcal L$ and $M_X\in\mathcal M$.
	Since $\Hom_{\t_1}(\mathcal L,\mathcal M[d])=0$, every
	morphism from $X$ to an object of $\mathcal M[d]$ factors
	through $c$. Applying $\Hom_{\t_1}(-,Y)$ to the triangle,
	we have $\ker a^*=\im c^*=[\mathcal M[d]](X,Y)$ and
	$\im a^*=\ker u^*$. Hence $a^*$ induces the isomorphism
	\[
	\Hom_{\mathcal E/\mathcal M[d]}(X,Y)
	\cong
	\ker\!\left(
	\Hom_{\t_1}(X_L,Y)\xrightarrow{u^*}
	\Hom_{\t_1}(M_X[d-1],Y)
	\right).
	\]
	Applying $F$ to the triangle and repeating the argument, we obtain
	the corresponding isomorphism in $\mathcal E'/\mathcal N[d]$.
	By \eqref{eq:presilting-mixed-comparison}, $F$ induces isomorphisms
	on the two Hom groups, and hence on their kernels. Thus $\overline F$
	is fully faithful, and hence an equivalence.
\end{proof}

For presilting subcategories, the preceding corollary gives the
following equivalence criterion.

\begin{corollary}\label{cor:presilting-quotient-equivalence}
	Assume that $\mathcal M$ and $\mathcal N$ are presilting
	subcategories.
	Then the following conditions are equivalent.
	\begin{enumerate}[(i)]
		\item $F|_{\mathcal M,\mathcal M[k]}$ is bijective for every
		$-d+1\le k\le0$.
		\item $F$ restricts to an equivalence
		$F:\mathcal M^{[0,d-1]}\xrightarrow{\sim}
		\mathcal N^{[0,d-1]}$.
		\item $F$ induces an equivalence
		\[
		\overline F:
		\frac{\mathcal M^{[0,d]}}{\mathcal M[d]}
		\xrightarrow{\sim}
		\frac{\mathcal N^{[0,d]}}{\mathcal N[d]}.
		\]
	\end{enumerate}
\end{corollary}

\begin{proof}
	Since $\mathcal M$ and $\mathcal N$ are presilting,
	\textup{(i)}$\Longleftrightarrow$\textup{(ii)} follows from
	Corollary~\ref{cor:increasing-equivalence} for $d>1$;
	the case $d=1$ is immediate.
	The implication \textup{(i)}$\Rightarrow$\textup{(iii)} follows
	from the vanishing case of Corollary~\ref{local2}.
	
	Conversely, suppose \textup{(iii)} holds. Since $\mathcal M$ is presilting,
	$\Hom_{\t_1}(\mathcal M[j],\mathcal M[d])=0$
	for $0\le j\le d-1$, and similarly for $\mathcal N$.
	Passing to the quotients therefore does not
	change the morphism groups from $M[j]$ to $M'$, for
	$M,M'\in\mathcal M$, or their images under $F$.
	Since $\overline F$ is fully faithful,
	$F|_{\mathcal M[j],\mathcal M}$ is bijective for $0\le j\le d-1$.
	Thus \textup{(i)} holds.
\end{proof}

\subsection{Equivalence criterion for extended hearts}

In this subsection, we give a criterion for a $t$-exact triangulated
functor to induce an equivalence between extended hearts.

\begin{proposition}\label{prop:d-heart-comparison}
	Let
	$F:\t_1\to\t_2$ be a $t$-exact triangulated functor
	between triangulated categories with hearts
	$\mathcal H_1$ and $\mathcal H_2$.
	Assume that $\mathcal H_2$ is the essential image of
	$F|_{\mathcal H_1}$.
	Then the following conditions are equivalent.
	\begin{enumerate}[(1)]
		\item The restriction
		$F_d:=F|_{d\text{-}\mathcal H_1}:d\text{-}\mathcal H_1
		\longrightarrow d\text{-}\mathcal H_2$ is an equivalence.
		\item Both $F|_{\mathcal H_1,\mathcal H_1}$ and
		$F|_{(d-1)\text{-}\mathcal H_1,\mathcal H_1[d]}$
		are bijective.
	\end{enumerate}
If $F|_{\mathcal H_1,\mathcal H_1[k]}$ is bijective for
$0\le k\le d$ and $F|_{\mathcal H_1,\mathcal H_1[d+1]}$
is injective when $d>2$, then $F_d$ is an equivalence.
Conversely, if $F_d$ is an equivalence, then
$F|_{\mathcal H_1,\mathcal H_1[k]}$ is bijective for
$0\le k\le d$.
\end{proposition}

\begin{proof}
Assume \textup{(1)}. We first show that for all
$X,Y\in d\text{-}\mathcal H_1$, the map
\[
\Hom_{\t_1}(X,Y[1])\longrightarrow
\Hom_{\t_2}(F(X),F(Y)[1])
\]
induced by $F$ is bijective.

For injectivity, let $\delta:X\to Y[1]$ satisfy $F(\delta)=0$
and complete it to a triangle
$Y\to E\xrightarrow{p}X\xrightarrow{\delta}Y[1]$.
Since $F(p)$ has a section and $E\in d\text{-}\mathcal H_1$,
full faithfulness of $F_d$ implies that $p$ has a section.
Thus $\delta=0$.

For surjectivity, complete a morphism $\delta':F(X)\to F(Y)[1]$
to a triangle
\[
F(Y)\xrightarrow{u'}E'\longrightarrow F(X)
\xrightarrow{\delta'}F(Y)[1].
\]
Since $E'\in d\text{-}\mathcal H_2$, we may identify $E'$ with $F(E)$
for some $E\in d\text{-}\mathcal H_1$. Lift $u'$ to $u:Y\to E$
and complete it to a triangle $Y\xrightarrow{u}E\to C\to Y[1]$.
Comparing triangles gives an isomorphism $F(C)\xrightarrow{\sim}F(X)$.
Now $C\in\t_1^{\ge-d}\cap\t_1^{\le0}$ and
$F(H^{-d}(C))\cong H^{-d}(F(C))=0$.
Faithfulness on $\mathcal H_1$ gives $H^{-d}(C)=0$, so
$C\in d\text{-}\mathcal H_1$.
The comparison isomorphism therefore lifts to an isomorphism $C\to X$.
Identifying $C$ with $X$ via this isomorphism, we obtain a connecting
morphism $X\to Y[1]$ mapping to $\delta'$.
Taking $Y=B[d-1]$ with $B\in\mathcal H_1$ gives the required
bijection for $X\in(d-1)\text{-}\mathcal H_1$.
Together with full faithfulness on $\mathcal H_1$, this proves
\textup{(2)}.

Conversely, assume \textup{(2)}. The restriction of $F$ to the hearts
is an exact equivalence, so it induces isomorphisms on $\Ext^1$.
For $2\le k\le d$ and $A,B\in\mathcal H_1$, apply \textup{(2)} to
$A[d-k]$ and $B[d]$. Thus $F|_{\mathcal H_1,\mathcal H_1[k]}$
is bijective for $0\le k\le d$. For $k<0$ both Hom groups vanish.
This proves \textup{(1)} for $d=1$. For $d>1$,
Corollary~\ref{cor:decreasing}\textup{(1)} and \textup{(2)}
with parameter $d-1$ show that $F_d$ is fully faithful.

The restriction of $F$ to the $(d-1)$-hearts is dense by assumption
if $d=2$ and by Corollary~\ref{cor:decreasing}\textup{(3)} with
parameter $d-2$ if $d>2$. Thus every $Z\in d\text{-}\mathcal H_2$
fits into a triangle
\[
F(B)[d-1]\longrightarrow Z\longrightarrow F(X)
\xrightarrow{\delta'}F(B)[d]
\]
with $B\in\mathcal H_1$ and $X\in(d-1)\text{-}\mathcal H_1$.
By \textup{(2)}, $\delta'$ lifts to a morphism $X\to B[d]$.
Completing this morphism to a triangle shows that $Z$ lies in the
essential image of $F_d$. This proves \textup{(1)}.

We have already proved the necessary condition for $0\le k\le d$.
The sufficient condition is immediate for $d=1$ and follows from
Corollary~\ref{cor:decreasing} with parameter $d-1$ for $d>1$.
\end{proof}

\begin{remark}\label{rem:d-heart-extriangulated}
Whenever $F_d$ in Proposition~\ref{prop:d-heart-comparison} is an
equivalence, it is an equivalence of the induced extriangulated
categories. Indeed, $F$ preserves triangles, and the proof above
shows that it induces isomorphisms on extensions
(see also \cite[Definition~2.11 and Proposition~2.13]{NOS}).
Under the same assumption, for all $X,Y\in d\text{-}\mathcal H_1$
the functor $F$ induces isomorphisms
\[
\Hom_{\t_1}(X,Y[i])\xrightarrow{\sim}
\Hom_{\t_2}(F(X),F(Y)[i])\qquad(i\le1).
\]
For $i\le0$, this follows by replacing $Y[i]$ with
$\tau^{\le0}(Y[i])\in d\text{-}\mathcal H_1$ and using the truncation
adjunction and $t$-exactness of $F$.
\end{remark}

\section{From local equivalences to global equivalences}
In this section, we study when equivalences on extended hearts or finite silting
intervals determine triangulated equivalences.

\subsection{Completeness and unbounded extensions}
\label{sec:completeness}

Let \((\t^{\le0},\t^{\ge0})\) be a $t$-structure on a triangulated
category \(\t\), with heart \(\h\). Denote the truncation functors by
\(\tau^{\le n}\) and \(\tau^{\ge n}\) for \(n\in\mathbb Z\). We write
\[
  \t^b=
  \bigcup_{i\le j}\bigl(\t^{\ge i}\cap\t^{\le j}\bigr),\qquad
  \t^+=\bigcup_{i\in\mathbb Z}\t^{\ge i},\qquad
  \t^-=\bigcup_{j\in\mathbb Z}\t^{\le j}.
\]
To pass from bounded objects to unbounded objects, we use completeness of the $t$-structures. Homotopy limits and
homotopy colimits of sequences are understood in the sense of \cite{BN93}.

\begin{definition}[{\cite[Definition~6.2 and Remark~6.3(ii)]{PV18}}]\label{def:complete}
A $t$-structure on a triangulated category \(\t\) with countable products is
\emph{left complete} if
\[
  X\cong \holim_{n\to\infty}\tau^{\ge -n}X
\]
for every \(X\in\t\). Dually, a $t$-structure on a triangulated category
\(\t\) with countable coproducts is \emph{right complete} if
\[
  \hocolim_{n\to\infty}\tau^{\le n}X\cong X
\]
for every \(X\in\t\).
\end{definition}

\begin{definition}[{cf.\ \cite[Definition~1]{PS15},
\cite[Definition~1.2.2(1)]{Bon16} and
\cite[Definition~A.14]{AN21}}]\label{def:smashing}
A $t$-structure on a triangulated category \(\t\) with coproducts is
\emph{smashing} if \(\t^{\ge0}\) is closed under coproducts, and
\emph{countably smashing} if \(\t^{\ge0}\) is closed under countable
coproducts. Dually, a $t$-structure on a triangulated category \(\t\) with
products is \emph{cosmashing} if \(\t^{\le0}\) is closed under products, and
\emph{countably cosmashing} if \(\t^{\le0}\) is closed under countable
products.
\end{definition}

\begin{remark}\label{rem:completeness-criterion}
It follows from the definitions that a left (resp.\ right) complete
$t$-structure is left (resp.\ right) non-degenerate. The converse holds
if the $t$-structure is countably cosmashing (resp.\ countably smashing).
For right completeness, this follows from the proof of
\cite[Lemma~7.6]{Nee25}, which uses only right non-degeneracy.
The case of left completeness follows by duality.
\end{remark}

\begin{definition}[{\cite[Definition~2.2]{Kos26}}]\label{def:gldim}
Let \(\t\) be a triangulated category with a $t$-structure and heart \(\h\).
The \emph{global dimension of \(\t\) relative to \(\h\)}, denoted by
\(\gldim_{\h}\t\), is the smallest non-negative integer \(m\) such that
\[
  \Hom_{\t}(X,Y[i])=0
  \qquad
  \text{for all }X,Y\in\h\text{ and all }i>m.
\]
If no such integer exists, we set \(\gldim_{\h}\t=\infty\).
\end{definition}

\begin{remark}\label{rem:gldim-comparison}
	When the $t$-structure is bounded, this invariant agrees with
	the global dimension of the $t$-structure in
	\cite[Definition~3.3]{CLZ23}.
In this case, the heart \(\h\) determines the integral
slicing \(\mathcal P_{\h}\). The global dimension function for slicings was
introduced by Ikeda--Qiu and studied further by Qiu \cite{IQ23,Qiu}. Definition~3.1 of \cite{Qiu}, applied to the integral slicing
\(\mathcal P_{\h}\), gives
$\operatorname{gldim}\mathcal P_{\h}=\gldim_{\h}\t$.
\end{remark}
We now give conditions for an equivalence on $d$-hearts to extend
to a triangulated equivalence.

\begin{theorem}\label{thm:extension}
Let \(\t_1\) and \(\t_2\) be triangulated
categories with $t$-structures and hearts \(\h_1\) and \(\h_2\), respectively.
Assume that $\gldim_{\h_i}\t_i\le d$ for $i=1,2$.
Let
$
  F:\t_1\longrightarrow\t_2
$
be a $t$-exact triangulated functor such that its restriction
\[
  F_d:d\text{-}\h_1\longrightarrow d\text{-}\h_2
\]
is an equivalence. Then the following statements hold.
\begin{enumerate}[(1)]
\item The functor \(F\) restricts to a triangulated equivalence
$F^b:\t_1^b\xrightarrow{\sim}\t_2^b.$

\item
\begin{enumerate}[(a)]
\item If the $t$-structure on \(\t_1\) is right complete and \(F\) preserves
countable coproducts, then the restriction
\[
  F^+:\t_1^+\longrightarrow\t_2^+
\]
is fully faithful. Moreover, if the $t$-structure on \(\t_2\) is
right complete, then \(F^+\) is a triangulated equivalence.

\item If the $t$-structure on \(\t_1\) is left complete and \(F\) preserves
countable products, then the restriction
\[
  F^-:\t_1^-\longrightarrow\t_2^-
\]
is fully faithful. Moreover, if the $t$-structure on \(\t_2\) is
left complete, then \(F^-\) is a triangulated equivalence.
\end{enumerate}

\item If both $t$-structures are left and right complete and \(F\) preserves
countable products and coproducts, then \(F\) is a triangulated equivalence.
\end{enumerate}
\end{theorem}

\begin{proof}
\textup{(1)} Since \(F\) is $t$-exact and \(F_d\) is an equivalence, the restriction of
\(F\) to the hearts is an equivalence \(\h_1\simeq\h_2\). Let
\(X,Y\in\h_1\) and \(i\in\mathbb Z\). The map
\[
  \Hom_{\t_1}(X,Y[i])
  \xrightarrow{\,F\,}
  \Hom_{\t_2}(F(X),F(Y)[i])
\]
is bijective for \(0\le i\le d\) by
Proposition~\ref{prop:d-heart-comparison}.
For \(i>d\), the two Hom spaces vanish by the global-dimension
assumptions. For \(i<0\), both Hom spaces vanish because the objects
lie in the respective hearts. So the above map is bijective
for all \(X,Y\in\h_1\) and all \(i\in\mathbb Z\).

We use the long exact Hom sequences associated with the truncation triangles.
Induction on the lengths of the cohomological intervals then shows that
\(F^b\) is fully faithful. Its essential image is therefore a triangulated
subcategory containing \(\h_2\). Every object of \(\t_2^b\) is a finite
extension of shifts of objects of \(\h_2\), so \(F^b\) is dense and hence
a triangulated equivalence.

\medskip
\noindent\textup{(2)} We prove \textup{(a)}. The proof of \textup{(b)} is dual.
Let \(Z\in\t_1^b\) and \(Y\in\t_1^+\), and choose \(N\in\mathbb Z\) with
\(Z\in\t_1^{\le N}\). Applying \(\Hom_{\t_1}(Z,-)\) to
\begin{equation*}
\begin{tikzcd}[column sep=2.5em]
\tau^{\le N}Y \arrow[r] &
Y \arrow[r] &
\tau^{\ge N+1}Y \arrow[r] &
(\tau^{\le N}Y)[1]
\end{tikzcd}
\end{equation*}
yields \(\Hom_{\t_1}(Z,\tau^{\le N}Y)
\xrightarrow{\sim}\Hom_{\t_1}(Z,Y)\).
Since \(F\) is $t$-exact, \(F(\tau_1^{\le N}Y)\cong\tau_2^{\le N}F(Y)\).
By the same argument in \(\t_2\) and \textup{(1)}, we have
\[
  \Hom_{\t_1}(Z,Y)
  \xrightarrow{\sim}\Hom_{\t_2}(F(Z),F(Y)).
\]

Let now \(X,Y\in\t_1^+\), choose \(a\in\mathbb Z\) with
\(X\in\t_1^{\ge a}\), and put \(X_n=\tau^{\le n}X\) for \(n\ge a\). Right
completeness gives a triangle
\begin{equation*}
\begin{tikzcd}[column sep=2.5em]
\displaystyle \bigoplus_{n\ge a}X_n \arrow[r,"{\,1-s\,}"] &
\displaystyle \bigoplus_{n\ge a}X_n \arrow[r] &
X \arrow[r] &
\displaystyle \left(\bigoplus_{n\ge a}X_n\right)[1]
\end{tikzcd},
\end{equation*}
where \(s\) is induced by the morphisms \(X_n\to X_{n+1}\). Since \(F\)
preserves countable coproducts, we obtain the following triangle:
\begin{equation*}
\begin{tikzcd}[column sep=2.5em]
\displaystyle \bigoplus_{n\ge a}F(X_n) \arrow[r,"{\,1-F(s)\,}"] &
\displaystyle \bigoplus_{n\ge a}F(X_n) \arrow[r] &
F(X) \arrow[r] &
\displaystyle \left(\bigoplus_{n\ge a}F(X_n)\right)[1]
\end{tikzcd}.
\end{equation*}
Apply \(\Hom_{\t_1}(-,Y)\) and \(\Hom_{\t_2}(-,F(Y))\) to the two
triangles, respectively. The isomorphisms already proved for \(X_n\) and
\(X_n[1]\) induce isomorphisms between the terms involving coproducts,
because these Hom functors send coproducts to products. Hence the induced map
\[
\Hom_{\t_1}(X,Y)
\longrightarrow\Hom_{\t_2}(F(X),F(Y))
\]
is an isomorphism.
As \(X,Y\in\t_1^+\) were arbitrary, \(F^+\) is fully faithful.

Assume in addition that the $t$-structure on $\t_2$ is right complete.
We prove that $F^+$ is dense. Let \(Y\in\t_2^{\ge a}\).
Choose a quasi-inverse \(G\) of \(F^b\), and set
\(X_n=G(\tau_2^{\le n}Y)\) for \(n\ge a\).
Applying \(G\) to the canonical maps between the truncations, we obtain
a sequence \(X_a\to X_{a+1}\to\cdots\) with
\(F(X_n)\cong\tau_2^{\le n}Y\). Set
\[
X=\hocolim_{n\ge a}X_n.
\]
Since \(F\) preserves countable coproducts and the $t$-structure on
\(\t_2\) is right complete, we have
\[
F(X)\cong\hocolim_{n\ge a}\tau_2^{\le n}Y\cong Y.
\]
By $t$-exactness,
$F(\tau_1^{\ge a}X)\cong\tau_2^{\ge a}F(X)\cong Y$.
Hence $F^+$ is dense.
This proves \textup{(a)}.

\medskip
\noindent\textup{(3)} By \textup{(2)(b)}, we have a triangulated equivalence
\(F^-:\t_1^-\xrightarrow{\sim}\t_2^-\).
We repeat the argument of \textup{(2)(a)} for the inclusions
\(\t_i^-\subseteq\t_i\), starting from the equivalence \(F^-\).
Since both $t$-structures are right complete and \(F\) preserves
countable coproducts, this proves that \(F\) is fully faithful and dense.
Hence \(F\) is a triangulated equivalence.
\end{proof}

We now apply Theorem~\ref{thm:extension}  to obtain a local version of the density criterion of Chen, Han and Zhou \cite[Theorem 2.9]{CHZ19}.
Recall that a realization functor for a bounded $t$-structure on $\t$
with heart $\h$ is a triangulated functor $F:\d^b(\h)\to\t$ whose
restriction to $\h$ is naturally isomorphic to the inclusion
$\h\hookrightarrow\t$. Such a functor is $t$-exact
(see \cite[Section~3.1]{CR}).

\begin{corollary}\label{cor:realization-d-heart}
	Let $\t$ be a triangulated category with a bounded $t$-structure
	and heart $\h$. Assume that $\gldim_{\h}\t\leq d$, and let
	$F:\d^b(\h)\to\t$ be a realization functor.
	Then the following statements are equivalent.
	\begin{enumerate}[(1)]
		\item $F$ is a triangulated equivalence.
		\item The restriction
		$F_d:\d^{[-d+1,0]}(\h)\to d\text{-}\h$ is an equivalence.
		\item $F_d$ is dense.
	\end{enumerate}
	In this case, $\gldim_{\h}\d^b(\h)=\gldim_{\h}\t$.
\end{corollary}

\begin{proof}
The implications \textup{(1)}$\Rightarrow$\textup{(2)}$\Rightarrow$\textup{(3)}
are clear. Assume \textup{(3)}. For $X,Y\in\h$ and $2\le i\le d$,
complete a morphism $f:X\to Y[i]$ to a triangle
\[
Y[i-1]\longrightarrow Z\longrightarrow X\xrightarrow{f}Y[i].
\]
Since $Z\in d\text{-}\h$, we may identify $Z$ with $F(W)$ for some
$W\in\d^{[1-d,0]}(\h)$. The displayed triangle is the truncation
triangle of $Z$ at degree $-1$. Since $F$ is $t$-exact and restricts
to the identity on $\h$ up to isomorphism, the connecting morphism
in the corresponding truncation triangle of $W$ lifts $f$.
By induction using \cite[Lemma~2.1 and Corollary~2.8]{CHZ19},
$F|_{\h,\h[i]}$ is bijective for $0\le i\le d$ and injective for
$i=d+1$. Thus $F_d$ is an equivalence by
Proposition~\ref{prop:d-heart-comparison}.
Injectivity in degree $d+1$ and the bound $\gldim_{\h}\t\le d$
give $\Ext_{\h}^{d+1}(\h,\h)=0$, so $\gldim_{\h}\d^b(\h)\le d$.
Theorem~\ref{thm:extension}\textup{(1)} now shows that $F$ is a
triangulated equivalence. The equality of global dimensions follows.
\end{proof}

The following example shows that an equivalence on the
$(d-1)$-hearts does not suffice, even for realization functors.

\begin{example}\label{ex:sharp-d-heart}
	Let $d\geq2$ and let $A=\k[t]$ with $|t|=1-d$ and zero differential.
	The standard $t$-structure on $\d_{fd}(A)$ has heart $\mod\k$.
	The triangle
	\[
	A[d-1]\xrightarrow{t}A\longrightarrow\k\longrightarrow A[d]
	\]
	in $\d(A)$ yields
	\[
	\Hom_{\d(A)}(\k,\k[i])\cong
	\begin{cases}
		\k & \text{if }i=0\text{ or }i=d,\\
		0 & \text{otherwise}.
	\end{cases}
	\]
	In particular, $\gldim_{\mod\k}\d_{fd}(A)=d$.
	The canonical projection $A\to\k$ induces a realization functor
	$F:\d^b(\mod\k)\to\d_{fd}(A)$ by restriction of scalars.
	By Proposition~\ref{prop:d-heart-comparison} with $d$ replaced by
	$d-1$, $F$ restricts to an equivalence on the $(d-1)$-hearts.
	However, $F$ is not full since $\Ext^d_{\k}(\k,\k)=0$.
	Let $\Lambda$ be a finite-dimensional algebra of global dimension $d$.
	Taking the product of $F$ with the identity functor on
	$\d^b(\mod\Lambda)$ gives an example in which both global dimensions
	are equal to $d$.
\end{example}
For non-degenerate $t$-structures, Theorem~\ref{thm:extension}
also gives the following corollary.

\begin{corollary}\label{cor:smashing}
Assume the hypotheses of Theorem~\ref{thm:extension}, and suppose that both
$t$-structures are non-degenerate.
\begin{enumerate}[(1)]
\item If both $t$-structures are countably smashing and \(F\) preserves
countable coproducts, then the restriction
\(F^+:\t_1^+\xrightarrow{\sim}\t_2^+\) is a triangulated equivalence.

\item If both $t$-structures are countably cosmashing and \(F\) preserves
countable products, then the restriction
\(F^-:\t_1^-\xrightarrow{\sim}\t_2^-\) is a triangulated equivalence.

\item If both $t$-structures are countably smashing and countably
cosmashing, and $F$ preserves countable products and coproducts,
then \(F:\t_1\xrightarrow{\sim}\t_2\) is a triangulated equivalence.
\end{enumerate}
\end{corollary}

\begin{proof}
This follows immediately from Remark~\ref{rem:completeness-criterion}
and Theorem~\ref{thm:extension}.
\end{proof}

\subsection{Global dimension relative to a silting subcategory}
\label{subsec:adjacent-compatible}

Let $\mathcal P$ be a presilting subcategory of a
triangulated category, and put $\mathcal S=\thick(\mathcal P)$.
Denote by $\Mod\mathcal P$ the category of additive functors
$\mathcal P^{\rm op}\to\mathrm{Ab}$, and by $\mod\mathcal P$ its full
subcategory of finitely presented functors. Thus an object of
$\mod\mathcal P$ admits a presentation
\[
\Hom_{\mathcal P}(-,P_1)\longrightarrow
\Hom_{\mathcal P}(-,P_0)\longrightarrow M\longrightarrow0
\qquad(P_0,P_1\in\mathcal P).
\]
Write
\[
h_{\mathcal P}:\mathcal S\longrightarrow\Mod\mathcal P,
\qquad
X\longmapsto\Hom_{\mathcal S}(-,X)|_{\mathcal P}.
\]

\begin{definition}\label{def:presilting-global-dimension}
 The \emph{global dimension of $\mathcal S$ relative to $\mathcal P$},
 denoted by $\gldim_{\mathcal P}\mathcal S$, is the least integer
 $m\ge0$ such that, for every $M\in\mod\mathcal P$, there exists
 $C\in\mathcal P^{[0,m]}$ satisfying
 \[
 h_{\mathcal P}(C)\cong M,
 \qquad
 \Hom_{\mathcal S}(\mathcal P,C[j])=0
 \quad\text{for all }j\ne0.
 \]
 If no such integer exists, we set
 $\gldim_{\mathcal P}\mathcal S=\infty$.
\end{definition}

For a finite-dimensional algebra $\Lambda$, take
$\mathcal P=\proj\Lambda$ in $\mathcal S=K^b(\proj\Lambda)$.
Evaluation at $\Lambda$ identifies $\mod\mathcal P$ with
$\mod\Lambda$ and sends $h_{\mathcal P}(C)$ to $H^0(C)$.
Thus the conditions in
Definition~\ref{def:presilting-global-dimension} amount to
the existence of a projective resolution of length at most $m$.
In particular, $\gldim_{\mathcal P}\mathcal S=\gldim\Lambda$.

Since $\mathcal P$ is a silting subcategory of $\mathcal S$,
\begin{equation}\label{eq:adjacent-silting-halves}
	\mathcal S=\bigcup_{m\ge0}\mathcal P^{[-m,m]},
	\qquad
	\mathcal S_{\mathcal P}^{\le0}
	=\bigcup_{m\ge0}\mathcal P^{[0,m]}.
\end{equation}
The finite intervals are extension-closed and closed under direct
summands; see \cite[Propositions~2.7--2.8 and Lemma~4.1]{IY}.
We set $\mathcal P^{[a,b]}=0$ when $a>b$.

We prove the extension criterion for presilting subcategories.

\begin{theorem}\label{prop:adjacent-silting-equivalence}
	For $i=1,2$, let
	$\mathcal P_i$ be a presilting subcategory of a
	triangulated category, and write
	$\mathcal S_i=\thick(\mathcal P_i)$.
	Assume that $\gldim_{\mathcal P_i}\mathcal S_i\le d$ for $i=1,2$.
	Let $F:\mathcal S_1\to\mathcal S_2$ be a triangulated functor
	such that $F(\mathcal P_1)\subseteq\mathcal P_2$.
	Then the following conditions are equivalent.
	\begin{enumerate}[(i)]
		\item The functor $F$ restricts to an equivalence
		$F:\mathcal P_1^{[0,d-1]} \xrightarrow{\sim}\mathcal P_2^{[0,d-1]}.$
		\item The functor $F$ is a triangulated equivalence
		$F:\mathcal S_1\xrightarrow{\sim}\mathcal S_2.$
	\end{enumerate}
\end{theorem}
Before proving Theorem~\ref{prop:adjacent-silting-equivalence},
we need the following two lemmas.

\begin{lemma}[{see \cite[Theorem~2.18]{AI12}}]\label{lem:silting-maximality}
 Let $\mathcal P$ be a silting subcategory of a triangulated
 category $\mathcal S$. If $\mathcal Q$ is a presilting
 subcategory of $\mathcal S$ containing $\mathcal P$, then
 $\mathcal Q=\mathcal P$.
\end{lemma}

\begin{lemma}\label{lem:presilting-generator-triangles}
 Let $\mathcal P$ be a presilting subcategory of a triangulated
 category, and write $\mathcal S=\thick(\mathcal P)$.
 Assume that $\gldim_{\mathcal P}\mathcal S\le k$ for some integer $k\ge1$.
 Then every $P\in\mathcal P$ fits into a triangle
 \begin{equation*}
\begin{tikzcd}[column sep=2.5em]
M_P \arrow[r,"{f_P}"] &
P \arrow[r,"{g_P}"] &
N_P \arrow[r] &
M_P[1]
\end{tikzcd}
\end{equation*}
 with $M_P\in\mathcal P^{[1,k-1]}$ and $N_P\in\mathcal P^{[0,k]}$
 such that $\Hom_{\mathcal S}(\mathcal P,N_P[j])=0$ for all $j\ne0$.
 In particular, the map $\Hom_{\mathcal S}(A,f_P):
 \Hom_{\mathcal S}(A,M_P)\to\Hom_{\mathcal S}(A,P)$ is an isomorphism
 for any $A\in\mathcal P^{[1,k-1]}$.
\end{lemma}

\begin{proof}
 By the assumption $\gldim_{\mathcal P}\mathcal S\le k$, there exists
 $N_P\in\mathcal P^{[0,k]}$ such that
 \[
 h_{\mathcal P}(N_P)\cong h_{\mathcal P}(P),
 \qquad
 \Hom_{\mathcal S}(\mathcal P,N_P[j])=0
 \quad\text{for all }j\ne0.
 \]
 Choose an isomorphism
 $\alpha_P:h_{\mathcal P}(P)\xrightarrow{\sim}h_{\mathcal P}(N_P)$.
 By Yoneda's lemma, $\alpha_P=h_{\mathcal P}(g_P)$ for a unique
 morphism $g_P:P\to N_P$.
 Complete $g_P$ to a triangle
 \begin{equation}\label{eq:presilting-generator-triangle}
\begin{tikzcd}[column sep=2.5em]
M_P \arrow[r,"{f_P}"] &
P \arrow[r,"{g_P}"] &
N_P \arrow[r] &
M_P[1]
\end{tikzcd}.
\end{equation}
 For $Q\in\mathcal P$, apply $\Hom_{\mathcal S}(Q,-)$ to
 \eqref{eq:presilting-generator-triangle}. The map
 $\Hom_{\mathcal S}(Q,g_P)=\alpha_P(Q)$ is an isomorphism.
 Moreover, $\Hom_{\mathcal S}(Q,N_P[j])=0$ for $j\ne0$ and
 $\Hom_{\mathcal S}(Q,P[j])=0$ for $j>0$.
 Thus $\Hom_{\mathcal S}(Q,M_P[\ge0])=0$ by the long exact sequence.
 Since $Q\in\mathcal P$ is arbitrary, we have
 $\Hom_{\mathcal S}(\mathcal P,M_P[\ge0])=0$.

 By \eqref{eq:presilting-generator-triangle},
 $M_P\in\mathcal P^{[-1,k-1]}*\mathcal P
 \subseteq\mathcal P^{[-1,k-1]}$.
 We can therefore choose a triangle
 \[
 \begin{tikzcd}[column sep=2.5em]
 L\arrow[r]&M_P\arrow[r]&R\arrow[r]&L[1]
 \end{tikzcd}
 \]
 with $L\in\mathcal P^{[-1,0]}$ and $R\in\mathcal P^{[1,k-1]}$.
 Since $\Hom_{\mathcal S}(\mathcal P,M_P[j])=0$ for $j\ge0$,
 the morphism $L\to M_P$ is zero.
 Thus $M_P$ is a direct summand of $R$, so
 $M_P\in\mathcal P^{[1,k-1]}$.

 For $A\in\mathcal P^{[1,k-1]}$, we have
 $\Hom_{\mathcal S}(A,N_P[-1])=0=\Hom_{\mathcal S}(A,N_P)$
 because $\Hom_{\mathcal S}(\mathcal P,N_P[j])=0$ for $j\ne0$.
 It follows from the long exact Hom sequence of
 \eqref{eq:presilting-generator-triangle} that
 $\Hom_{\mathcal S}(A,f_P)$ is an isomorphism.
\end{proof}

\begin{proof}[Proof of Theorem~\ref{prop:adjacent-silting-equivalence}]
 Assume \textup{(ii)}.
 Then the essential image of $F|_{\mathcal P_1}$ is a silting subcategory
 of $\mathcal S_2$ contained in $\mathcal P_2$.
 By Lemma~\ref{lem:silting-maximality}, $\mathcal P_2$ is the
 essential image of $F|_{\mathcal P_1}$.
 Hence $F$ restricts to the equivalence in \textup{(i)}.

 Conversely, assume \textup{(i)}.
 For $P_2\in\mathcal P_2$, we can choose
 $X\in\mathcal P_1^{[0,d-1]}$ with $F(X)\cong P_2$.
 There is a triangle
 \begin{equation*}
\begin{tikzcd}[column sep=2.5em]
P \arrow[r] &
X \arrow[r,"{b}"] &
X' \arrow[r] &
P[1]
\end{tikzcd}
\end{equation*}
 with $P\in\mathcal P_1$ and $X'\in\mathcal P_1^{[1,d-1]}$.
 Since $\mathcal P_2$ is presilting and
 $F(X')\in\mathcal P_2^{[1,d-1]}$, we have
 $\Hom_{\mathcal S_2}(F(X),F(X'))=0$.
 Thus $F(b)=0$, and so $b=0$ by condition \textup{(i)}.
 Hence $X$ is a direct summand of $P$, so $X\in\mathcal P_1$.
 Therefore $\mathcal P_2$ is the essential image of $F|_{\mathcal P_1}$.

 \needspace{10\baselineskip}
 Fix $P\in\mathcal P_1$. Applying
 Lemma~\ref{lem:presilting-generator-triangles} with $k=d$
 to $P$ and $F(P)$, we obtain triangles
 \[
 \begin{gathered}
 M_P\xrightarrow{f_P}P\xrightarrow{g_P}N_P\longrightarrow M_P[1],\\
 M_{F(P)}\xrightarrow{f_{F(P)}}F(P)
 \xrightarrow{g_{F(P)}}N_{F(P)}\longrightarrow M_{F(P)}[1]
 \end{gathered}
 \]
 with $M_P\in\mathcal P_1^{[1,d-1]}$ and
 $M_{F(P)}\in\mathcal P_2^{[1,d-1]}$ such that
 \[
 \Hom_{\mathcal S_1}(\mathcal P_1,N_P[j])
 =0=\Hom_{\mathcal S_2}(\mathcal P_2,N_{F(P)}[j])
 \qquad(j\ne0).
 \]
 The restriction
 $F:\mathcal P_1^{[1,d-1]}\xrightarrow{\sim}\mathcal P_2^{[1,d-1]}$
 is an equivalence. For any $A\in\mathcal P_2^{[1,d-1]}$,
 we can therefore choose $A_1\in\mathcal P_1^{[1,d-1]}$
 with $F(A_1)\cong A$.
 By Lemma~\ref{lem:presilting-generator-triangles},
 $\Hom_{\mathcal S_1}(A_1,f_P)$ is an isomorphism.
 Since $A_1,M_P,P\in\mathcal P_1^{[0,d-1]}$,
 condition \textup{(i)} implies that $F$ induces isomorphisms on
 $\Hom_{\mathcal S_1}(A_1,M_P)$ and
 $\Hom_{\mathcal S_1}(A_1,P)$.
 Hence $\Hom_{\mathcal S_2}(A,F(f_P))$ is also an isomorphism.
 By Lemma~\ref{lem:presilting-generator-triangles}, the same holds
 for $\Hom_{\mathcal S_2}(A,f_{F(P)})$.
 Since $F(M_P)$ and $M_{F(P)}$ both belong to
 $\mathcal P_2^{[1,d-1]}$, the uniqueness of these factorizations
 gives an isomorphism
 \[
 a_P:F(M_P)\xrightarrow{\sim}M_{F(P)}
 \]
 such that $f_{F(P)}\circ a_P=F(f_P)$.
 Complete $a_P$ and $1_{F(P)}$ to a morphism of triangles
 \[
\begin{tikzcd}[column sep=2.5em,row sep=2.5em]
F(M_P) \arrow[r,"{F(f_P)}"] \arrow[d,"{a_P}"'] &
F(P) \arrow[r,"{F(g_P)}"] \arrow[d,"{1_{F(P)}}"] &
F(N_P) \arrow[r] \arrow[d,"{b_P}"] &
F(M_P)[1] \arrow[d,"{a_P[1]}"]\\
M_{F(P)} \arrow[r,"{f_{F(P)}}"'] &
F(P) \arrow[r,"{g_{F(P)}}"'] &
N_{F(P)} \arrow[r] &
M_{F(P)}[1].
\end{tikzcd}
 \]
 Then $b_P$ is an isomorphism. Hence
 $\Hom_{\mathcal S_2}(\mathcal P_2,F(N_P)[j])
 \cong\Hom_{\mathcal S_2}(\mathcal P_2,N_{F(P)}[j])=0$
 for all $j\ne0$.

 We now prove that $F|_{\mathcal P_1,\mathcal P_1[k]}$
 is bijective for every $k\in\mathbb Z$.
 By \textup{(i)}, $F|_{\mathcal P_1,\mathcal P_1[k]}$ is bijective for
 $1-d\le k\le0$. For $k>0$, the Hom groups on both sides vanish
 because $\mathcal P_1$ and $\mathcal P_2$ are presilting.
 We prove bijectivity in the remaining degrees by descending induction.
 Let $n<1-d$ and assume that $F|_{\mathcal P_1,\mathcal P_1[k]}$
 is bijective for every $k>n$.
 Let $P,Q\in\mathcal P_1$. Since
 $\Hom_{\mathcal S_1}(P,N_Q[j])=0=
 \Hom_{\mathcal S_2}(F(P),F(N_Q)[j])$ for $j=n-1,n$,
 we have natural isomorphisms
 \[
 \begin{aligned}
 \Hom_{\mathcal S_1}(P,M_Q[n])
 &\xrightarrow{\,(f_Q[n])\circ-\,}
 \Hom_{\mathcal S_1}(P,Q[n]),\\
 \Hom_{\mathcal S_2}(F(P),F(M_Q)[n])
 &\xrightarrow{\,F(f_Q[n])\circ-\,}
 \Hom_{\mathcal S_2}(F(P),F(Q)[n]).
 \end{aligned}
 \]
 By the induction hypothesis and
 Corollary~\ref{cor:presilting-quotient-equivalence}, $F$ is fully
 faithful on $\mathcal P_1^{[n+1,0]}$, which contains $P$ and $M_Q[n]$.
 The displayed isomorphisms now show that
 $F|_{\mathcal P_1,\mathcal P_1[n]}$ is bijective,
 completing the induction.
 By Corollary~\ref{cor:increasing-equivalence},
 $F:\mathcal P_1^{[a,b]}\to\mathcal P_2^{[a,b]}$
 is an equivalence for every $a\le b$.
 It follows from \eqref{eq:adjacent-silting-halves} that $F$ is a triangulated equivalence.
\end{proof}

\section{Compatible triples and adjunctions}
In this section, we describe extended hearts as quotients of finite
presilting intervals and study compatible adjunctions.
We also relate compatible pairs to adjacent $t$-structures.
\subsection{Compatible triples and quotient descriptions}\label{add1}

\begin{definition}\label{def:compatible-triple}
	A \emph{compatible triple} is a triple
	$(\t,\mathcal P,\mathcal C)$ consisting of a triangulated
	category $\t$ equipped with a $t$-structure
	$(\t^{\le0},\t^{\ge0})$, a presilting subcategory
	$\mathcal P$, and a triangulated subcategory
	$\mathcal C\subseteq\t$, satisfying the following conditions.
	\begin{enumerate}
		\item[(C1)] The pair
		\[
		(\mathcal C^{\le0},\mathcal C^{\ge0})
		=(\mathcal C\cap\t^{\le0},\mathcal C\cap\t^{\ge0})
		\]
		is a non-degenerate $t$-structure on $\mathcal C$.
		We denote its heart by $\mathcal H$.
		\item[(C2)] The following inclusion holds:
		\[
		\mathcal P\subseteq\ExtProj(\t^{\le0})
		=\t^{\le0}\cap{}^\perp\t^{\le-1}.
		\]
		\item[(C3)] The subcategory $H^0(\mathcal P)$ is contained
		in $\mathcal H$, and every $M\in\mathcal H$ admits an
		epimorphism $H^0(P)\twoheadrightarrow M$ with
		$P\in\mathcal P$.
	\end{enumerate}
 A compatible triple is called \emph{$d$-compatible} if
 $\tau^{\ge1-d}(\mathcal P)\subseteq\mathcal C$.
\end{definition}

\begin{remark}\label{rem:triple-truncation}
	Write $\mathcal A$ for the heart of the given $t$-structure on
	$\t$, so that $\mathcal H=\mathcal C\cap\mathcal A$.
	Throughout this section, $\tau^{\le k}$ and $\tau^{\ge k}$
	for $k\in\mathbb Z$ denote the truncation functors for the given $t$-structure on
	$\t$. Their restrictions to $\mathcal C$ are the truncation
	functors for its induced $t$-structure.
	Note that $d$-compatibility does not require
	$\mathcal P\subseteq\mathcal C$.
\end{remark}

\begin{lemma}\label{lem:compatible-triple-properties}
	Let $(\t,\mathcal P,\mathcal C)$ be a compatible triple.
	For $P\in\mathcal P$ and $Z\in\t$, the functor $H^0$
	induces a natural isomorphism
	\begin{equation}\label{eq:compatible-triple-cohomology}
	\Hom_{\t}(P,Z)
	\xrightarrow{\sim}
	\Hom_{\mathcal A}(H^0(P),H^0(Z)).
	\end{equation}
	For each $P\in\mathcal P$, $H^0(P)$ is projective in
	$\mathcal A$, and hence in $\mathcal H$.
	The functor $H^0|_{\mathcal P}$ is fully faithful.
	Moreover, we have
	\[
	\mathcal C^{\le0}=\{X\in\mathcal C\mid\Hom_{\t}(\mathcal P,X[>0])=0\},
	\quad
	\mathcal C^{\ge0}=\{X\in\mathcal C\mid\Hom_{\t}(\mathcal P,X[<0])=0\}.
	\]
\end{lemma}

\begin{proof}
    Let $P\in\mathcal P$. By condition \textnormal{(C2)},
    $P\in\t^{\le0}$ and $\Hom_{\t}(P,\t^{\le0}[1])=0$.
    By \cite[Propositions~A.3(2)--(3) and~A.4]{Gen23},
    $H^0(P)$ is projective in $\mathcal A$ and $H^0$ induces
    the natural isomorphism \eqref{eq:compatible-triple-cohomology}.
    In particular, $H^0|_{\mathcal P}$ is fully faithful.

    By condition \textnormal{(C3)}, $H^0(P)$ belongs to
    $\mathcal H$. Since the inclusion
    $\mathcal H\hookrightarrow\mathcal A$ is exact by
    condition \textnormal{(C1)}, $H^0(P)$ is also projective
    in $\mathcal H$.
    For $X\in\mathcal C$ and $j\in\mathbb Z$,
    \eqref{eq:compatible-triple-cohomology} gives
    \[
    \Hom_{\t}(P,X[j])
    \cong\Hom_{\mathcal H}(H^0(P),H^j(X)).
    \]
    By condition \textnormal{(C3)}, these groups vanish for all
    $P\in\mathcal P$ if and only if $H^j(X)=0$.
    The descriptions of $\mathcal C^{\le0}$ and $\mathcal C^{\ge0}$
    now follow from the non-degeneracy of the $t$-structure
    on $\mathcal C$.
\end{proof}

% \begin{remark}
% 	The subcategory $\mathcal P$ is determined by the $t$-structure
% 	$(\t^{\le0},\t^{\ge0})$ on $\t$ and the subcategory $\mathcal C$.
% 	More precisely,
% 	$\mathcal P=\{X\in\ExtProj(\t^{\le0})\mid H^0(X)\in\mathcal H\}$.
% 	Indeed, for such an $X$, the projectivity of $H^0(X)$ and
% 	\textnormal{(C3)} give a split epimorphism
% 	$H^0(P)\twoheadrightarrow H^0(X)$.
% 	The preceding proof shows that $H^0$ is fully faithful on
% 	$\ExtProj(\t^{\le0})$.
% 	The splitting therefore lifts to $\t$, making $X$ a direct
% 	summand of $P$.
% 	Since $\mathcal P$ is closed under direct summands, $X\in\mathcal P$.
% \end{remark}

We first describe extended hearts using truncation.

\begin{lemma}\label{dfd-eq}
	Let $(\t,\mathcal P,\mathcal C)$ be a $d$-compatible triple.
	Then $d\text{-}\mathcal H=\tau^{\ge-d+1}(\mathcal P^{[0,d]})$.
\end{lemma}

\begin{proof}
 By condition \textnormal{(C1)}, $\mathcal H$ is closed under
 kernels, cokernels, and extensions in $\mathcal A$.
 For $P\in\mathcal P$, we have $H^j(P)\in\mathcal H$ for $j\ge1-d$
 because $\tau^{\ge1-d}P\in\mathcal C$.

 We first prove that
 $\tau^{\ge1-d}(\mathcal P^{[0,d]})\subseteq d\text{-}\mathcal H$.
 Let $U\in\mathcal P^{[0,d]}$. Then we can choose triangles
 \begin{equation*}
\begin{tikzcd}[column sep=2.5em]
U_{r-1} \arrow[r] &
U_r \arrow[r] &
P_r[r] \arrow[r] &
U_{r-1}[1]
\end{tikzcd}
\qquad(1\le r\le d),
\end{equation*}
 where $U_0=P_0$, $U_d=U$, and $P_0,\ldots,P_d\in\mathcal P$.
 We prove by induction on $r$ that $H^j(U_r)\in\mathcal H$
 for all $j\ge1-d$.
 The case $r=0$ follows from the preceding observation.
 For $r\ge1$, the long exact cohomology sequence contains
 \[
 H^{j-1}(P_r[r])\longrightarrow H^j(U_{r-1})
 \longrightarrow H^j(U_r)\longrightarrow H^j(P_r[r])
 \longrightarrow H^{j+1}(U_{r-1}).
 \]
 For $j\ge1-d$, $H^{j-1}(P_r[r])$ and $H^j(P_r[r])$ lie in $\mathcal H$.
 By the induction hypothesis, $H^j(U_{r-1})$ and $H^{j+1}(U_{r-1})$
 also lie in $\mathcal H$, and so $H^j(U_r)\in\mathcal H$.
 Since $U\in\t^{\le0}$, the truncation $\tau^{\ge1-d}U$ is a finite
 extension of objects in $\mathcal H[d-1],\ldots,\mathcal H$.
 Hence $\tau^{\ge1-d}U\in d\text{-}\mathcal H$.

 We now prove that $d\text{-}\mathcal H\subseteq
 \tau^{\ge1-d}(\mathcal P^{[0,d]})$.
 Let $Y_0\in d\text{-}\mathcal H$.
 We construct $Y_1,\ldots,Y_{d+1}$ recursively such that
 \[
 Y_i\in\t^{\le0},
 \qquad
 H^j(Y_i)\in\mathcal H\quad(j\ge i-d).
 \]
 These conditions hold for $Y_0$.
 Suppose that $Y_i$ has been constructed, where $0\le i\le d$.
 By condition \textnormal{(C3)}, we can choose an epimorphism
 $e_i:H^0(P_i)\twoheadrightarrow H^0(Y_i)$ with $P_i\in\mathcal P$.
 By Lemma~\ref{lem:compatible-triple-properties}, there is a morphism
 $f_i:P_i\to Y_i$ such that $H^0(f_i)=e_i$.
 Complete $f_i$ to a triangle
 \begin{equation*}
\begin{tikzcd}[column sep=2.5em]
Y_{i+1} \arrow[r] &
P_i \arrow[r,"{f_i}"] &
Y_i \arrow[r] &
Y_{i+1}[1]
\end{tikzcd}.
\end{equation*}
 Since $H^0(f_i)$ is an epimorphism, we have $Y_{i+1}\in\t^{\le0}$.
 For $i=0$, the long exact cohomology sequence gives
 $H^j(Y_1)\in\mathcal H$ for all $j\ge2-d$.
 Since $H^{-d}(Y_0)=0$, we also have
 \[
 H^{1-d}(Y_1)\cong
 \ker\bigl(H^{1-d}(P_0)\to H^{1-d}(Y_0)\bigr)\in\mathcal H.
 \]
 Thus $H^j(Y_1)\in\mathcal H$ for all $j\ge1-d$.

 Now let $1\le i\le d$.
 By induction, we have $H^j(Y_i)\in\mathcal H$ for all $j\ge i-d$.
 Applying cohomology to this triangle, we obtain an exact sequence
 \[
 H^{j-1}(P_i)\longrightarrow H^{j-1}(Y_i)
 \longrightarrow H^j(Y_{i+1})\longrightarrow H^j(P_i)
 \longrightarrow H^j(Y_i)
 \]
 for each $j\ge i-d+1$.
 The four outer terms lie in $\mathcal H$ because
 $j-1\ge i-d\ge1-d$.
 Since $\mathcal H$ is closed under kernels, cokernels, and extensions
 in $\mathcal A$, we have $H^j(Y_{i+1})\in\mathcal H$.

 By these triangles, $Y_0\in\mathcal P^{[0,d]}*\t^{\le-d-1}$.
 We can therefore choose a triangle
 \begin{equation*}
\begin{tikzcd}[column sep=2.5em]
Z[-1] \arrow[r] &
X \arrow[r] &
Y_0 \arrow[r] &
Z
\end{tikzcd}
\end{equation*}
 with $X\in\mathcal P^{[0,d]}$ and $Z\in\t^{\le-d-1}$.
 Since $Z[-1]\in\t^{\le-d}$ and $Y_0\in\t^{\ge1-d}$,
 this is a truncation triangle of $X$.
 Thus $Y_0\cong\tau^{\ge1-d}X$.
\end{proof}

This yields the following quotient description.

\begin{proposition}\label{tau-eqi}
	Let $(\t,\mathcal P,\mathcal C)$ be a $d$-compatible triple.
	Then the truncation functor
	$\tau^{\ge-d+1}:\mathcal P^{[0,d]}\longrightarrow d\text{-}\mathcal H$
	induces an equivalence of categories
	\[
	\frac{\mathcal P^{[0,d]}}{\mathcal P[d]}
	\simeq d\text{-}\mathcal H.
	\]
\end{proposition}

\begin{proof}
	By Lemma~\ref{dfd-eq}, the induced functor is dense.
	For each $Z\in\mathcal P^{[0,d]}$, consider the truncation triangle
	\begin{equation*}
\begin{tikzcd}[column sep=2.5em]
K_Z \arrow[r,"{i_Z}"] &
Z \arrow[r,"{q_Z}"] &
\tau^{\ge-d+1}Z \arrow[r] &
K_Z[1]
\end{tikzcd}, \qquad K_Z\in\t^{\le-d}.
\end{equation*}
	By condition \textnormal{(C2)}, we have
	$\Hom_{\t}(\mathcal P^{[0,d]},K_Z[1])=0$ and
	$\Hom_{\t}(\mathcal P^{[0,d-1]},K_Z)=0$.
	For $X,Y\in\mathcal P^{[0,d]}$ and
	$f:\tau^{\ge-d+1}X\to\tau^{\ge-d+1}Y$, we can lift
	$f\circ q_X$ to a morphism $g:X\to Y$ with
	$q_Y\circ g=f\circ q_X$ because $\Hom_{\t}(X,K_Y[1])=0$.
	Applying truncation gives $\tau^{\ge-d+1}(g)=f$,
	so the functor is full.
	
	Now let $g:X\to Y$ be a morphism in $\mathcal P^{[0,d]}$ such that
	$\tau^{\ge-d+1}(g)=0$. Then $q_Y\circ g=0$.
	Hence $g=i_Y\circ h$ for some $h:X\to K_Y$.
	Choose a triangle
	\begin{equation*}
\begin{tikzcd}[column sep=2.5em]
X' \arrow[r] &
X \arrow[r,"{p}"] &
P_X[d] \arrow[r] &
X'[1]
\end{tikzcd}
\end{equation*}
	with $X'\in\mathcal P^{[0,d-1]}$ and $P_X\in\mathcal P$.
	Since $\Hom_{\t}(X',K_Y)=0$, there is a morphism
	$s:P_X[d]\to K_Y$ such that $h=s\circ p$.
	Thus every morphism killed by truncation factors through
	an object of $\mathcal P[d]$.
	Conversely, $\mathcal P[d]\subseteq\t^{\le-d}$ implies
	$\tau^{\ge-d+1}(\mathcal P[d])=0$.
	Thus the kernel consists precisely of morphisms factoring
	through an object of $\mathcal P[d]$, and the required
	equivalence follows from fullness and density.
\end{proof}

The following is the motivating example of compatible triples.

\begin{example}\label{exam2}
	Let $A$ be a non-positive dg algebra such that
	$\dim_{\k}H^i(A)<\infty$ for $-d+1\le i\le0$.
	Then $(\d(A),\add(A),\d_{fd}(A))$ is a $d$-compatible triple.
	By Proposition~\ref{tau-eqi}, truncation induces an equivalence
	\[
	\frac{\add(A)^{[0,d]}}{\add(A)[d]}
	\simeq\d_{fd}^{[-d+1,0]}(A),
	\]
	where the right-hand side is the corresponding $d$-heart.
	In particular, if $A$ is non-positive and locally finite, then both
	$\per(A)$ and $\d_{fd}(A)$ are Hom-finite.
	Indeed, $\per(A)$ is Hom-finite by local finiteness,
	while the equivalence above shows that every bounded
	cohomological interval in $\d_{fd}(A)$ is Hom-finite.
	Since both categories are idempotent complete, they are
	Krull--Schmidt.
\end{example}

\begin{definition}\label{def:compatible-pair}
	Let $\t$ be a triangulated category and $\mathcal P$ a presilting
	subcategory. We call $(\t,\mathcal P)$ a \emph{compatible pair} if
	$\mathcal P$ is contravariantly finite in $\t$ and
	$(\t_{\mathcal P}^{\le0},\t_{\mathcal P}^{\ge0})$
	is a $t$-structure on $\t$.
\end{definition}

\begin{remark}\label{pair-triple}
	If $(\t_{\mathcal P}^{\le0},\t_{\mathcal P}^{\ge0})$ is a
	$t$-structure on $\t$, then it is non-degenerate.
	Indeed, if $X\in\t_{\mathcal P}^{\le n}$ for every $n\in\mathbb Z$,
	then $X\in\t_{\mathcal P}^{\le j-1}$ gives
	$\Hom_{\t}(\mathcal P,X[j])=0$ for every $j\in\mathbb Z$.
	If $X\in\t_{\mathcal P}^{\ge n}$ for
	every $n\in\mathbb Z$, the same vanishing follows from
	$X\in\t_{\mathcal P}^{\ge j+1}$. In either case,
	$X\in\t_{\mathcal P}^{\le0}\cap\t_{\mathcal P}^{\ge1}$, so $X=0$.
	See also \cite[proof of Proposition~4.3]{PV18}.
	If $\mathcal P$ is silting and
	$(\t_{\mathcal P}^{\le0},\t_{\mathcal P}^{\ge0})$ is a
	$t$-structure on $\t$, then $\mathcal P$ is contravariantly finite
	by \cite[Proposition~4.2]{IY}.
\end{remark}

The following lemma relates compatible pairs to compatible triples.

\begin{lemma}\label{lem:compatible-pair-characterization}
	Let $\mathcal P$ be a presilting subcategory of a triangulated
	category $\t$. Suppose that
	$(\t_{\mathcal P}^{\le0},\t_{\mathcal P}^{\ge0})$
	is a $t$-structure on $\t$ with heart $\mathcal H$.
	The following conditions are equivalent.
	\begin{enumerate}[(1)]
		\item $(\t,\mathcal P)$ is a compatible pair.
		\item $(\t,\mathcal P,\t)$ is a compatible triple.
		\item Every $H\in\mathcal H$ admits an epimorphism
		$H^0(P)\twoheadrightarrow H$ for some $P\in\mathcal P$.
	\end{enumerate}
	In this case, $(\t,\mathcal P,\t)$ is $k$-compatible for every
	positive integer $k$.
\end{lemma}

\begin{proof}
	\textup{(1)}$\Rightarrow$\textup{(3)}.
	Let $H\in\mathcal H$ and take a right $\mathcal P$-approximation
	$p:P\to H$ with cone $Z$.
	Since $H$ and $P[1]$ belong to $\t_{\mathcal P}^{\le0}$, so does $Z$.
	Since $\Hom_{\t}(\mathcal P,p)$ is surjective and
	$\Hom_{\t}(\mathcal P,P[1])=0$, the long exact Hom sequence gives
	$\Hom_{\t}(\mathcal P,Z)=0$.
	Thus $Z\in\t_{\mathcal P}^{\le-1}$, and $H^0(p)$ is an epimorphism.

	\textup{(3)}$\Rightarrow$\textup{(2)}.
	Condition \textnormal{(C1)} follows from Remark~\ref{pair-triple}.
	Since $\mathcal P$ is presilting,
	$\mathcal P\subseteq\t_{\mathcal P}^{\le0}$.
	By the definition of $\t_{\mathcal P}^{\le-1}$, we have
	$\Hom_{\t}(\mathcal P,\t_{\mathcal P}^{\le-1})=0$. This gives
	\textnormal{(C2)}, and \textup{(3)} gives \textnormal{(C3)}.

	\textup{(2)}$\Rightarrow$\textup{(1)}.
	Let $X\in\t$. By \textnormal{(C3)}
	and \eqref{eq:compatible-triple-cohomology}, there is a morphism
	$p:P\to X$ with $P\in\mathcal P$ such that $H^0(p)$ is an
	epimorphism. Since each $H^0(Q)$ with $Q\in\mathcal P$ is projective,
	the same isomorphism shows that $p$ is a right
	$\mathcal P$-approximation of $X$.
\end{proof}

The following corollary follows from
Lemma~\ref{lem:compatible-pair-characterization} and Proposition~\ref{tau-eqi}.

\begin{corollary}\label{com-pair-quo}
	Let $(\t,\mathcal P)$ be a compatible pair.
	Then the truncation functor
	$\tau^{\ge-d+1}:\mathcal P^{[0,d]}\longrightarrow d\text{-}\mathcal H$
	induces an equivalence of categories
	\[
	\frac{\mathcal P^{[0,d]}}{\mathcal P[d]}
	\simeq d\text{-}\mathcal H.
	\]
\end{corollary}

\begin{remark}
	The quotient equivalence in Corollary~\ref{com-pair-quo} also appears in \cite[Proposition~3.5]{HZ26}.
\end{remark}

For non-positive dg algebras, Corollary~\ref{com-pair-quo}
gives the following examples.

\begin{example}\label{exam1}
	For every positive integer $k$, the following statements hold.
	\begin{enumerate}[(1)]
		\item Let $A$ be a non-positive dg algebra.
		Then $(\d(A),\Add(A))$ is a compatible pair by
		Proposition~\ref{derived-cat} and
		Lemma~\ref{lem:compatible-pair-characterization}. Therefore
		\[
		\frac{\Add(A)^{[0,k]}}{\Add(A)[k]}
		\simeq\d^{[-k+1,0]}(A),
		\]
		where the right-hand side is the corresponding $k$-heart
		of the standard $t$-structure.
		\item Let $A$ be a non-positive proper dg algebra.
		Then $(\d_{fd}(A),\add(A))$ is a compatible pair by
		Proposition~\ref{derived-cat} and
		Lemma~\ref{lem:compatible-pair-characterization}. Hence
		\[
		\frac{\add(A)^{[0,k]}}{\add(A)[k]}
		\simeq\d_{fd}^{[-k+1,0]}(A).
		\]
		This recovers \cite[Theorem~2.5]{MP26} and
		\cite[Proposition~3.1]{G}.
	\end{enumerate}
\end{example}

\subsection{Compatible adjunctions}

Throughout this subsection, we consider compatible triples
$(\t_i,\mathcal P_i,\mathcal C_i)$ for $i=1,2$.
Write $\mathcal H_i$ for the heart on $\mathcal C_i$ and
$\tau_i^{\ge n}$ for the truncation functors on $\t_i$.

\begin{definition}\label{def:d-compatible-adjunction}
 A \emph{local adjoint pair} consists of triangulated functors
 \[
 F:\thick(\mathcal P_1)\longrightarrow\thick(\mathcal P_2),
 \qquad
 G:\mathcal C_2\longrightarrow\mathcal C_1
 \]
 equipped with natural isomorphisms
 \begin{equation*}\label{eq:local-adjunction}
 \Hom_{\t_2}(F(X),Y)
 \cong\Hom_{\t_1}(X,G(Y))
 \end{equation*}
 for $X\in\thick(\mathcal P_1)$ and $Y\in\mathcal C_2$.
\end{definition}
\begin{remark}
    In the setting of projective schemes, Ballard
    \cite[Definition~4.1]{Bal11} used natural isomorphisms of the form
    in Definition~\ref{def:d-compatible-adjunction} to define right
    pseudo-adjoints of exact functors between categories of perfect
    complexes. These pseudo-adjoints act on the bounded derived
    categories of coherent sheaves. 
\end{remark}

We first prove two lemmas.

\begin{lemma}\label{lem:triple-heart-test}\label{lem:compatible-finite-resolution}
 Let $(\t,\mathcal P,\mathcal C)$ be a compatible triple with heart
 $\mathcal H$. For any integers $a\le b$, we have
 \begin{equation*}\label{eq:triple-heart-test}
 \mathcal P^{[a,b]}
 =\{X\in\thick(\mathcal P)\mid
 \Hom_{\t}(X,H[j])=0\text{ for all }H\in\mathcal H,
 j\notin[a,b]\}.
 \end{equation*}
 For a compatible pair $(\t,\mathcal P)$, we may replace
 $\thick(\mathcal P)$ on the right-hand side by $\t^-$.
\end{lemma}

\begin{proof}
 By shifting, we may assume that $a=0$.
 The inclusion from left to right follows from
 \eqref{eq:compatible-triple-cohomology}.
 Put $\mathcal S=\thick(\mathcal P)\subseteq\t^-$.
 By \textnormal{(C2)} and \eqref{eq:adjacent-silting-halves}, we have
 $\mathcal S\cap\t^{\le0}=\bigcup_{m\ge0}\mathcal P^{[0,m]}$.

 We first show that $H^0(Z)\in\mathcal H$ for every
 $Z\in\mathcal S\cap\t^{\le0}$.
 Choose a triangle
 \[
 \begin{tikzcd}[column sep=2.5em]
 K\arrow[r]&P_0\arrow[r]&Z\arrow[r]&K[1]
 \end{tikzcd}
 \]
 with $P_0\in\mathcal P$ and $K\in\mathcal S\cap\t^{\le0}$.
 The map $H^0(P_0)\to H^0(Z)$ is an epimorphism because $H^1(K)=0$.
 Choose similarly a morphism $P_1\to K$, with $P_1\in\mathcal P$,
 inducing an epimorphism on $H^0$.
 Then $H^0(P_1)\to H^0(P_0)\to H^0(Z)\to0$ is exact.
 Hence $H^0(Z)\in\mathcal H$, since $\mathcal H$ is closed under
 cokernels in $\mathcal A$.

 If $Z\in\mathcal S$ has $H^j(Z)=0$ for all $j$, then
 \eqref{eq:compatible-triple-cohomology} implies
 $\Hom_{\t}(\mathcal P,Z[j])=0$ for all $j$.
 Since $Z\in\thick(\mathcal P)$, this forces $Z=0$.
 Thus every nonzero $Z\in\mathcal S$ has a highest nonzero cohomology
 object $H^r(Z)$.
 By \eqref{eq:compatible-triple-cohomology}, we have
 $\Hom_{\t}(\mathcal P,Z[j])=0$ for $j>r$.
 Hence $Z[r]\in\mathcal S_{\mathcal P}^{\le0}\subseteq\t^{\le0}$
 by \eqref{eq:adjacent-silting-halves}.
 The preceding paragraph now shows that $H^r(Z)\in\mathcal H$.
 The truncation morphism $Z\to H^r(Z)[-r]$ is nonzero.
 Consequently, vanishing of $\Hom_{\t}(Z,\mathcal H[j])$ for $j<0$
 implies $Z\in\t^{\le0}$, and vanishing for all $j$ implies $Z=0$.

 We prove the reverse inclusion by induction on $b$.
 Let $X\in\mathcal S$ satisfy
 $\Hom_{\t}(X,\mathcal H[j])=0$ for $j\notin[0,b]$.
 By the preceding paragraph, $X\in\t^{\le0}$, and hence
 $H^0(X)\in\mathcal H$.
 By \textnormal{(C3)}, choose an epimorphism
 $e:H^0(P)\twoheadrightarrow H^0(X)$ with $P\in\mathcal P$.
 By \eqref{eq:compatible-triple-cohomology}, it lifts to a morphism
 $p:P\to X$ with $H^0(p)=e$.
 Complete $p$ to a triangle
 \[
 \begin{tikzcd}[column sep=2.5em]
 Y\arrow[r,"u"]&P\arrow[r,"p"]&X\arrow[r]&Y[1]
 \end{tikzcd}.
 \]
 Since $e$ is an epimorphism, $Y\in\mathcal S\cap\t^{\le0}$.
 For $H\in\mathcal H$ and $j>0$, we have
 $\Hom_{\t}(Y,H[j])\cong\Hom_{\t}(X,H[j+1])$
 by \eqref{eq:compatible-triple-cohomology} and the long exact Hom sequence.
 For $j<0$, we have $\Hom_{\t}(Y,H[j])=0$ because $Y\in\t^{\le0}$.

 Suppose first that $b=0$.
 Then $\Hom_{\t}(Y,\mathcal H[j])=0$ for $j\ne0$.
 Since $\Hom_{\t}(X,H^0(Y)[1])=0$, applying
 $\Hom_{\t}(-,H^0(Y))$ to the triangle and using the truncation
 adjunction gives a surjection
 \[
 \Hom_{\mathcal H}(H^0(P),H^0(Y))
 \xrightarrow{\,-\circ H^0(u)\,}
 \End_{\mathcal H}(H^0(Y)).
 \]
 Thus $H^0(u)$ has a left inverse, which lifts by
 \eqref{eq:compatible-triple-cohomology} to a morphism $s:P\to Y$.
 We have $H^0(s\circ u)=1$.
 By the truncation adjunction, precomposition with $s\circ u$ is
 the identity on $\Hom_{\t}(Y,H)$ for every $H\in\mathcal H$.
 Together with the vanishing for $j\ne0$, the long exact Hom sequence
 implies $\Hom_{\t}(\Cone(s\circ u),\mathcal H[j])=0$ for all $j$.
 This cone belongs to $\mathcal S$, so it is zero by the criterion above.
 Hence $s\circ u$ is an isomorphism and $u$ is a split monomorphism.
 Thus $X$ is a direct summand of $P$, and hence $X\in\mathcal P$.

 If $b>0$, then $\Hom_{\t}(Y,\mathcal H[j])=0$ for $j\notin[0,b-1]$.
 By induction, $Y\in\mathcal P^{[0,b-1]}$.
 Hence $X\in\mathcal P*\mathcal P^{[1,b]}=\mathcal P^{[0,b]}$.

 For a compatible pair, $(\t,\mathcal P,\t)$ is a compatible triple
 by Lemma~\ref{lem:compatible-pair-characterization}.
 Since the $t$-structure is non-degenerate, every nonzero object of
 $\t^-$ has a highest nonzero cohomology object.
 The preceding vanishing argument and induction therefore apply on $\t^-$.
\end{proof}

\begin{lemma}\label{lem:local-adjunction-t-exact}
	Let $(F,G)$ be a local adjoint pair. Then
	$F(\mathcal P_1)\subseteq\mathcal P_2$ if and only if $G$ is $t$-exact.
\end{lemma}

\begin{proof}
 Assume that $F(\mathcal P_1)\subseteq\mathcal P_2$, and let
 $X\in\mathcal C_2^{\le0}$.
 For $P\in\mathcal P_1$ and $j>0$, we have
 \[
 \Hom_{\t_1}(P,G(X)[j])
 \cong\Hom_{\t_2}(F(P),X[j])=0
 \]
 because $F(P)\in\mathcal P_2$.
 Thus $G(X)\in\mathcal C_1^{\le0}$ by
 Lemma~\ref{lem:compatible-triple-properties}.
 Similarly, we have $G(X)\in\mathcal C_1^{\ge0}$ for
 $X\in\mathcal C_2^{\ge0}$.
 Hence $G$ is $t$-exact.

 Conversely, assume that $G$ is $t$-exact and let $P\in\mathcal P_1$.
 By Lemma~\ref{lem:compatible-triple-properties} and the inclusion
 $G(\mathcal H_2)\subseteq\mathcal H_1$, we have
 $\Hom_{\t_1}(P,G(M)[j])=0$ for all $M\in\mathcal H_2$ and $j\ne0$.
 Thus $\Hom_{\t_2}(F(P),\mathcal H_2[j])=0$ for all $j\ne0$.
 Since $F(P)\in\thick(\mathcal P_2)$, we have
 $F(P)\in\mathcal P_2$ by Lemma~\ref{lem:triple-heart-test}.
\end{proof}

\Needspace{6\baselineskip}
We now state the main result of this section.

\begin{theorem}\label{real-func}
 Let $(F,G)$ be a local adjoint pair between $d$-compatible triples
 $(\t_i,\mathcal P_i,\mathcal C_i)$, $i=1,2$.
 Assume that $\mathcal P_1$ is idempotent complete and that
 $F(\mathcal P_1)\subseteq\mathcal P_2$.
 Then the following conditions are equivalent.
 \begin{enumerate}[(i)]
  \item The subcategory $\mathcal P_2$ is the essential image of
  $F|_{\mathcal P_1}$, and
  $F|_{\mathcal P_1,\mathcal P_1[k]}$ is bijective for
  $1-d\le k\le0$.
  \item The subcategory $\mathcal H_1$ is the essential image of
  $G|_{\mathcal H_2}$, and
  $G|_{\mathcal H_2,\mathcal H_2}$ and
  $G|_{d\text{-}\mathcal H_2,\mathcal H_2[d]}$ are bijective.
  \item The functor $F$ restricts to an equivalence
  $F:\mathcal P_1^{[0,d-1]}\xrightarrow{\sim}
  \mathcal P_2^{[0,d-1]}$.
  \item The functor $G$ restricts to an equivalence
  $G:d\text{-}\mathcal H_2\xrightarrow{\sim}d\text{-}\mathcal H_1$.
 \end{enumerate}
 A local adjoint pair satisfying these equivalent conditions is called a
 \emph{$d$-compatible adjunction}.
 In this case, the following diagram commutes up to a natural isomorphism:
 \begin{equation}\label{com}
 \xymatrix@C=4pc@R=3pc{
  \mathcal P_1^{[0,d]}\ar[r]^{F}\ar[d]_{\tau_1^{\ge1-d}}
  &\mathcal P_2^{[0,d]}\ar[d]^{\tau_2^{\ge1-d}}\\
  d\text{-}\mathcal H_1
  &d\text{-}\mathcal H_2\ar[l]_{G}.
 }
 \end{equation}
 Consequently, these functors induce equivalences
 \[
 \frac{\mathcal P_1^{[0,d]}}{\mathcal P_1[d]}
 \simeq\frac{\mathcal P_2^{[0,d]}}{\mathcal P_2[d]}
 \simeq d\text{-}\mathcal H_2\simeq d\text{-}\mathcal H_1.
 \]
 Moreover, the restriction of $G$ in \textup{(iv)} is an
 extriangulated equivalence.
\end{theorem}
\begin{proof}
By Lemma~\ref{lem:local-adjunction-t-exact}, $G$ is $t$-exact.
Write $G^0=G|_{\mathcal H_2}$ and $G_d=G|_{d\text{-}\mathcal H_2}$.

\textup{(i)}$\Longleftrightarrow$\textup{(iii)}.
Under \textup{(iii)}, the same argument as in the proof of
Theorem~\ref{prop:adjacent-silting-equivalence} shows that
$F|_{\mathcal P_1}$ is dense in $\mathcal P_2$.
The bounds on global dimension are not needed for this step.
The equivalence now follows from
Corollary~\ref{cor:presilting-quotient-equivalence}.

\textup{(ii)}$\Longleftrightarrow$\textup{(iv)}.
The implication \textup{(ii)}$\Rightarrow$\textup{(iv)} follows
from Proposition~\ref{prop:d-heart-comparison}.
Conversely, assume \textup{(iv)}. Then $G^0$ is fully faithful.
It is also dense because $H_1^0\circ G\cong G^0\circ H_2^0$
and $G_d$ is dense.
Taking $Y=H[d-1]$ with $H\in\mathcal H_2$ in
Remark~\ref{rem:d-heart-extriangulated} shows that
$G|_{d\text{-}\mathcal H_2,\mathcal H_2[d]}$ is bijective.

\textup{(i)}$\Longleftrightarrow$\textup{(iv)}.
Since $F(\mathcal P_1[d])\subseteq\mathcal P_2[d]$,
$F$ induces a functor between the quotients in
Proposition~\ref{tau-eqi}.
Via the equivalences in that proposition, we obtain a functor
$\widetilde F:d\text{-}\mathcal H_1\to d\text{-}\mathcal H_2$
with $\widetilde F\circ\tau_1^{\ge1-d}\cong\tau_2^{\ge1-d}\circ F$
on $\mathcal P_1^{[0,d]}$.

For $X\in\mathcal P_1^{[0,d]}$ and $Y\in d\text{-}\mathcal H_2$,
the truncation adjunctions and the local adjunction give natural
isomorphisms
\[
\begin{aligned}
\Hom_{\mathcal C_2}((\widetilde F\circ\tau_1^{\ge1-d})(X),Y)
&\cong\Hom_{\t_2}(F(X),Y)\\
&\cong\Hom_{\t_1}(X,G(Y))\\
&\cong\Hom_{\mathcal C_1}(\tau_1^{\ge1-d}(X),G_d(Y)).
\end{aligned}
\]
Since the restriction of $\tau_1^{\ge1-d}$ to
$\mathcal P_1^{[0,d]}$ is full and dense, these isomorphisms
yield an adjunction
\begin{equation}\label{eq:quotient-adjunction}
\widetilde F\dashv G_d.
\end{equation}
Thus $\widetilde F$ is an equivalence if and only if $G_d$ is.
Under \textup{(i)}, $\widetilde F$ is an equivalence by
Corollary~\ref{cor:presilting-quotient-equivalence},
so \textup{(iv)} holds.

Conversely, assume \textup{(iv)}. The unit of the adjunction
\eqref{eq:quotient-adjunction} induces natural isomorphisms
\[
\tau_1^{\ge1-d}
\xrightarrow{\sim}G_d\circ\widetilde F\circ\tau_1^{\ge1-d}
\xrightarrow{\sim}G_d\circ\tau_2^{\ge1-d}\circ F
\]
on $\mathcal P_1^{[0,d]}$.
Thus diagram~\eqref{com} commutes up to a natural isomorphism.
Taking zeroth cohomology gives
\[
H_1^0(P)\cong (G^0\circ H_2^0\circ F)(P)
\qquad(P\in\mathcal P_1).
\]

Let $P'\in\mathcal P_2$.
By Lemma~\ref{lem:compatible-triple-properties},
$H_2^0(P')$ is projective in $\mathcal H_2$.
Since $G^0$ is an equivalence, $(G^0\circ H_2^0)(P')$ is projective
in $\mathcal H_1$. By \textnormal{(C3)}, it is a direct summand
of $H_1^0(P)$ for some $P\in\mathcal P_1$.
Since $H_1^0|_{\mathcal P_1}$ is fully faithful and $\mathcal P_1$
is idempotent complete, this summand is isomorphic to $H_1^0(Q)$
for some $Q\in\mathcal P_1$. Thus
\[
(G^0\circ H_2^0)(P')\cong H_1^0(Q)
\cong (G^0\circ H_2^0\circ F)(Q).
\]
Full faithfulness of $G^0$ and $H_2^0|_{\mathcal P_2}$ gives
$P'\cong F(Q)$.
Hence $F|_{\mathcal P_1}$ is dense in $\mathcal P_2$.

Since $\widetilde F$ is an equivalence, $F$ induces the asserted
equivalence between the two quotients. Now \textup{(i)} follows
from Corollary~\ref{cor:presilting-quotient-equivalence}.
The other two equivalences follow from Proposition~\ref{tau-eqi}
and \textup{(iv)}, respectively.
Finally, $G_d$ is an extriangulated equivalence by
Remark~\ref{rem:d-heart-extriangulated}.
\end{proof}

\begin{remark}\label{rem:compatible-idempotent-completeness}
	In the proof of Theorem~\ref{real-func}, the idempotent completeness of
	$\mathcal P_1$ is used only for the implication
	\textup{(iv)}$\Rightarrow$\textup{(i)}.
	The implications
	$\textup{(i)}\Longleftrightarrow\textup{(iii)}
	\Longrightarrow\textup{(iv)}$
	and $\textup{(ii)}\Longleftrightarrow\textup{(iv)}$
	remain valid without it.
\end{remark}

\Needspace{6\baselineskip}
For compatible pairs, we obtain the following corollary.

\begin{corollary}\label{recover-f}
	For $i=1,2$, let $(\t_i,\mathcal P_i)$ be a compatible pair
	with heart $\mathcal H_i$.
	Let
	\[
	F:\t_1\rightleftarrows\t_2:G
	\]
	be an adjoint pair of triangulated functors with $F\dashv G$.
	\begin{enumerate}[(1)]
		\item The functor $G$ is $t$-exact if and only if
		$F(\mathcal P_1)\subseteq\mathcal P_2$.
		\item Assume that $\mathcal P_1$ is idempotent complete
		and that the equivalent conditions in \textup{(1)} hold.
		For each positive integer $d$, the following conditions are equivalent.
 \begin{enumerate}[(i)]
  \item The subcategory $\mathcal P_2$ is the essential image of
  $F|_{\mathcal P_1}$, and
  $F|_{\mathcal P_1,\mathcal P_1[k]}$ is bijective for
  $1-d\le k\le0$.
  \item The subcategory $\mathcal H_1$ is the essential image of
  $G|_{\mathcal H_2}$, and
  $G|_{\mathcal H_2,\mathcal H_2}$ and
  $G|_{d\text{-}\mathcal H_2,\mathcal H_2[d]}$ are bijective.
  \item The functor $F$ restricts to an equivalence
  $F:\mathcal P_1^{[0,d-1]}\xrightarrow{\sim}
  \mathcal P_2^{[0,d-1]}$.
  \item The functor $G$ restricts to an equivalence
  $G:d\text{-}\mathcal H_2\xrightarrow{\sim}d\text{-}\mathcal H_1$.
 \end{enumerate}
		Under these conditions, diagram~\eqref{com} commutes up to a
		natural isomorphism.
	\end{enumerate}
\end{corollary}

\begin{proof}
 \textup{(1)} Assume that $F(\mathcal P_1)\subseteq\mathcal P_2$.
 Then $F$ restricts to a triangulated functor
 \[
 F:\thick(\mathcal P_1)\longrightarrow\thick(\mathcal P_2).
 \]
 By Lemma~\ref{lem:compatible-pair-characterization}, the adjunction
 restricts to a local adjoint pair between the compatible triples
 $(\t_i,\mathcal P_i,\t_i)$, $i=1,2$.
 Hence $G$ is $t$-exact by Lemma~\ref{lem:local-adjunction-t-exact}.

 Conversely, assume that $G$ is $t$-exact. Let $P\in\mathcal P_1$.
 For every $Y\in\t_2^{\ge1}$, we have
 \[
 \Hom_{\t_2}(F(P),Y)\cong\Hom_{\t_1}(P,G(Y))=0
 \]
 because $G(Y)\in\t_1^{\ge1}$.
 Thus $F(P)\in\t_2^{\le0}$.
 Moreover, for every $H\in\mathcal H_2$ and $j\ne0$, we have
 \[
 \Hom_{\t_2}(F(P),H[j])
 \cong\Hom_{\t_1}(P,G(H)[j])=0
 \]
 because $G(H)\in\mathcal H_1$.
 Hence $F(P)\in\mathcal P_2$ by Lemma~\ref{lem:triple-heart-test}.

 Under these conditions, part \textup{(2)} follows from
 Theorem~\ref{real-func} with $\mathcal C_i=\t_i$.
\end{proof}
We now pass from finite intervals to thick subcategories and bounded parts.

\begin{proposition}\label{thm:triple-bounded-equivalence}
 For $i=1,2$, let $(\t_i,\mathcal P_i,\mathcal C_i)$ be a compatible
 triple that is $r$-compatible for every positive integer $r$, and write
 $\mathcal S_i=\thick(\mathcal P_i)$.
 Let $(F,G)$ be a local adjoint pair. Assume that $\mathcal P_1$
 is idempotent complete and that $G$ is $t$-exact.
 Then the following conditions are equivalent.
 \begin{enumerate}[(i)]
  \item The functor $F:\mathcal S_1\to\mathcal S_2$ is a
  triangulated equivalence.
  \item The functor $G$ restricts to a triangulated equivalence
  $G:\mathcal C_2^b\xrightarrow{\sim}\mathcal C_1^b$.
 \end{enumerate}
\end{proposition}
\begin{proof}
 By Lemma~\ref{lem:local-adjunction-t-exact}, we have
 $F(\mathcal P_1)\subseteq\mathcal P_2$.

 \textup{(i)}$\Rightarrow$\textup{(ii)}.
 Since $F$ is an equivalence, $F(\mathcal P_1)$ is a silting
 subcategory of $\mathcal S_2$. By Lemma~\ref{lem:silting-maximality}
 and the inclusion $F(\mathcal P_1)\subseteq\mathcal P_2$, we have
 $F(\mathcal P_1)=\mathcal P_2$.
 By Corollary~\ref{cor:presilting-quotient-equivalence}, the restriction
 $F:\mathcal P_1^{[0,r-1]}\to\mathcal P_2^{[0,r-1]}$
 is an equivalence for every $r\ge1$.
 By the implication \textup{(iii)}$\Rightarrow$\textup{(iv)} in
 Theorem~\ref{real-func}, we know that
 $G:r\text{-}\mathcal H_2\to r\text{-}\mathcal H_1$
 is an equivalence for every $r\ge1$.
 Thus $G:\mathcal C_2^b\to\mathcal C_1^b$ is a triangulated equivalence.

 \textup{(ii)}$\Rightarrow$\textup{(i)}.
 Since $G$ is $t$-exact, $G:r\text{-}\mathcal H_2\to r\text{-}\mathcal H_1$
 is an equivalence for every $r\ge1$.
 By the implication \textup{(iv)}$\Rightarrow$\textup{(iii)} in
 Theorem~\ref{real-func},
 $F:\mathcal P_1^{[0,r-1]}\to\mathcal P_2^{[0,r-1]}$
 is an equivalence for every $r\ge1$.
 Thus $F:\mathcal P_1^{[a,b]}\to\mathcal P_2^{[a,b]}$ is an
 equivalence for any integers $a\le b$. So
 $F:\mathcal S_1\to\mathcal S_2$ is a triangulated equivalence by
 \eqref{eq:adjacent-silting-halves}.
\end{proof}

For compatible pairs, the idempotent completeness assumption can be omitted.

\begin{corollary}\label{cor:compatible-bounded-equivalence}
 For $i=1,2$, let $(\t_i,\mathcal P_i)$ be a compatible pair,
 and write $\mathcal S_i=\thick(\mathcal P_i)$.
 Let $F:\t_1\rightleftarrows\t_2:G$ be an adjoint pair of
 triangulated functors with $F\dashv G$. Assume that $G$ is $t$-exact.
 Then the following conditions are equivalent.
 \begin{enumerate}[(i)]
  \item The functor $F$ restricts to a triangulated equivalence
  $F:\mathcal S_1\xrightarrow{\sim}\mathcal S_2$.
  \item The functor $G$ restricts to a triangulated equivalence
  $G:\t_2^b\xrightarrow{\sim}\t_1^b$.
 \end{enumerate}
\end{corollary}
\begin{proof}
By Corollary~\ref{recover-f}\textup{(1)},
$F(\mathcal P_1)\subseteq\mathcal P_2$.
The proof of \textup{(i)}$\Rightarrow$\textup{(ii)} in
Proposition~\ref{thm:triple-bounded-equivalence} applies without
change by Remark~\ref{rem:compatible-idempotent-completeness}.

Assume \textup{(ii)}. We first show that
$G(\mathcal P_2)\subseteq\mathcal P_1$.
Let $P'\in\mathcal P_2$, $H\in\mathcal H_2$ and $j\in\mathbb Z$.
Since $H[j]\in\t_2^{\ge -j}$ and $\tau_2^{\ge -j}(P')$ is bounded,
the truncation adjunctions and \textup{(ii)} give
\begin{equation*}
\begin{aligned}
\Hom_{\t_2}(P',H[j])
&\cong\Hom_{\t_2}(\tau_2^{\ge -j}(P'),H[j])\\
&\cong\Hom_{\t_1}((\tau_1^{\ge -j}\circ G)(P'),G(H)[j])\\
&\cong\Hom_{\t_1}(G(P'),G(H)[j]).
\end{aligned}
\end{equation*}
Here we used the $t$-exactness of $G$ in the second isomorphism.
The first group vanishes for $j\ne0$.
Since $G(P')\in\t_1^-$ and $G$ induces an equivalence between
the hearts, Lemma~\ref{lem:triple-heart-test} gives
$G(P')\in\mathcal P_1$.

For every $r\ge1$, $G$ induces an equivalence on the $r$-hearts.
In the proof of \textup{(iv)}$\Rightarrow$\textup{(i)} in
Theorem~\ref{real-func}, idempotent completeness is used only to find,
for each $P'\in\mathcal P_2$, an object $Q\in\mathcal P_1$ with
$H_1^0(Q)\cong (G\circ H_2^0)(P')$.
Here we may take $Q=G(P')$ by $t$-exactness.
Thus the same argument gives an equivalence
\[
F:\mathcal P_1^{[0,r-1]}\xrightarrow{\sim}
\mathcal P_2^{[0,r-1]}
\]
for every $r\ge1$.
Shifting and applying \eqref{eq:adjacent-silting-halves}
gives \textup{(i)}.
\end{proof}

\subsection{Relative global dimension and adjacent \texorpdfstring{$t$}{t}-structures}
\label{subsec:compatible-pairs}

We describe the heart of a compatible pair as a category of finitely presented functors.

\begin{lemma}[{\cite[Proposition~4.8(a)]{IY}}]\label{lem:compatible-heart-yoneda}
 Let $(\t,\mathcal P)$ be a compatible pair with heart $\mathcal H$.
 Then the restricted Yoneda functor
 \[
 h_{\mathcal P}:\mathcal H\longrightarrow\mod\mathcal P,
 \qquad H\longmapsto\Hom_{\t}(-,H)|_{\mathcal P},
 \]
 is an equivalence.
\end{lemma}

\begin{proof}
 The proof of \cite[Proposition~4.8(a)]{IY} applies without
 the assumption $\thick(\mathcal P)=\t$.
\end{proof}

\Needspace{6\baselineskip}
We now compare the two global dimensions for a compatible pair.

\begin{proposition}\label{prop:compatible-dimension-comparison}
	Let $(\t,\mathcal P)$ be a compatible pair with heart
	$\mathcal H$, and write $\mathcal S=\thick(\mathcal P)$. Then
	\[
	\gldim_{\mathcal H}\t=\gldim_{\mathcal P}\mathcal S.
	\]
	Moreover, for every integer $k\ge0$, we have
	$\gldim_{\mathcal H}\t\le k$ if and only if
	$\mathcal H\subseteq\mathcal P^{[0,k]}$.
\end{proposition}

\begin{proof}
 By Lemma~\ref{lem:compatible-heart-yoneda}, the functor
 $h_{\mathcal P}:\mathcal H\to\mod\mathcal P$ is an equivalence.
 We first show that, for every integer $m\ge0$,
 $\gldim_{\mathcal P}\mathcal S\le m$ if and only if
 $\mathcal H\subseteq\mathcal P^{[0,m]}$.
 Fix such an $m$ and suppose that
 $\gldim_{\mathcal P}\mathcal S\le m$.
 For $H\in\mathcal H$, Definition~\ref{def:presilting-global-dimension}
 provides $C\in\mathcal P^{[0,m]}$ such that
 \[
 h_{\mathcal P}(C)\cong h_{\mathcal P}(H),
 \qquad
 \Hom_{\t}(\mathcal P,C[j])=0\quad(j\ne0).
 \]
 Since $(\t,\mathcal P)$ is a compatible pair, we have $C\in\mathcal H$.
 Thus $C\cong H$ because $h_{\mathcal P}$ is an equivalence.
 Hence $\mathcal H\subseteq\mathcal P^{[0,m]}$.

 Conversely, suppose that $\mathcal H\subseteq\mathcal P^{[0,m]}$.
 For $M\in\mod\mathcal P$, we can choose $H\in\mathcal H$
 with $h_{\mathcal P}(H)\cong M$ by
 Lemma~\ref{lem:compatible-heart-yoneda}.
 Then $H\in\mathcal P^{[0,m]}$ and
 $\Hom_{\t}(\mathcal P,H[j])=0$ for $j\ne0$,
 so $\gldim_{\mathcal P}\mathcal S\le m$ by
 Definition~\ref{def:presilting-global-dimension}.
 By Lemma~\ref{lem:triple-heart-test} with $[a,b]=[0,m]$, we therefore have
 \[
 \gldim_{\mathcal P}\mathcal S\le m
 \quad\Longleftrightarrow\quad
 \mathcal H\subseteq\mathcal P^{[0,m]}
 \quad\Longleftrightarrow\quad
 \gldim_{\mathcal H}\t\le m.
 \]
 This completes the proof.
\end{proof}

We use Bondarko's notion of adjacency
\cite[Definition~4.4.1]{Bon10} with the convention of
Iyama and Yang \cite[Section~4]{IY}.
Let $\t$ be a triangulated category and $\mathcal P$ a silting
subcategory of $\t$.
We say that $\mathcal P$ admits a \emph{right adjacent
$t$-structure} if
$t_{\mathcal P}=(\t_{\mathcal P}^{\le0},\t_{\mathcal P}^{\ge0})$
is a $t$-structure on $\t$.

The following proposition relates $\gldim_{\mathcal P}\t$ to the
existence of a right adjacent $t$-structure.

\begin{proposition}\label{prop:presilting-dimension-adjacency}
	Let $\mathcal P$ be a silting subcategory of a triangulated
	category $\t$. If $\gldim_{\mathcal P}\t<\infty$, then
	$\mathcal P$ admits a right adjacent $t$-structure
	$t_{\mathcal P}$ on $\t$. Moreover, $(\t,\mathcal P)$ is a
	compatible pair, and its heart $\mathcal H_{\mathcal P}$ satisfies
	\[
	\gldim_{\mathcal P}\t
	=\gldim_{\mathcal H_{\mathcal P}}\t.
	\]
\end{proposition}

\begin{proof}
 For convenience, we set $\mathcal U=\t_{\mathcal P}^{\le0}$,
 $\mathcal V=\t_{\mathcal P}^{\ge0}$ and
 $\mathcal D=\mathcal U\cap\mathcal V$.
 By \eqref{eq:adjacent-silting-halves}, we have
 $\mathcal U=\bigcup_{m\ge0}\mathcal P^{[0,m]}$.
 Since $\Hom_{\t}(\mathcal P[i],\mathcal V)=0$ for $i>0$,
 we have $\Hom_{\t}(\mathcal U[1],\mathcal V)=0$.

 We first show that the restricted Yoneda functor induces a
 bijection
 \begin{equation}\label{eq:presilting-pure-yoneda}
  \Hom_{\t}(U,D)\xrightarrow{\sim}
  \Hom_{\mod\mathcal P}(h_{\mathcal P}(U),h_{\mathcal P}(D))
  \qquad(U\in\mathcal U,\ D\in\mathcal D).
 \end{equation}
 For $U\in\mathcal U$, there are triangles
 \begin{equation}\label{eq:presilting-yoneda-triangles}
 \begin{tikzcd}[column sep=2.5em]
 Y \arrow[r] & P_0 \arrow[r] & U \arrow[r] & Y[1]
 \end{tikzcd},\qquad
 \begin{tikzcd}[column sep=2.5em]
 Z \arrow[r] & P_1 \arrow[r] & Y \arrow[r] & Z[1]
 \end{tikzcd}
 \end{equation}
 with $P_0,P_1\in\mathcal P$ and $Y,Z\in\mathcal U$ by
 \eqref{eq:adjacent-silting-halves}.
 Since $h_{\mathcal P}(Y[1])=h_{\mathcal P}(Z[1])=0$,
 we have an exact sequence in $\Mod\mathcal P$
 \begin{equation}\label{eq:presilting-yoneda-presentation}
 h_{\mathcal P}(P_1)\longrightarrow h_{\mathcal P}(P_0)
 \longrightarrow h_{\mathcal P}(U)\longrightarrow0.
 \end{equation}
 Thus $h_{\mathcal P}(U)$ is finitely presented.
 For $D\in\mathcal D$, we have $\Hom_{\t}(\mathcal U[1],D)=0$.
 The two triangles in \eqref{eq:presilting-yoneda-triangles} therefore induce an exact sequence
 \begin{equation*}
 0\longrightarrow\Hom_{\t}(U,D)
 \longrightarrow\Hom_{\t}(P_0,D)
 \longrightarrow\Hom_{\t}(P_1,D).
 \end{equation*}
 By \eqref{eq:presilting-yoneda-presentation} and Yoneda's lemma,
 we also have an exact sequence
 \begin{equation*}
 0\longrightarrow
 \Hom_{\Mod\mathcal P}(h_{\mathcal P}(U),h_{\mathcal P}(D))
 \longrightarrow\Hom_{\t}(P_0,D)
 \longrightarrow\Hom_{\t}(P_1,D).
 \end{equation*}
 Thus $h_{\mathcal P}$ induces an isomorphism between the two kernels,
 proving \eqref{eq:presilting-pure-yoneda}.

 Let $U_1\in\mathcal U$.
 Since $h_{\mathcal P}(U_1)$ is finitely presented, we can choose
 $D_1\in\mathcal D$ with
 $h_{\mathcal P}(D_1)\cong h_{\mathcal P}(U_1)$
 by Definition~\ref{def:presilting-global-dimension}.
 By \eqref{eq:presilting-pure-yoneda}, there is a morphism
 $v:U_1\to D_1$ such that $h_{\mathcal P}(v)$ is an isomorphism.
 Complete $v$ to a triangle
 \begin{equation*}
 \begin{tikzcd}[column sep=2.5em]
 K \arrow[r] & U_1 \arrow[r,"{v}"] & D_1 \arrow[r] & K[1]
 \end{tikzcd}.
 \end{equation*}
 Since $U_1\in\mathcal U$ and $D_1\in\mathcal D$, we have an exact sequence
 \[
 0\longrightarrow h_{\mathcal P}(K)
 \longrightarrow h_{\mathcal P}(U_1)
 \xrightarrow{h_{\mathcal P}(v)}h_{\mathcal P}(D_1)
 \longrightarrow h_{\mathcal P}(K[1])\longrightarrow0.
 \]
 The map $h_{\mathcal P}(v)$ is an isomorphism, so
 $h_{\mathcal P}(K)=h_{\mathcal P}(K[1])=0$.
 For $j\ge2$, we have
 $h_{\mathcal P}(D_1[j-1])=h_{\mathcal P}(U_1[j])=0$,
 and hence $h_{\mathcal P}(K[j])=0$.
 Hence $K[-1]\in\mathcal U$.
 Thus we have $\mathcal U[-1]\subseteq\mathcal U*\mathcal D[-1]$.
 By induction, for every $n\ge1$, we have
 \[
 \mathcal U[-n]
 \subseteq\mathcal U*\mathcal D[-1]*\cdots*\mathcal D[-n]
 \subseteq\mathcal U*\mathcal V[-1],
 \]
 where the last inclusion holds because $\mathcal V[-1]$ is extension-closed
 and contains $\mathcal D[-j]$ for all $j\ge1$.
 Since $\t=\bigcup_{n\ge0}\mathcal U[-n]$ by \eqref{eq:adjacent-silting-halves},
 we have $\t=\mathcal U*\mathcal V[-1]$.
 By definition, we have $\mathcal U[1]\subseteq\mathcal U$ and
 $\mathcal V[-1]\subseteq\mathcal V$.
 Hence $(\mathcal U,\mathcal V)$ is a $t$-structure on $\t$.

 Since $\mathcal P$ is silting, $(\t,\mathcal P)$ is a compatible
 pair by Remark~\ref{pair-triple}. The equality follows
 from Proposition~\ref{prop:compatible-dimension-comparison}.
\end{proof}

\section{Applications to dg algebras and rigid objects}
In this section, we apply the preceding results to non-positive dg algebras
and rigid objects. We also obtain quasi-isomorphism criteria for dg
algebras of finite global dimension.

\subsection{Compatible adjunctions for non-positive dg algebras}
Let $p:B\to C$ be a dg morphism of non-positive dg algebras. It induces the
canonical adjoint pair
\[
p_*=-\otimes_B^{\mathbb L}C:
\d(B)\rightleftarrows\d(C):
p^*=\mathbb R\mathrm{Hom}_C({}_BC_C,-).
\]
We first apply Theorem~\ref{real-func} to this adjunction.

\begin{theorem}\label{real-func-Add}\label{real-func-add}
	Let $p:B\to C$ be a morphism of
	non-positive dg algebras such that
	$H^i(p):H^i(B)\xrightarrow{\sim}H^i(C)$
	for all $i\in[-d+1,0]$. Then the following statements hold.
	\begin{enumerate}[(1)]
		\item There is a diagram, commutative up to a natural isomorphism:
		\begin{equation*}
			\xymatrix@=1.6pc{
				\Add(B)^{[0,d]}
				\ar[rr]^-{p_*}
				\ar[dd]_-{\tau^{\geq-d+1}}
				&&
				\Add(C)^{[0,d]}
				\ar[dd]^-{\tau^{\geq-d+1}}
				&&\\
				&&&&\\
				\d^{[-d+1,0]}(B)
				&&
				\d^{[-d+1,0]}(C)
				\ar[ll]_-{p^*}.
			}
		\end{equation*}
		This diagram induces equivalences
		\[
		\frac{\Add(B)^{[0,d]}}{\Add(B)[d]}
		\simeq\frac{\Add(C)^{[0,d]}}{\Add(C)[d]}
		\simeq \d^{[-d+1,0]}(C)
		\simeq \d^{[-d+1,0]}(B).
		\]
		Moreover,
		$
		p^*:\d^{[-d+1,0]}(C)\longrightarrow\d^{[-d+1,0]}(B)
		$
		is an extriangulated equivalence.
		
		\item Assume in addition that
		$\dim_{\k}H^i(B)<\infty$ for all $i\in[-d+1,0]$. Then there is a
		diagram, commutative up to a natural isomorphism:
		\begin{equation*}
			\xymatrix@=1.6pc{
				\add(B)^{[0,d]}
				\ar[rr]^-{p_*}
				\ar[dd]_-{\tau^{\geq-d+1}}
				&&
				\add(C)^{[0,d]}
				\ar[dd]^-{\tau^{\geq-d+1}}
				&&\\
				&&&&\\
				\d_{fd}^{[-d+1,0]}(B)
				&&
				\d_{fd}^{[-d+1,0]}(C)
				\ar[ll]_-{p^*}.
			}
		\end{equation*}
		This diagram induces equivalences
		\[
		\frac{\add(B)^{[0,d]}}{\add(B)[d]}
		\simeq\frac{\add(C)^{[0,d]}}{\add(C)[d]}
		\simeq \d_{fd}^{[-d+1,0]}(C)
		\simeq \d_{fd}^{[-d+1,0]}(B).
		\]
		Moreover,
		$
		p^*:\d_{fd}^{[-d+1,0]}(C)
		\longrightarrow\d_{fd}^{[-d+1,0]}(B)
		$
		is an extriangulated equivalence.
	\end{enumerate}
\end{theorem}
\begin{proof}
 \textup{(1)} By Example~\ref{exam1}\textup{(1)}, $(\d(B),\Add(B))$ and
 $(\d(C),\Add(C))$ are compatible pairs. The corresponding triples
 are $d$-compatible by Lemma~\ref{lem:compatible-pair-characterization}.
 The global adjunction restricts to a local
 adjoint pair on $\thick(\Add(B))$ and $\d(C)$.

 For each $i$, the map
 $p_*:\Hom_{\d(B)}(B,B[i])\to\Hom_{\d(C)}(C,C[i])$
 identifies with $H^i(p)$. It is therefore bijective for $1-d\le i\le0$.
 Since $B$ and $C$ are compact and $p_*$ preserves coproducts,
 the corresponding maps are bijective for all objects of $\Add(B)$.
 In degree zero, this gives an isomorphism
 $\End_{\d(B)}(B^{(I)})\xrightarrow{\sim}\End_{\d(C)}(C^{(I)})$
 for every set $I$. Thus every idempotent on $C^{(I)}$ lifts to one
 on $B^{(I)}$, which splits in $\d(B)$.
 Hence $\Add(C)$ is the essential image of $p_*|_{\Add(B)}$.
 Since $\Add(B)$ is idempotent complete,
 Theorem~\ref{real-func} proves \textup{(1)}.

 \textup{(2)} The isomorphisms $H^i(p)$ imply that
 $\dim_{\k}H^i(C)<\infty$ for $1-d\le i\le0$.
 By Example~\ref{exam2}, the triples
 $(\d(B),\add(B),\d_{fd}(B))$ and
 $(\d(C),\add(C),\d_{fd}(C))$ are $d$-compatible.
 We have $p_*(\per(B))\subseteq\per(C)$ and
 $p^*(\d_{fd}(C))\subseteq\d_{fd}(B)$.
 Hence $p_*\dashv p^*$ restricts to a local adjoint pair.
 The same argument with finite direct sums verifies
 Theorem~\ref{real-func}\textup{(i)} for $\add(B)$ and $\add(C)$.
 Since $\add(B)$ is idempotent complete, \textup{(2)} follows.
\end{proof}
\begin{remark}
    For the canonical projection $B\to\tau^{\ge 1-d}(B)$ with $B$ proper,
    the equivalence between the $d$-hearts in
    Theorem~\ref{real-func-add}\textup{(2)} was observed by Mochizuki
    \cite[Remark~1.10]{Moc26a} and proved by Liu and Zhou
    \cite[Proposition~2.1]{LZ26}. See also Huang and Zhang
    \cite[Proposition~4.1]{HZ26b} in the setting of ST-pairs.
\end{remark}

% We conclude this subsection with an application of Theorem~\ref{real-func-add} to Auslander--Reiten--Serre duality and almost-split conflations.
% \begin{corollary}
% 	Let $B$ be a non-positive dg algebra such that
% 	$\dim_{\k}(H^i(B))<+\infty$
% 	for every $i\in[-d+1,0]$. Then $\d_{fd}^{[-d+1,0]}(B)$ admits Auslander--Reiten--Serre duality in the sense of \cite[Definition~3.4]{INP24}. Moreover, $\d_{fd}^{[-d+1,0]}(B)$ is an extriangulated category with almost-split conflations.
% \end{corollary}
%
% \begin{proof}
% 	Consider the dg algebra morphism induced by the canonical truncation
% 	$$
% 	p:B\to \tau^{\ge -d+1}(B)=:C.
% 	$$
% 	Then $C$ is a non-positive proper dg algebra whose cohomology is concentrated in $[-d+1,0]$. By \cite[Theorem~1.2]{MP26} and \cite[Corollary~1.3]{MP26}, the category $\d_{fd}^{[-d+1,0]}(C)$ admits Auslander--Reiten--Serre duality, and it is an extriangulated category with almost-split conflations. By Theorem~\ref{real-func-add}, the functor
% 	$p^*:\d_{fd}^{[-d+1,0]}(C)\to \d_{fd}^{[-d+1,0]}(B)$
% 	is an extriangulated equivalence. Therefore, the same conclusions hold for $\d_{fd}^{[-d+1,0]}(B)$.
% \end{proof}
%
% In particular, if the non-positive dg algebra $B$ is locally finite, then the above corollary holds for every $d>0$.
%

\subsection{Applications to \texorpdfstring{$d$}{d}-rigid objects}
\label{subsec:rigid-applications}

An object $M$ of a triangulated
category $\t$ is called \emph{$d$-rigid} if
$\Hom_{\t}(M,M[j])=0$ for $1\le j\le d$.
For an object $M$ of an algebraic triangulated category $\t$,
choose a dg enhancement $\mathscr A$ of $\t$ and a lift
$\widetilde M$ of $M$. Put
$A_M=\mathscr{E}nd_{\mathscr A}(\widetilde M)$,
$B_M=\tau^{\le0}(A_M)$ and $C_M=\tau^{\ge-d+1}(B_M)$.
We use this notation in the results below involving $M$.

\subsubsection{Rigid objects}

We first consider the case where $\t$ is idempotent complete.

\begin{theorem}\label{n-rigid}
    Let $\t$ be an idempotent complete
	algebraic triangulated category, and let $M$ be a $d$-rigid object
	in $\t$.
    \begin{enumerate}[(1)]
		\item There exists a triangulated functor
		$F:\per(B_M)\to \thick_{\t}(M)$
		such that the restriction
		$F_d:=F|_{\add(B_M)^{[0,d]}}:\add(B_M)^{[0,d]}\to \add(M)^{[0,d]}$
		is an equivalence.
		
		\item There exists an additive functor
		$P:\add(M)^{[0,d]}\to \add(C_M)^{[0,d]}$
		which is full and dense, and which induces an equivalence
		\[
		\frac{\add(M)^{[0,d]}}
		{\langle\Hom_{\t}(\add(M)[d],\add(M))\rangle}
		\xrightarrow{\sim}\add(C_M)^{[0,d]}.
		\]
		Moreover, $P$ detects isomorphisms, preserves and reflects
		indecomposability. In particular, it induces 
		bijections on isomorphism classes of objects and of indecomposable objects.
		
		\item Assume that
		$\dim_{\k}\Hom_{\t}(M,M[i])<\infty
		\quad\text{for every } i\in[-d+1,0].$
		Then there is an additive equivalence
		$$
        \frac{\add(M)^{[0,d]}}{\add(M)[d]}
		\simeq
		\d_{fd}^{[-d+1,0]}(B_M)
		\simeq
		\d_{fd}^{[-d+1,0]}(C_M).
        $$
		In addition, if
		$\Hom_{\t}(M,M[i])=0
		\quad\text{for every } i\in[-d+1,-1],$
		then there is an additive equivalence
		$\frac{\add(M)^{[0,d]}}{\add(M)[d]}
		\simeq\d^{[-d+1,0]}(\mod(\End_{\t}(M)))$.
	\end{enumerate}
\end{theorem}

\begin{proof}
	\begin{enumerate}[(1)]
		\item The category $\thick_{\t}(M)$ is algebraic and idempotent complete.
		Applying the dg Morita theorem to $\thick_{\t}(M)$, with the dg
		endomorphism algebra of $M$ computed in the chosen enhancement
		$\mathscr A$, we obtain a triangulated equivalence
		\[
		\Phi:\per(A_M)\xrightarrow{\sim}\thick_{\t}(M)
		\]
		such that $\Phi(A_M)\cong M$;
		see \cite[Theorem~3.8(b)]{kel06}
		(see also \cite[Theorem~8.5(c)]{Keller-tilting} and
		\cite[Proposition~3.15]{Rouquier-dimension}).
		Let $f:B_M\to A_M$ be the canonical dg algebra morphism. It induces a
		triangulated functor
		$f_*=-\otimes_{B_M}^{\mathbb L}A_M:\d(B_M)\to\d(A_M).$
		Since $f_*(B_M)=A_M$, it restricts to a triangulated functor
		$f_*:\per(B_M)\to\per(A_M).$
		Set
		\[
		F:=\Phi\circ f_*:\per(B_M)\to\thick_{\t}(M).
		\]
		
		For every $k\in[-d,d]$, the induced map
		\[
		\Hom_{\d(B_M)}(B_M,B_M[k])
		\longrightarrow
		\Hom_{\t}(M,M[k])
		\]
		is bijective. Under the canonical identifications, this map is
		$H^k(f)$, which is an isomorphism for $k\le0$.
		For $1\le k\le d$, both sides vanish since $B_M$ is non-positive
		and $M$ is $d$-rigid.
		
		It follows that the corresponding maps are bijective for all objects
		in $\add(B_M)$. In particular,
		$
		F|_{\add(B_M)}:\add(B_M)\to\add(M)
		$
		is an equivalence, so $\add(M)$ is the essential image of
		$F|_{\add(B_M)}$. By Corollary~\ref{local-equivalence}, the restriction
		$F_d:\add(B_M)^{[0,d]}\xrightarrow{\sim}\add(M)^{[0,d]}$
		is an equivalence.
		
		\item Let $p:B_M\to C_M$ be the canonical dg algebra morphism. It induces a
		triangulated functor
		\[
		p_*=-\otimes_{B_M}^{\mathbb L}C_M:\d(B_M)\to\d(C_M).
		\]
		Since $C_M=\tau^{\geq-d+1}(B_M)$, the map
		$H^i(p):H^i(B_M)\to H^i(C_M)$
		is an isomorphism for every $i\in[-d+1,d]$, and $H^{-d}(C_M)=0$.
		Hence Theorem~\ref{local1} shows that the restriction
		$
		p_*|_{\add(B_M)^{[0,d]}}:\add(B_M)^{[0,d]}\to \add(C_M)^{[0,d]}
		$
		is full and dense, and induces an equivalence
		\[
		\frac{\add(B_M)^{[0,d]}}
		{\langle\Hom_{\d(B_M)}(\add(B_M)[d],\add(B_M))\rangle}
		\xrightarrow{\sim}\add(C_M)^{[0,d]}.
		\]
		By Corollary~\ref{local-kernel},
        $p_*|_{\add(B_M)^{[0,d]}}$ detects isomorphisms
        and preserves and reflects indecomposability.
		
		Choose a quasi-inverse $F_d^{-1}$ of the equivalence in part~(1), and set
		\[
		P:=p_*|_{\add(B_M)^{[0,d]}}\circ F_d^{-1}.
		\]
		The equivalence $F_d$ identifies the generators of the kernel
		with the morphisms from $\add(M)[d]$ to $\add(M)$.
		This gives the asserted quotient equivalence.
		
		\item By part (1), there is an equivalence
		$\frac{\add(M)^{[0,d]}}{\add(M)[d]}
		\simeq\frac{\add(B_M)^{[0,d]}}{\add(B_M)[d]}$.
		Moreover, the finiteness assumption gives
		$\dim_{\k}H^i(B_M)<\infty$ for every $i\in[-d+1,0]$.
		Hence Theorem~\ref{real-func-add}, applied to the canonical morphism
		$p:B_M\to C_M$, yields additive equivalences
		\[
		\frac{\add(B_M)^{[0,d]}}{\add(B_M)[d]}
		\simeq
		\d_{fd}^{[-d+1,0]}(B_M)
		\simeq
		\d_{fd}^{[-d+1,0]}(C_M).
		\]
		This proves the first assertion.
		
		In addition, if
		$
		\Hom_{\t}(M,M[i])=0
		$
        for every 
        $
        i\in[-d+1,-1],
		$
		then
		$H^i(C_M)=0$ for all $i\ne0$, and
		$H^0(C_M)\cong\End_{\t}(M)$.
		Thus $C_M$ is quasi-isomorphic to the ordinary algebra
		$\End_{\t}(M)$, and hence
		$\d_{fd}^{[-d+1,0]}(C_M) \simeq \d^{[-d+1,0]}(\mod(\End_{\t}(M))).$
		This completes the proof.
	\end{enumerate}
\end{proof}
\begin{remark}
    For $d=1$, the quotient equivalence in
    Theorem~\ref{n-rigid}\textup{(2)} recovers that of Yang
    \cite[Theorem~1.1(a)]{Y}. More generally, if
    $\Hom_{\t}(M,M[i])=0$ for $1-d\le i\le -1$, then $C_M$ is
    quasi-isomorphic to $\End_{\t}(M)$, and the target of the quotient
    equivalence identifies with
    $K^{[-d,0]}(\proj\End_{\t}(M))$. In this case, Zhang, Zhou and Zhu
    \cite[Theorems~1.1 and~5.21]{ZZZ} obtained the corresponding
    equivalence in the extriangulated setting.
\end{remark}

We next give the version for arbitrary coproducts.

\begin{theorem}\label{n-rigid-Add}
	Let $\t$ be an algebraic triangulated category with arbitrary coproducts, and let $M$ be a compact
	$d$-rigid object in $\t$.
	\begin{enumerate}[(1)]
		\item There exists a triangulated functor
		$F:\d(B_M)\to \mathcal{L}_{\t}(M),$
		where $\mathcal{L}_{\t}(M)$ is the localizing subcategory of $\t$ generated by $M$, such that
		$F_d:=F|_{\Add(B_M)^{[0,d]}}:\Add(B_M)^{[0,d]}\to \Add(M)^{[0,d]}$
		is an equivalence.
		
		\item There exists an additive functor
		$P:\Add(M)^{[0,d]}\to \Add(C_M)^{[0,d]}$
		which is full and dense, and which induces an equivalence
		\[
		\frac{\Add(M)^{[0,d]}}
		{\langle\Hom_{\t}(\Add(M)[d],\Add(M))\rangle}
		\xrightarrow{\sim}\Add(C_M)^{[0,d]}.
		\]
		Moreover, $P$ detects isomorphisms, preserves and reflects
		indecomposability. In particular, it induces 
		bijections on isomorphism classes of objects and of indecomposable objects.
		
		\item There is an additive equivalence
		\[
		\frac{\Add(M)^{[0,d]}}{\Add(M)[d]}
		\simeq
		\d^{[-d+1,0]}(B_M)
		\simeq
		\d^{[-d+1,0]}(C_M).
		\]
		In addition, if
		$\Hom_{\t}(M,M[i])=0
		\quad\text{for all } i\in[-d+1,-1],$
		then there is an additive equivalence
		\[
		\frac{\Add(M)^{[0,d]}}{\Add(M)[d]}
		\simeq
		\d^{[-d+1,0]}(\Mod(\End_{\t}(M))).
		\]
	\end{enumerate}
\end{theorem}

\begin{proof}
	The proof is parallel to that of Theorem~\ref{n-rigid}.
	\begin{enumerate}[(1)]
		\item Since $M$ is compact, it is a compact generator of
		$\mathcal L_{\t}(M)$. Applying the dg Morita theorem to
		$\mathcal L_{\t}(M)$, with the dg endomorphism algebra of $M$
		computed in the chosen enhancement $\mathscr A$, we obtain a
		triangulated equivalence
		\[
		\Phi:\d(A_M)\xrightarrow{\sim}\mathcal L_{\t}(M)
		\]
		such that $\Phi(A_M)\cong M$; see
		\cite[Theorem~3.8(c)]{kel06}; see also
		\cite[Theorem~8.5(b)]{Keller-tilting} and
		\cite[Theorem~4.3]{dg94}.
		The canonical dg algebra morphism $f:B_M\to A_M$ induces
		\[
		f_*=-\otimes_{B_M}^{\mathbb L}A_M:\d(B_M)\to\d(A_M).
		\]
		Set $F:=\Phi\circ f_*$. As in the proof of
		Theorem~\ref{n-rigid}(1), for every $k\in[-d,d]$ the induced map
		\[
		\Hom_{\d(B_M)}(B_M,B_M[k])
		\longrightarrow
		\Hom_{\t}(M,M[k])
		\]
		is bijective. Since $F$ preserves coproducts and $B_M$ and $M$ are
		compact, the corresponding maps are bijective for all objects in
		$\Add(B_M)$, and $F|_{\Add(B_M)}$ has essential image $\Add(M)$.
		Hence Corollary~\ref{local-equivalence} gives the assertion.
		
		\item Let $p:B_M\to C_M$ be the canonical dg algebra morphism, and write
		$p_*=-\otimes_{B_M}^{\mathbb L}C_M$.
		As in Theorem~\ref{n-rigid}(2), $H^i(p)$ is bijective for
		$i\in[-d+1,d]$, and $H^{-d}(C_M)=0$.
		
		For arbitrary sets $I,J$ and every integer $i$, compactness gives
		\[
		\Hom_{\d(B_M)}(B_M^{(I)},B_M^{(J)}[i])
		\cong \prod_I\bigoplus_J H^i(B_M),
		\qquad
		\Hom_{\d(C_M)}(C_M^{(I)},C_M^{(J)}[i])
		\cong \prod_I\bigoplus_J H^i(C_M).
		\]
		Under these identifications, $p_*$ induces
		$\prod_I\bigoplus_J H^i(p)$.
		Passing to direct summands, the comparisons on $\Add(B_M)$ are
		bijective in $[-d+1,d]$, and the target Hom groups in degree $-d$
		are zero.
		Since $p_*|_{\Add(B_M)}$ is fully faithful and $\d(B_M)$ is idempotent
		complete, every direct summand of a coproduct of copies of $C_M$
		is isomorphic to $p_*(B')$ for some $B'\in\Add(B_M)$.
		Hence $\Add(C_M)$ is the essential image of $p_*|_{\Add(B_M)}$.
		
		Thus Theorem~\ref{local1} gives a full and dense functor
		$p_*|_{\Add(B_M)^{[0,d]}}:\Add(B_M)^{[0,d]}\to\Add(C_M)^{[0,d]}$
		whose kernel is
		$\langle\Hom_{\d(B_M)}(\Add(B_M)[d],\Add(B_M))\rangle$.
		The remaining assertions follow as in the proof of
		Theorem~\ref{n-rigid}(2).
		
		\item Part~(1) and Theorem~\ref{real-func-Add}(1) give
		\[
		\frac{\Add(M)^{[0,d]}}{\Add(M)[d]}
		\simeq
		\frac{\Add(B_M)^{[0,d]}}{\Add(B_M)[d]}
		\simeq
		\d^{[-d+1,0]}(B_M)
		\simeq
		\d^{[-d+1,0]}(C_M).
		\]
		Under the additional vanishing assumption, $C_M$ is
		quasi-isomorphic to $\End_{\t}(M)$, as in
		Theorem~\ref{n-rigid}(3). The remaining assertion follows.
	\end{enumerate}
\end{proof}

Taking $d=1$ gives the following quotient equivalences.
When $\t$ is Krull--Schmidt, part~\textup{(1)} also follows
from \cite[Proposition~6.2(3)]{IYo}.

\begin{corollary}\label{cor:rigid-module-quotients}
    Let $\t$ be an algebraic triangulated category, and let $M\in\t$
    satisfy $\Hom_{\t}(M,M[1])=0$.
    \begin{enumerate}[(1)]
        \item If $\t$ is idempotent complete and
        $\dim_{\k}\End_{\t}(M)<\infty$, then there is an additive equivalence
        \[
        \frac{\add(M)*\add(M)[1]}{\add(M)[1]}
        \simeq\mod(\End_{\t}(M)).
        \]
        \item If $\t$ has arbitrary coproducts and $M$ is compact,
        then there is an additive equivalence
        \[
        \frac{\Add(M)*\Add(M)[1]}{\Add(M)[1]}
        \simeq\Mod(\End_{\t}(M)).
        \]
    \end{enumerate}
\end{corollary}

\begin{proof}
    Apply Theorem~\ref{n-rigid}(3) and Theorem~\ref{n-rigid-Add}(3),
    respectively, with $d=1$.
\end{proof}

\subsubsection{Cluster-tilting objects}

\begin{definition}[{\cite[Definition~3.1]{GKO13}}]\label{def:cluster-tilting-applications}
    A full subcategory $\mathcal U$ of a triangulated category $\t$
    is called \emph{$(d+1)$-cluster-tilting} if it is functorially finite in $\t$ and
    \[
    \begin{aligned}
    \mathcal U
    & =\{X\in\t\mid\Hom_{\t}(\mathcal U,X[i])=0
    \text{ for all }i\in[1,d]\}\\
    & =\{X\in\t\mid\Hom_{\t}(X,\mathcal U[i])=0
    \text{ for all }i\in[1,d]\}.
    \end{aligned}
    \]
    An object $M\in\t$ is called a \emph{$(d+1)$-cluster-tilting object}
    if $\add(M)$ is $(d+1)$-cluster-tilting.
\end{definition}

\begin{corollary}\label{clus}\label{clus-Add}
    Let $M$ be an object of an algebraic triangulated category $\t$.
    \begin{enumerate}[(1)]
        \item Assume that $\t$ is Hom-finite and Krull--Schmidt and
        that $M$ is a $(d+1)$-cluster-tilting object. Then there are
        additive equivalences
        \[
        \frac{\t}{\add(M)[d]}
        \simeq\d_{fd}^{[-d+1,0]}(B_M)
        \simeq\d_{fd}^{[-d+1,0]}(C_M).
        \]
        In addition, if $\Hom_{\t}(M,M[i])=0$ for all
        $i\in[-d+1,-1]$, then there is an additive equivalence
        $\frac{\t}{\add(M)[d]}
        \simeq\d^{[-d+1,0]}(\mod(\End_{\t}(M)))$.
        \item Assume that $\t$ has arbitrary coproducts and that $M$
        is compact, with $\Add(M)$ a $(d+1)$-cluster-tilting subcategory.
        Then there are additive equivalences
        \[
        \frac{\t}{\Add(M)[d]}
        \simeq\d^{[-d+1,0]}(B_M)
        \simeq\d^{[-d+1,0]}(C_M).
        \]
        In addition, if $\Hom_{\t}(M,M[i])=0$ for all
        $i\in[-d+1,-1]$, then there is an additive equivalence
        $\frac{\t}{\Add(M)[d]}
        \simeq\d^{[-d+1,0]}(\Mod(\End_{\t}(M)))$.
    \end{enumerate}
\end{corollary}

\begin{proof}
    \textup{(1)} Since $\t$ is Hom-finite and Krull--Schmidt,
    it is idempotent complete.
    By \cite[Theorem~5.3(i), (x)]{Bel15}, we have $\t=\add(M)^{[0,d]}$.
    Since $M$ is $d$-rigid, the assertions follow from
    Theorem~\ref{n-rigid}(3).

    \textup{(2)} Since $\t$ has arbitrary coproducts, it is idempotent complete.
    By \cite[Theorem~5.3(i), (x)]{Bel15}, we have $\t=\Add(M)^{[0,d]}$.
    Since $M$ is compact and $d$-rigid, the assertions follow
    from Theorem~\ref{n-rigid-Add}(3).
\end{proof}

Taking $d=1$ in Corollary~\ref{clus} gives the following result.
Part~\textup{(1)} also follows from \cite[Corollary~4.4]{KZ08}
applied to $\add(M)[1]$.
See also \cite[Proposition~2.1(c)]{KR07} in the
$2$-Calabi--Yau setting.

\begin{corollary}\label{cor:cluster-module-quotients}
    Let $M$ be an object of an algebraic triangulated category $\t$.
    \begin{enumerate}[(1)]
        \item If $\t$ is Hom-finite and Krull--Schmidt and $M$ is a
        cluster-tilting object, then there is an additive equivalence
        \[
        \frac{\t}{\add(M)[1]}\simeq\mod(\End_{\t}(M)).
        \]
        \item If $\t$ has arbitrary coproducts and $M$ is compact,
        with $\Add(M)$ a $2$-cluster-tilting subcategory, then there is an
        additive equivalence
        \[
        \frac{\t}{\Add(M)[1]}\simeq\Mod(\End_{\t}(M)).
        \]
    \end{enumerate}
\end{corollary}

\subsubsection{Calabi--Yau triples}

Let $\Pi$ be a non-positive $(d+2)$-Calabi--Yau dg algebra with
$\dim_{\k}H^0(\Pi)<\infty$. We use the bimodule Calabi--Yau
condition, which includes homological smoothness. In particular,
every dg $\Pi$-module with finite-dimensional total cohomology is
perfect, so $\d_{fd}(\Pi)\subseteq\per(\Pi)$.
Denote by
\[
\mathcal C(\Pi):=\per(\Pi)/\d_{fd}(\Pi)
\]
the associated cluster category, and let
$\pi:\per(\Pi)\longrightarrow\mathcal C(\Pi)$
be the canonical functor.

By \cite[Section~2]{Guo11}, the category $\per(\Pi)$ is Hom-finite,
and the standard $t$-structure on $\d(\Pi)$ restricts to $\per(\Pi)$.
It follows from \cite[Section~5]{IY} that
$(\per(\Pi),\d_{fd}(\Pi),\add(\Pi))$ is a $(d+2)$-CY triple.
Moreover, by \cite[Theorem~5.8]{IY}, $\mathcal C(\Pi)$ is a
Hom-finite Krull--Schmidt $(d+1)$-Calabi--Yau triangulated category
and $\pi(\Pi)$ is a $(d+1)$-cluster-tilting object in $\mathcal C(\Pi)$.

We obtain the following consequence.

\begin{theorem}\label{cyt}
	The canonical functor $\pi$ and $\tau^{\ge -d+1}$ induce an
	additive equivalence
	\[
	\frac{\mathcal C(\Pi)}{\add(\pi(\Pi))[d]}
	\simeq
	\d_{fd}^{[-d+1,0]}(\Pi).
	\]
	In addition, if
	$
	H^i(\Pi)=0
	$
    for every
    $
    i\in[-d+1,-1],
	$
	then there is an additive equivalence
	\[
	\frac{\mathcal C(\Pi)}{\add(\pi(\Pi))[d]}
	\simeq
	\d^{[-d+1,0]}(\mod(H^0(\Pi))).
	\]
\end{theorem}

\begin{proof}
	By \cite[Theorem~5.8]{IY}, the restriction of $\pi$ to the
	fundamental domain gives an additive equivalence
	$\add(\Pi)^{[0,d]}\xrightarrow{\sim}\mathcal C(\Pi).$
	Hence it induces an additive equivalence
	\[
	\frac{\add(\Pi)^{[0,d]}}{\add(\Pi)[d]}
	\simeq
	\frac{\mathcal C(\Pi)}{\add(\pi(\Pi))[d]}.
	\]
	Since $\per(\Pi)$ is Hom-finite,
	$
	\dim_{\k}H^i(\Pi)
	=
	\dim_{\k}\Hom_{\per(\Pi)}(\Pi,\Pi[i])
	<\infty
	$
	for every $i\in[-d+1,0]$. By Theorem~\ref{real-func-add}, we have
	\[
	\frac{\add(\Pi)^{[0,d]}}{\add(\Pi)[d]}
	\simeq
	\d_{fd}^{[-d+1,0]}(\Pi),
	\]
	and the first assertion follows.

	If moreover $H^i(\Pi)=0$ for every $i\in[-d+1,-1]$, then
    $\tau^{\ge -d+1}(\Pi)$ is quasi-isomorphic to $H^0(\Pi)$. Hence
    Theorem~\ref{real-func-add} yields
    \[
    \d_{fd}^{[-d+1,0]}(\Pi)
    \simeq
    \d_{fd}^{[-d+1,0]}(\tau^{\ge -d+1}(\Pi))
    \simeq
    \d^{[-d+1,0]}(\mod(H^0(\Pi))),
    \]
which proves the second assertion.
\end{proof}

\begin{remark}\label{rem:mochizuki-quotients}
The quotient descriptions in Corollary~\ref{clus}\textup{(1)}
and Theorem~\ref{cyt} can also be deduced from Mochizuki's
results on dg quotients
\cite[Corollary~2.21 and Theorem~2.34]{Moc26}, respectively.
\end{remark}

\subsection{Global dimension and quasi-isomorphisms}

\begin{definition}[{\cite[Definition~2.4]{Kos26}}]\label{global-dim-def}
Let \(A\) be a non-positive dg algebra. The \emph{global dimension of \(A\)}
is
\[
  \gldim A:=\gldim_{\Mod H^0(A)}\d(A),
\]
where \(\Mod H^0(A)\) is identified with the heart of the standard
$t$-structure on \(\d(A)\).
\end{definition}

\begin{remark}\label{rem:dg-gldim}
Thus the condition \(\gldim A\le d\) is precisely the global-dimension
hypothesis of Theorem~\ref{thm:extension} for the standard $t$-structure on
\(\d(A)\). If \(A\) is an ordinary algebra, this definition agrees with the
usual global dimension.
For a locally finite non-positive dg algebra $A$, this definition
agrees with that of \cite[Proposition-Definition~3.3]{Tom25};
 see \cite[Remark~2.16]{Kos26}.
Moreover, $\gldim A<\infty$ if and only if
$\d_{fd}(A)\subseteq\per(A)$,
by \cite[Proposition~3.4]{Tom25}.
\end{remark}

Under a bound on global dimension, a quasi-isomorphism can be
detected in finitely many cohomological degrees.
\begin{theorem}\label{fin-dim-thm}
Let \(A\) and \(B\) be non-positive dg
algebras. Assume that
\[
  \gldim A\le d,
  \qquad
  \gldim B\le d.
\]
For a dg algebra morphism \(f:A\to B\), the following statements are
equivalent:
\begin{enumerate}[(1)]
\item \(f\) is a quasi-isomorphism;
\item \(H^i(f)\) is an isomorphism for every \(i\in[-d+1,0]\).
\end{enumerate}
\end{theorem}
\begin{proof}
	The implication \textup{(1)}$\Rightarrow$\textup{(2)} is immediate.
	Assume \textup{(2)}. The canonical adjunction
	\[
	f_*=-\otimes_A^{\mathbb L}B:
	\d(A)\rightleftarrows\d(B):f^*
	\]
	is $d$-compatible for the compatible pairs
	$
	(\d(A),\Add(A))
	$
	and
	$
	(\d(B),\Add(B)).
	$
	By Corollary~\ref{cor:presilting-quotient-equivalence},
	$f_*$ restricts to an equivalence
	$\Add(A)^{[0,d-1]}\xrightarrow{\sim}\Add(B)^{[0,d-1]}$.
	By Proposition~\ref{prop:compatible-dimension-comparison}, the assumptions
	$\gldim A,\gldim B\le d$ imply that
	$\gldim_{\Add(A)}\thick(\Add(A))\le d$ and
	$\gldim_{\Add(B)}\thick(\Add(B))\le d$.
	Theorem~\ref{prop:adjacent-silting-equivalence} therefore
	yields a triangulated equivalence
	\[
	f_*:\thick(\Add(A))\xrightarrow{\sim}\thick(\Add(B)).
	\]
	Since $f_*$ is fully faithful, $H^n(f)$ is an isomorphism for every
	$n\in\mathbb Z$, and hence $f$ is a quasi-isomorphism.
\end{proof}

\begin{remark}\label{rem:finite-gldim-nonproper}
 The condition $\gldim A<\infty$ does not imply that
 $H^i(A)=0$ for $i\ll0$.
 For example, $A=\k[t]$, with $|t|=-2$ and zero differential, has
 $\gldim A=3$ and $H^{-2n}(A)\cong\k$ for every $n\ge0$.
 The finite cohomological criterion in Theorem~\ref{fin-dim-thm}
 is therefore non-trivial, since finite global dimension allows
 nonzero cohomology in arbitrarily negative degrees.
\end{remark}

We next consider the canonical morphism $A\to H^0(A)$.

\begin{corollary}\label{gl-dim-cor}
	Let $A$ be a non-positive dg algebra
	with $\gldim A\le d$. Then the following are equivalent:
	\begin{enumerate}[(1)]
		\item $A$ is quasi-isomorphic to $H^0(A)$;
		\item $H^i(A)=0$ for every $i\in[-d+1,-1]$.
	\end{enumerate}
\end{corollary}

\begin{proof}
    It suffices to prove that \textup{(2)} implies \textup{(1)}.
    Write $B=H^0(A)$ and $\h=\Mod B$.
    Let $f\colon A\to B$ be the canonical projection.
    Since restriction of scalars along $f$ leaves the underlying
    complexes unchanged, $f^*$ restricts to a triangulated functor
    $f^*\colon\d^b(\h)\to\d^b(A)$.
    This is a realization functor by
    Proposition~\ref{derived-cat}\textup{(1)}.

    By \textup{(2)}, $H^i(f)$ is an isomorphism for
    $1-d\leq i\leq0$.
    Thus $f^*$ induces an equivalence on the standard $d$-hearts
    by Theorem~\ref{real-func-Add}\textup{(1)}.
    Since $\gldim_{\h}\d^b(A)=\gldim A\leq d$,
    Corollary~\ref{cor:realization-d-heart} gives
    $\gldim B=\gldim_{\h}\d^b(\h)=\gldim A\leq d$.
    Hence $f$ is a quasi-isomorphism by
    Theorem~\ref{fin-dim-thm}.
\end{proof}

We now relate the global dimension of a non-positive dg quiver
algebra to the degrees of its arrows.

\begin{proposition}\label{dgquiver-global-dim}
Let $A=\k Q$ be a non-positive dg quiver algebra and let
$\h=\Mod H^0(A)$.
\begin{enumerate}[(1)]
    \item For each $i\geq1$, if $Q_1^{1-i}=\emptyset$, then
    $\Hom_{\d(A)}(\h,\h[i])=0$.
    \item For each $n\geq0$, if $Q_1^{\leq -n}=\emptyset$,
    then $\gldim A\leq n$.
\end{enumerate}
If the differential is minimal, the condition on the arrow
degrees in each part is also necessary.
\end{proposition}

\begin{proof}
Let $R=\bigoplus_{u\in Q_0}\k e_u$ and let $V$ be the graded
$R$-bimodule spanned by the arrows of $Q$, with $V^j=\k Q_1^j$.
The underlying graded algebra of $A$ is the tensor algebra
$T_R(V)=\bigoplus_{\ell\geq0}V^{\otimes_R\ell}$, where
$V^{\otimes_R0}=R$ and multiplication is given by concatenation
of tensors.

Let $X,Y\in\h$, viewed as dg $A$-modules concentrated in
degree zero. Consider the short exact sequence of dg $A$-modules
\[
0\longrightarrow K_X\xrightarrow{\iota_X}X\otimes_R A
\xrightarrow{\mu_X}X\longrightarrow0,
\qquad
\mu_X(x\otimes a)=xa.
\]
By \cite[Theorem~B.2]{Wolf09}, the map
\[
X\otimes_R V\otimes_R A\longrightarrow K_X,\qquad
x\otimes v\otimes a\longmapsto x\otimes va-xv\otimes a
\]
is bijective after forgetting the grading.
Since it preserves degrees, it is an isomorphism
of graded right $A$-modules.

Fix $i\geq1$. Since $R$ is semisimple, both $X\otimes_R A$ and $K_X$
are projective as graded right $A$-modules.
Moreover, both are concentrated in non-positive degrees.
By \cite[Section~2.2, first paragraph, and Section~2.4,
the formula preceding~2.4.1]{AILN10}, applied to
$A^{\mathrm{op}}$ with homological grading,
every morphism in $\d(A)$ from either module to $Y[i-1]$
is represented by a dg $A$-module map, unique up to homotopy.

Since $X\otimes_R A\in\Add(A)$, we have
$\Hom_{\d(A)}(X\otimes_R A,Y[i])=0$.
Thus the triangle associated with the above short exact
sequence gives an exact sequence
\[
\Hom_{\d(A)}(X\otimes_R A,Y[i-1])
\xrightarrow{\iota_X^*}\Hom_{\d(A)}(K_X,Y[i-1])
\longrightarrow\Hom_{\d(A)}(X,Y[i])
\longrightarrow0.
\]
Since $Y[i-1]$ is concentrated in degree $1-i$, the
degree-preserving $A$-linear maps from $K_X$ to $Y[i-1]$
correspond, under the above graded isomorphism, to the
$R$-linear maps from $X\otimes_R V^{1-i}$ to $Y$.
Thus $Q_1^{1-i}=\emptyset$ implies
$\Hom_{\d(A)}(K_X,Y[i-1])=0$, and hence
$\Hom_{\d(A)}(X,Y[i])=0$.

Suppose now that the differential is minimal and let
$J=\k Q_{\geq1}$. Since $d_A(A)\subseteq J^2$, the canonical
projection $\pi\colon A\to A/J=R$ is a morphism of dg algebras.
Via $\pi$, we regard $\Mod R$ as a full subcategory of $\h$.
In the above exact sequence, take $X=R$ and $Y\in\Mod R$.
Under the identification $R\otimes_R A\cong A$, the map
$\mu_R$ coincides with $\pi$, so $K_R=J$.
Since $YJ=0$, every dg $A$-module map
$f\colon A\to Y[i-1]$ satisfies $f(a)=f(1_A)a=0$
for all $a\in J$. Hence $\iota_R^*=0$.

Moreover, every homogeneous $A$-linear map
$f\colon J\to Y[i-1]$ satisfies $f(J^2)=f(J)J=0$
and hence $f\circ d_J=0$.
Since $d_Y=0$, every degree-preserving $A$-linear map
from $J$ to $Y[i-1]$ is a dg module map.
If two such maps $f$ and $g$ are homotopic, then
$f-g=d_{Y[i-1]}\circ h+h\circ d_J=0$
for some homogeneous $A$-linear map $h$ of degree $-1$.
Since $J/J^2\cong V$ as graded $R$-bimodules and $Y[i-1]$
is concentrated in degree $1-i$, restriction to $V^{1-i}$
identifies these maps with the $R$-linear maps from
$V^{1-i}$ to $Y$.
Together with the above exact sequence and $\iota_R^*=0$,
this gives
\[
\Hom_{\d(A)}(R,Y[i])
\cong\Hom_{\d(A)}(J,Y[i-1])
\cong\Hom_R(V^{1-i},Y).
\]
For $Y=V^{1-i}$ concentrated in degree zero, the right-hand
side is $\End_R(V^{1-i})$, which vanishes if and only if
$Q_1^{1-i}=\emptyset$.
This proves the converse in \textup{(1)}.

Part \textup{(2)}, including the converse in the minimal case,
follows from \textup{(1)} and Definition~\ref{global-dim-def}
by considering all $i>n$.
\end{proof}

For a minimal differential and finitely many arrows in each degree,
Tomonaga computes the extension groups between the vertex simples
\cite[Theorem~3.8]{Tom25} and obtains the same global dimension
criterion when $H^0(A)$ is finite-dimensional
\cite[Corollary~3.10]{Tom25}.
For finite $Q$ with minimal differential, Hanihara and Iyama
show that $Q_1^{\leq -n}=\emptyset$ characterizes when $A$ is
$n$-silting in $\per(A)$ \cite[Proposition~8.2]{HI}.

\begin{remark}\label{rem:heart-global-dimensions}
	Let $A$ be a non-positive dg algebra and let $\h=\Mod H^0(A)$.
	By Definition~\ref{global-dim-def}, we have
	$
	\gldim_{\h}\d^b(A)=\gldim_{\h}\d(A)=\gldim A
	$
	and
	$
	\gldim_{\h}\d^b(\h)=\gldim H^0(A).
	$
	In general, neither of these two global dimensions bounds the other.
	For example, consider the dg algebra $A=\k\langle x,y\rangle$
    with $|x|=0$, $|y|=-1$, $d(x)=0$ and $d(y)=x^2$
    (see \cite[Example~7.2]{RS22} and \cite[Remark~2.23]{Kos26}).
    By Proposition~\ref{dgquiver-global-dim}\textup{(2)}, $\gldim A=2$,
    whereas $H^0(A)\cong\k[x]/(x^2)$ has infinite global dimension.
	The opposite inequality holds for the dg algebra in
	Example~\ref{ex:sharp-d-heart}. Since $\k\in\add(A)^{[0,d]}$, we have
    $\gldim_{\add(A)}\per(A)\le d$.
    Moreover, $\gldim A=d$ by
    Proposition~\ref{dgquiver-global-dim}\textup{(2)}.
    The projection $p\colon A\to\k$ kills $t\in H^{1-d}(A)$ and
    induces an equivalence
    $p_*\colon\add(A)^{[0,d-2]}\xrightarrow{\sim}\add(\k)^{[0,d-2]}$
    by Corollary~\ref{cor:presilting-quotient-equivalence},
    showing that the ranges in Theorems~\ref{prop:adjacent-silting-equivalence}
    and~\ref{fin-dim-thm} and in Proposition~\ref{quiver-quasiiso} below
    are sharp.
\end{remark}

Only the upper bound in Proposition~\ref{dgquiver-global-dim}
is needed for the following application.

\begin{proposition}\label{quiver-quasiiso}
	Let $A=\k Q$ be a non-positive dg quiver algebra with
	$Q_1^{\le-d}=\emptyset$. Then the following are equivalent.
	\begin{enumerate}[(1)]
		\item $A$ is quasi-isomorphic to $H^0(A)$.
		\item $H^i(A)=0$ for every $i\in[-d+1,-1]$.
	\end{enumerate}
\end{proposition}

\begin{proof}
	Proposition~\ref{dgquiver-global-dim} gives $\gldim A\le d$,
	so the assertion follows from Corollary~\ref{gl-dim-cor}.
\end{proof}

\begin{remark}\label{dgquiver-replacement}
	Proposition~\ref{quiver-quasiiso} gives a stopping criterion
	for Oppermann's construction of a dg quiver replacement
	\cite[Construction~2.6 and Remark~2.10]{Opp17}. We recall
	the construction for a given quiver presentation, using
	cohomological grading.

	Let $\Gamma=\k Q^{(0)}/I$ be a finite-dimensional algebra
	with $Q^{(0)}$ a finite ordinary quiver. Choose a finite
	minimal set of relations generating $I$, each with fixed
	endpoints. For each relation, adjoin an arrow of degree $-1$
	with that relation as its differential. This gives $Q^{(1)}$
	with $H^0(\k Q^{(1)})\cong\Gamma$.

    For $j\ge1$, suppose that $Q^{(j)}$ is finite and that
$H^0(\k Q^{(j)})\cong\Gamma$.
The proof of Proposition~\ref{dgquiver-global-dim}\textup{(1)}
shows that the Hom spaces between shifts of finite-dimensional
$\Gamma$-modules are finite-dimensional.
These modules generate $\d_{fd}(\k Q^{(j)})$, so this category
is Hom-finite.
Hence $\k Q^{(j)}$ is locally finite by
\cite[Proposition~3.6(1)]{FusKD}.

	Choose a finite set of generators of the $\Gamma$-bimodule
	$H^{-j}(\k Q^{(j)})$, represented by cycles with fixed
	endpoints. For each such cycle, adjoin an arrow of degree
	$-j-1$ with that cycle as its differential. We obtain a sequence
	\[
	Q^{(0)}\subseteq Q^{(1)}\subseteq Q^{(2)}\subseteq\cdots
	\]
	such that, for every $k\ge1$,
	\[
	H^0(\k Q^{(k)})\cong\Gamma,
	\qquad
	H^{-i}(\k Q^{(k)})=0
	\quad(1\le i<k).
	\]

	Every arrow of $Q^{(k)}$ has degree at least $-k$.
	By Proposition~\ref{quiver-quasiiso} with $d=k+1$ and the
	vanishing above, the natural projection $\k Q^{(k)}\to\Gamma$
	is a quasi-isomorphism if and only if $H^{-k}(\k Q^{(k)})=0$.
	If this group vanishes and the least arrow degree in $Q^{(k)}$
	is $-m$, then $\gldim\Gamma\le m+1$ by
	Proposition~\ref{dgquiver-global-dim}(2), with equality if the
	differential is minimal.
\end{remark}

\begin{example}\label{ex1}
	Consider the quiver
	\[
	Q:=\xymatrix@=3pc{1 \ar@/^/[r]^{a} & 2 \ar@/^/[l]^{b}},
	\]
	and let
	$
	\Gamma=\k Q/(ab).
	$
	Then \(\Gamma\) is a finite-dimensional algebra.
	
	Let \(Q^{(1)}\) be the graded quiver
	\[
	Q^{(1)}:=\xymatrix@=3pc{
		1 \ar@(ul,dl)[]_{\alpha} \ar@/^/[r]^{a}
		&
		2 \ar@/^/[l]^{b}}
	\]
	with
	$
	|a|=|b|=0,
	|\alpha|=-1,
	$
	and differential given by
	$
	d(a)=d(b)=0,
	d(\alpha)=ab.
	$
	Put \(A=(\k Q^{(1)},d)\). By
	Proposition~\ref{dgquiver-global-dim}, we have
	$
	\gldim A=2.
	$
	There is a natural dg algebra morphism
	$
	\pi:A\longrightarrow\Gamma
	$
	given by
	$
	\pi(a)=a,
	\pi(b)=b,
	\pi(\alpha)=0.
	$
	Clearly,
	\[
	H^0(A)\cong\k Q/(ab)=\Gamma.
	\]
	A direct computation shows that
	$
	H^{-1}(A)=0.
	$
	Since
	$
	(Q^{(1)})_1^{\le -2}=\emptyset,
	$
	Proposition~\ref{quiver-quasiiso}, applied with \(d=2\), shows that
	\(A\) is quasi-isomorphic to \(H^0(A)\cong\Gamma\). In particular,
	\(\pi\) is a quasi-isomorphism, so \(A\) is a dg quiver algebra
	replacement of \(\Gamma\). Consequently, ${\gldim\Gamma=\gldim A=2}$.
\end{example}

As an immediate application of Corollary~\ref{gl-dim-cor}, we obtain the following criterion for a silting object to be tilting.

\begin{corollary}\label{tilt}
 Let $\t$ be an algebraic triangulated category, and let $T$ be a
 silting object in $\t$.
 Choose a dg enhancement $\mathscr A$ of $\t$ and a lift
 $\widetilde T$ of $T$.
 Put $A:=\tau^{\le0}\mathscr{E}nd_{\mathscr A}(\widetilde T)$.
 Assume that $\gldim A\le d$.
 Then $T$ is tilting if and only if $\Hom_{\t}(T,T[i])=0$
 for $1-d\le i\le-1$.
\end{corollary}

\section{Silting subcategories and the ST correspondence}

\subsection{A bijection between \texorpdfstring{$(d+1)$}{(d+1)}-term silting subcategories}
Let $F\colon\t_1\to\t_2$ be a triangulated functor and $d$ a positive
integer. Let $\mathcal M$ and $\mathcal N$ be presilting subcategories
of $\t_1$ and $\t_2$, respectively, such that $\mathcal N$ is the
essential image of $F|_{\mathcal M}$. We write
\[
\mathcal M^{(-\infty,j]}=\bigcup_{i\leq j}\mathcal M^{[i,j]},
\qquad
\mathcal M^{[i,\infty)}=\bigcup_{j\geq i}\mathcal M^{[i,j]},
\]
and similarly for $\mathcal N$. Then $\mathcal M$ and $\mathcal N$ are
silting subcategories of $\thick(\mathcal M)$ and
$\thick(\mathcal N)$, respectively. A presilting subcategory of
$\mathcal M^{[0,d]}$ is called a $(d+1)$-term presilting subcategory
with respect to $\mathcal M$; it is silting if it generates
$\thick(\mathcal M)$. We use the analogous terminology for
$\mathcal N$.

For the remainder of this subsection, assume that
$F|_{\mathcal M,\mathcal M[k]}$ is bijective for $1-d\leq k\leq0$.
Write $F_d=F|_{\mathcal M^{[0,d]}}\colon
\mathcal M^{[0,d]}\to\mathcal N^{[0,d]}$.
For a subcategory $\mathcal X\subseteq\mathcal M^{[0,d]}$,
denote by $F(\mathcal X)$ the essential image of $F|_{\mathcal X}$.

The following lemma extends the comparison of morphisms to larger
extension closures.

\begin{lemma}\label{hom-bij-general}
Let $a\in\mathbb Z$. If $X\in\mathcal M^{(-\infty,d+a]}$ and
$Y\in\mathcal M^{[a+1,\infty)}$, then $F$ induces a bijection
\[
F_{X,Y}\colon\Hom_{\t_1}(X,Y)\xrightarrow{\ \sim\ }
\Hom_{\t_2}(F(X),F(Y)),\qquad f\longmapsto F(f).
\]
\end{lemma}

\begin{proof}
Since $\mathcal M$ and $\mathcal N$ are presilting,
$F|_{\mathcal M,\mathcal M[k]}$ is bijective for all $k\geq1-d$.
Choose integers $r\leq d+a$ and $s\geq a+1$ such that
$X\in\mathcal M^{[r,d+a]}$ and $Y\in\mathcal M^{[a+1,s]}$.

For $r\leq i\leq d+a$ and $a+1\leq j\leq s$, we have
$j-i\geq1-d$ and $j-i+1\geq2-d$.
Thus $F_{X,Y}$ is surjective by
Lemma~\ref{lem:iterated}\textup{(1)} with $n=0$.
Moreover, $j-i-1\geq1-d$ except when
$i=d+a$ and $j=a+1$.
This exceptional pair corresponds to the last factor
of $\mathcal M^{[r,d+a]}$ and the first factor of
$\mathcal M^{[a+1,s]}$.
Hence $F_{X,Y}$ is injective by
Lemma~\ref{lem:iterated}\textup{(2)} with $n=0$.
\end{proof}

For silting subcategories $\mathcal P$ and $\mathcal Q$ of the same
triangulated category, we write $\mathcal P\geq\mathcal Q$ if
$\Hom(\mathcal P,\mathcal Q[i])=0$ for all $i>0$.
We record the following standard facts about silting intervals; compare \cite[Lemmas~3.5--3.7]{AMY19} and \cite[Section~2]{IJY14}.
\begin{lemma}\label{silting-interval-facts}
	Let $\mathcal P$ be a presilting subcategory of a triangulated
	category.
	\begin{enumerate}[(1)]
		\item Each $\mathcal P^{[i,j]}$ is closed under direct summands. If
		$i\leq j$, $r\leq s$, and $r\leq j$, then
		\[
		\mathcal P^{[i,j]}*\mathcal P^{[r,s]}
		\subseteq
		\mathcal P^{[\min\{i,r\},\max\{j,s\}]}.
		\]
		\item If $\mathcal P$ and $\mathcal Q$ are silting subcategories of
		the same triangulated category, then, for every $n\geq0$, the
		following conditions are equivalent:
		\[
		\mathcal Q\subseteq\mathcal P^{[0,n]},
		\qquad
		\mathcal P\geq\mathcal Q\geq\mathcal P[n],
		\qquad
		\mathcal P[n]\subseteq\mathcal Q^{[0,n]}.
		\]
	\end{enumerate}
\end{lemma}

\begin{proof}
	The first assertion in \textup{(1)} follows from
	\cite[Proposition~2.7(a)]{IY}, after shifting. If $b<a$, then
	$
	\Hom(\mathcal P[b],\mathcal P[a+1])=0,
	$
	so
	$
	\mathcal P[a]*\mathcal P[b]
	\subseteq
	\mathcal P[b]*\mathcal P[a].
	$
	Together with
	$\mathcal P[a]*\mathcal P[a]\subseteq\mathcal P[a]$, this allows the
	factors to be reordered and proves the required inclusion.
	
	For \textup{(2)}, the equivalence of the first two conditions follows
	from \cite[Proposition~2.8(b)]{IY}. By shift invariance of the silting
	order,
	\[
	\mathcal P\geq\mathcal Q\geq\mathcal P[n]
	\quad\Longleftrightarrow\quad
	\mathcal Q\geq\mathcal P[n]\geq\mathcal Q[n],
	\]
	and another application of the same proposition gives the equivalence
	with the third condition.
\end{proof}
We can now establish the main result of this subsection.
\begin{theorem}\label{silt-subcategory-bij}
Let $F\colon\t_1\to\t_2$ be a triangulated functor.
Let $\mathcal M$ and $\mathcal N$ be presilting subcategories
of $\t_1$ and $\t_2$, respectively, such that $\mathcal N$
is the essential image of $F|_{\mathcal M}$.
Assume that $F|_{\mathcal M,\mathcal M[k]}$ is bijective
for $1-d\leq k\leq0$.
Then $F_d$ induces a bijection between the isomorphism classes
of objects in $\mathcal M^{[0,d]}$ and $\mathcal N^{[0,d]}$.
Moreover, the assignment $\mathcal X\mapsto F(\mathcal X)$ induces
\begin{enumerate}[(1)]
    \item a bijection between $(d+1)$-term presilting subcategories
    with respect to $\mathcal M$ and those with respect to $\mathcal N$, and
    \item a bijection between $(d+1)$-term silting subcategories
    of $\thick(\mathcal M)$ and those of $\thick(\mathcal N)$.
\end{enumerate}
\end{theorem}

\begin{proof}
Write $\mathcal E=\mathcal M^{[0,d]}$.
By Theorem~\ref{local1}, $F_d$ is dense.
It also reflects zero objects because $(\Ker F_d)^2=0$
by Corollary~\ref{local-kernel}.
By Lemma~\ref{hom-bij-general} with $a=-1$,
$F|_{\mathcal E[-1],\mathcal E}$ is bijective.

Let $X,Y\in\mathcal E$ and let $h\colon F(X)\to F(Y)$ be an
isomorphism. Choose a triangle
$A\xrightarrow{u}M_0\xrightarrow{p}X\to A[1]$
with $A\in\mathcal M^{[0,d-1]}$ and $M_0\in\mathcal M$.
Since $M_0\in\mathcal E[-1]$, we can lift $h\circ F(p)$
to a morphism $q\colon M_0\to Y$ and complete it to a triangle
$B\xrightarrow{v}M_0\xrightarrow{q}Y\to B[1]$.
After applying $F$, the maps $1_{F(M_0)}$ and $h^{-1}$
extend to an isomorphism from the second triangle to the first.
Its first component $\theta\colon F(B)\xrightarrow{\sim}F(A)$
satisfies $F(u)\circ\theta=F(v)$.
Since $\mathcal E$ is extension-closed and contains $Y$ and
$M_0[1]$, it contains $B[1]$.
Thus $B\in\mathcal E[-1]$ and $A,M_0\in\mathcal E$.
By surjectivity on $\Hom_{\t_1}(B,A)$, we can lift $\theta$
to a morphism $t\colon B\to A$.
Since $F(u\circ t)=F(v)$, injectivity on $\Hom_{\t_1}(B,M_0)$
gives $u\circ t=v$.
Since $A,B[1]\in\mathcal E$, we have $\Cone(t)\in\mathcal E$.
Moreover, $F(\Cone(t))\cong\Cone(\theta)=0$.
Hence $\Cone(t)=0$, so $t$ is an isomorphism.
It follows that $Y\cong\Cone(v)\cong\Cone(u)\cong X$.

\textup{(1)} Since $F_d$ is additive, the bijection on isomorphism
classes respects direct sums in both directions.
By Lemma~\ref{silting-interval-facts}\textup{(1)}, both intervals
are closed under direct summands. Hence $\mathcal X\mapsto F(\mathcal X)$
induces a bijection between their $\add$-closed subcategories.
For every such $\mathcal X$ and every $k>0$,
Lemma~\ref{hom-bij-general} with $a=0$ shows that
$F|_{\mathcal X,\mathcal X[k]}$ is bijective.
Thus $\mathcal X$ is presilting if and only if $F(\mathcal X)$
is presilting.

\textup{(2)} Let $\mathcal X$ and $\mathcal Y=F(\mathcal X)$
correspond under \textup{(1)}.
If $\mathcal X$ is silting in $\thick(\mathcal M)$, then
$\mathcal N\subseteq\thick(\mathcal Y)$ because $F$ is triangulated.
Hence $\mathcal Y$ is silting in $\thick(\mathcal N)$.

Conversely, suppose that $\mathcal Y$ is silting in
$\thick(\mathcal N)$.
We show by induction on $r\geq0$ that, for every $U\in\mathcal E$,
\[
F(U)\in\mathcal Y^{[-r,0]}
\quad\Longrightarrow\quad
U\in\mathcal X^{[-r,0]}.
\]
The case $r=0$ follows from injectivity on isomorphism classes
because $\mathcal Y=F(\mathcal X)$.
Suppose that $r>0$ and $F(U)\in\mathcal Y^{[-r,0]}$.
Choose a triangle
\begin{equation}\label{eq:target-tower}
\begin{tikzcd}[column sep=2.5em]
F(U) \arrow[r] &
Y \arrow[r] &
Z \arrow[r,"\delta"] &
F(U)[1]
\end{tikzcd}
\end{equation}
with $Y\in\mathcal Y$ and $Z\in\mathcal Y^{[1-r,0]}$.
Since $\mathcal Y\subseteq\mathcal N^{[0,d]}$, we have
$Z\in\mathcal N^{(-\infty,d]}$.
The triangle also gives $Z\in\mathcal N^{[0,\infty)}$
because $F(U),Y\in\mathcal N^{[0,d]}$.
Thus $Z\in\mathcal N^{[0,d]}$ by
\cite[Proposition~2.8(b)]{IY}.

By density, choose $V\in\mathcal E$ and an isomorphism
$b\colon F(V)\xrightarrow{\sim}Z$.
By Lemma~\ref{hom-bij-general} with $a=0$, we can lift
$\delta\circ b$ to a morphism $f\colon V\to U[1]$.
Complete $f$ to a triangle
\begin{equation}\label{eq:source-tower}
\begin{tikzcd}[column sep=2.5em]
U \arrow[r] &
W \arrow[r] &
V \arrow[r,"f"] &
U[1]
\end{tikzcd}.
\end{equation}
Since $\mathcal E$ is extension-closed, $W\in\mathcal E$.
Applying $F$ to \eqref{eq:source-tower} gives a triangle
isomorphic to \eqref{eq:target-tower}, so $F(W)\cong Y$.
Hence $W\in\mathcal X$ by the case $r=0$.
By induction, $V\in\mathcal X^{[1-r,0]}$, and therefore
$U\in\mathcal X^{[-r,-1]}*\mathcal X=\mathcal X^{[-r,0]}$.

By Lemma~\ref{silting-interval-facts}\textup{(2)},
$\mathcal N\subseteq\mathcal Y^{[-d,0]}$.
Taking $r=d$ gives $\mathcal M\subseteq\mathcal X^{[-d,0]}$.
Thus $\thick(\mathcal X)=\thick(\mathcal M)$,
and $\mathcal X$ is silting.
\end{proof}

\begin{corollary}\label{silt-object-bij-general}
In the setting of Theorem~\ref{silt-subcategory-bij}, assume that
$\mathcal M=\add(M)$ and $\mathcal N=\add(N)$ with $N=F(M)$.
Then $F$ induces a bijection between the isomorphism classes of
$(d+1)$-term silting objects in $\thick(M)$ and those in $\thick(N)$.
\end{corollary}

\begin{proof}
The bijection on isomorphism classes in
Theorem~\ref{silt-subcategory-bij} respects direct sums in both
directions. Thus $F(\add(X))=\add(F(X))$ for every
$X\in\mathcal M^{[0,d]}$.
The assertion follows from Theorem~\ref{silt-subcategory-bij}\textup{(2)}.
\end{proof}

\begin{proposition}\label{silt-bij}
Let $A$ be a non-positive dg algebra and let
$p\colon A\to\tau^{\geq1-d}(A)=:\bar A$ be the canonical morphism.
Then $p_*=-\otimes_A^{\mathbb L}\bar A\colon\per(A)\to\per(\bar A)$
induces a bijection between the isomorphism classes of $(d+1)$-term
silting objects.
\end{proposition}

\begin{proof}
Since $p_*(A)=\bar A$ and $H^0(p)$ is an isomorphism,
$p_*$ restricts to an equivalence
$\add(A)\xrightarrow{\sim}\add(\bar A)$.
For $1-d\leq k\leq0$, the map
$\Hom_{\per(A)}(A,A[k])\to\Hom_{\per(\bar A)}(\bar A,\bar A[k])$
induced by $p_*$ identifies with the isomorphism $H^k(p)$.
By additivity and passage to direct summands, the hypotheses of
Corollary~\ref{silt-object-bij-general} hold for
$\mathcal M=\add(A)$ and $\mathcal N=\add(\bar A)$.
\end{proof}

For $d=1$, Proposition~\ref{silt-bij} recovers
\cite[Proposition~A.3]{BY}.
The following proposition extends
\cite[Proposition~A.6]{BY}, where $d=1$ and $\per(A)$
is Hom-finite.

\begin{proposition}\label{mutation-commute}
	Assume that
	$
	\dim_{\k}H^i(A)<\infty
	$ for all $i\in[-d,0].$
	Let $M=X\oplus L$ be a basic $(d+1)$-term silting object of
	$\per(A)$, with $X$ indecomposable. If $\mu_X^-(M)$ is again
	$(d+1)$-term, then
	\[
	p_*(\mu_X^-(M))
	\cong
	\mu_{p_*(X)}^-(p_*(M)).
	\]
\end{proposition}

\begin{proof}
 By the finiteness assumption and
 Lemma~\ref{silting-interval-facts}\textup{(1)}, both
 $\add(A)^{[0,d]}$ and $\add(\bar A)^{[0,d]}$ are Krull--Schmidt.
 Write $\mu_X^-(M)=X'\oplus L$ and consider the exchange triangle
 \[
 \begin{tikzcd}[column sep=2.5em]
 X \arrow[r,"f"] &
 E \arrow[r,"g"] &
 X' \arrow[r] &
 X[1],
 \end{tikzcd}
 \]
 where $f$ is a minimal left $\add(L)$-approximation of $X$.

 Since $H^{-d}(\bar A)=0$, the restriction
$p_*|_{\add(A),\add(A)[-d]}$ is surjective.
By Corollary~\ref{local-kernel}, $p_*(X)$ is indecomposable
and $p_*$ is full on $\add(A)^{[0,d]}$. Hence $p_*(f)$ is
a left $\add(p_*(L))$-approximation of $p_*(X)$.
If $u\in\End(p_*(E))$ satisfies $u\circ p_*(f)=p_*(f)$,
then $u-1$ factors through $p_*(g)$. Since
$X'\in\add(A)^{[0,d]}$, fullness gives
$u=p_*(1+h\circ g)$ for some $h\colon X'\to E$.
The minimality of $f$ implies that $1+h\circ g$ is invertible,
and hence so is $u$. Thus $p_*(f)$ is minimal, and the assertion
follows by applying $p_*$ to the exchange triangle.
\end{proof}

\subsection{ST correspondence for locally finite non-positive dg algebras} 
The ST correspondence for proper non-positive dg algebras was established
in \cite{SY19,zhang}. Fushimi subsequently extended this correspondence
to locally finite non-positive dg algebras using the theory of ST-pairs;
see \cite[Theorem~B]{Fus24}. We give an alternative proof which reflects
the local viewpoint developed in this paper.

\begin{theorem}\label{4-bij}
	Let $A$ be a non-positive locally finite dg algebra over a field $\k$.
	Then there are bijections, compatible with mutations and partial
	orders, between
	\begin{enumerate}
		\item equivalence classes of silting objects in $\per(A)$;
		\item isomorphism classes of simple-minded collections in
		$\d_{fd}(A)$;
		\item algebraic $t$-structures on $\d_{fd}(A)$, that is, bounded
		$t$-structures whose hearts are length categories;
		\item bounded co-$t$-structures on $\per(A)$.
	\end{enumerate}
\end{theorem}
\begin{proof}
By Example~\ref{exam2}, both $\per(A)$ and $\d_{fd}(A)$ are
Hom-finite and Krull--Schmidt. Their Grothendieck groups have
finite rank by \cite[Theorem~3.1 and Lemma~3.3]{koy}, applied to
$\add(A)$ and the standard heart $\mod H^0(A)$, respectively.

Let $\{X_1,\ldots,X_n\}$ be a simple-minded collection in
$\d_{fd}(A)$ and set $R_i=\End_{\d(A)}(X_i)$.
We first show that there is, up to isomorphism, a unique silting
object $P=P_1\oplus\cdots\oplus P_n$ in $\per(A)$ such that
\begin{equation}\label{eq:st-duality}
\Hom_{\d(A)}(P_i,X_j[s])\cong
\begin{cases}
{}_{R_j}R_j,& i=j\text{ and }s=0,\\
0,&\text{otherwise}
\end{cases}
\end{equation}
as left $R_j$-modules for all $1\leq i,j\leq n$ and $s\in\mathbb Z$.

By \cite[Proposition~5.4]{koy}, the $X_i$ are the simple objects
of the heart $\mathcal H$ of a bounded $t$-structure on $\d_{fd}(A)$.
Since $\mathcal H$ and $\mod H^0(A)$ are length categories with
finitely many simple objects up to isomorphism, boundedness gives
an integer $m\geq1$ such that
\begin{equation}\label{eq:st-heart-bounds}
\mathcal H\subseteq\d_{fd}^{[-m,m]}(A),
\qquad
\mod H^0(A)\subseteq\mathcal H[m]*\cdots *\mathcal H[-m].
\end{equation}

Set $d=4m+1$ and let $p\colon A\to\bar A=\tau^{\geq-4m}(A)$
be the canonical morphism. After shifting by $[-2m]$,
Theorem~\ref{real-func-add}\textup{(2)} gives an extriangulated
equivalence
\[
p^*\colon\d_{fd}^{[-2m,2m]}(\bar A)
\xrightarrow{\sim}\d_{fd}^{[-2m,2m]}(A).
\]
Let $\widetilde X_i$ be the inverse image of $X_i$ and let
$\widetilde{\mathcal H}$ be the extension closure of the
$\widetilde X_i$. Since $p^*$ leaves the underlying complexes
unchanged, it identifies the standard hearts.
For $|r|\leq m$, the subcategories $\mathcal H[r]$ lie in
$\d_{fd}^{[-2m,2m]}(A)$. Thus the equivalence identifies
$\widetilde{\mathcal H}[r]$ with $\mathcal H[r]$ and preserves
and reflects their extension products.
Hence \eqref{eq:st-heart-bounds} also holds for $\bar A$ and
$\widetilde{\mathcal H}$. In particular, the $\widetilde X_i$
generate $\d_{fd}(\bar A)$. By Remark~\ref{rem:d-heart-extriangulated},
$p^*$ induces isomorphisms on $\Hom(\widetilde X_i,\widetilde X_j[s])$
for $s\leq0$. Thus the $\widetilde X_i$ form a simple-minded collection.

If \eqref{eq:st-duality} holds, then
$\Hom_{\d(A)}(P_i,\mathcal H[s])=0$ for $s\neq0$.
By \eqref{eq:st-heart-bounds},
$\Hom_{\d(A)}(P_i,\mod H^0(A)[s])=0$ for $|s|>m$.
Hence $P_i[m]\in\add(A)^{[0,2m]}\subseteq\add(A)^{[0,d]}$
by Example~\ref{exam2} and Lemma~\ref{lem:triple-heart-test}.
The same bound holds over $\bar A$.

By Corollary~\ref{local-kernel}, $p_*$ induces a bijection on
isomorphism classes of objects in the $(d+1)$-term intervals.
Together with Proposition~\ref{silt-bij}, this shows that
$\bigoplus_i P_i[m]$ is silting if and only if its image is silting.
Thus the adjunction isomorphisms
\[
\Hom_{\d(A)}(P_i,X_j[s])
\cong\Hom_{\d(\bar A)}(p_*(P_i),\widetilde X_j[s])
\]
reduce both existence and uniqueness to
\cite[Theorem~1.1]{zhang} for the proper dg algebra $\bar A$.

The bijections now follow as in the proof of
\cite[Theorem~5.5]{SY19}, with the above assertion in place
of \cite[Theorem~5.4]{SY19}.
Indeed, for any basic silting object $P$ in $\per(A)$, the derived
equivalence used there restricts to objects with finite-dimensional
total cohomology because $\thick(P)=\thick(A)$.
The simple objects of the induced heart
$\mathcal H_P\simeq\mod\End(P)$ satisfy \eqref{eq:st-duality},
and conversely, \eqref{eq:st-duality} implies
$\mathcal H\subseteq\mathcal H_P$, hence equality by boundedness.
For \textup{(1)}--\textup{(3)}, compatibility with mutations
and partial orders reduces by adjunction to
\cite[Theorem~3.3]{zhang}.
Indeed, choose a common $m$ in \eqref{eq:st-heart-bounds}
for the collections under consideration.
By Lemma~\ref{hom-bij-general} with $a=-m-1$ and
Remark~\ref{rem:d-heart-extriangulated}, the restrictions of
$p_*$ to $\add(A)^{[-m,m]}$ and of $p^*$ to
$\d_{fd}^{[-2m,2m]}(\bar A)$ preserve and reflect the
Hom-vanishings defining the partial orders and preserve
the minimal approximations defining mutations.
Moreover, $p^*$ takes the left and right tilts of
$\widetilde{\mathcal H}$ at $\widetilde X_i$ to the
corresponding tilts of $\mathcal H$ at $X_i$
(see \cite[Section~7.3]{koy}).
For \textup{(1)} and \textup{(4)}, both assertions follow
from \eqref{eq:adjacent-silting-halves} and the exchange
triangles (see \cite[Section~7.4]{koy}).
\end{proof}

\medskip
\noindent\textbf{Acknowledgements.}
The authors are deeply grateful to Professor Yu Zhou for many
fruitful discussions and for his generous help throughout the
preparation of this paper. This work was supported by the National
Natural Science Foundation of China (Grant No.~12371034).

\medskip
\noindent\textbf{Declaration of AI use.}
The authors obtained the main results of this paper before July 2026.
AI tools were used to search and review the relevant literature, improve the exposition, and correct grammatical
and typographical errors. The authors take full responsibility
for the mathematical content of this paper.

\end{document}